\documentclass{amsart}
\usepackage[utf8]{inputenc}
\usepackage{mathrsfs}
\usepackage{fourier,amsmath,amssymb,amsthm,mathtools,comment}
\usepackage{graphicx}
\usepackage{tikz}
\usepackage{needspace,etoolbox}
\usetikzlibrary{arrows.meta,calc}
\definecolor{TSblue}{RGB}{32,87,139}
\definecolor{TSred}{RGB}{173,57,52}
\definecolor{TSgold}{RGB}{225,169,54}
\newcommand{\TSdomainpath}{%
(0.00000,0.00000) -- (0.01538,0.12308) -- (0.02027,0.12838) -- (0.02202,0.12661) -- (0.02564,0.12821) --
(0.02400,0.13200) -- (0.02135,0.13167) -- (0.01980,0.13531) -- (0.02190,0.14355) -- (0.02667,0.14667) --
(0.02885,0.14423) -- (0.03371,0.14607) -- (0.03183,0.15119) -- (0.02830,0.15094) -- (0.02869,0.15352) --
(0.02689,0.15403) -- (0.02703,0.16216) -- (0.03082,0.16781) -- (0.03264,0.16914) -- (0.03466,0.16811) --
(0.03659,0.17073) -- (0.03934,0.16721) -- (0.04615,0.16923) -- (0.04412,0.17647) -- (0.03922,0.17647) --
(0.04000,0.18000) -- (0.03754,0.18089) -- (0.03846,0.18269) -- (0.03711,0.18351) -- (0.03846,0.19231) --
(0.04293,0.19873) -- (0.04624,0.19942) -- (0.04721,0.20172) -- (0.05000,0.20000) -- (0.05310,0.20354) --
(0.05660,0.19811) -- (0.06667,0.20000) -- (0.06486,0.21081) -- (0.05769,0.21154) -- (0.05935,0.21662) --
(0.05584,0.21827) -- (0.05745,0.22083) -- (0.05556,0.22222) -- (0.05680,0.22367) -- (0.05588,0.22647) --
(0.05882,0.23529) -- (0.06322,0.24138) -- (0.06667,0.24444) -- (0.06847,0.24394) -- (0.06923,0.24615) --
(0.07191,0.24494) -- (0.07383,0.24832) -- (0.07782,0.24514) -- (0.08333,0.25000) -- (0.08759,0.24088) --
(0.10345,0.24138) -- (0.10345,0.25862) -- (0.09231,0.26154) -- (0.09615,0.26923) -- (0.09091,0.27273) --
(0.09412,0.27647) -- (0.09137,0.27919) -- (0.09375,0.28125) -- (0.09215,0.28328) -- (0.09392,0.28453) --
(0.09291,0.28606) -- (0.09426,0.28689) -- (0.09415,0.28959) -- (0.10000,0.30000) -- (0.10909,0.30909) --
(0.11220,0.30976) -- (0.11276,0.31157) -- (0.11486,0.31081) -- (0.11588,0.31330) -- (0.11881,0.31188) --
(0.12081,0.31544) -- (0.12500,0.31250) -- (0.12941,0.31765) -- (0.13514,0.31081) -- (0.14634,0.31707) --
(0.15000,0.30000) -- (0.17647,0.29412) -- (0.18462,0.32308) -- (0.16667,0.33333) -- (0.17699,0.34513) --
(0.16923,0.35385) -- (0.17680,0.35912) -- (0.17308,0.36538) -- (0.17844,0.36803) -- (0.17647,0.37255) --
(0.18037,0.37401) -- (0.17925,0.37736) -- (0.18218,0.37822) -- (0.18149,0.38078) -- (0.18377,0.38132) --
(0.18333,0.38333) -- (0.20000,0.40000) -- (0.22297,0.41216) -- (0.22514,0.41088) -- (0.22667,0.41333) --
(0.22943,0.41147) -- (0.23171,0.41463) -- (0.23529,0.41176) -- (0.23894,0.41593) -- (0.24365,0.41117) --
(0.25000,0.41667) -- (0.25600,0.40800) -- (0.26829,0.41463) -- (0.27397,0.39726) -- (0.30000,0.40000) --
(0.29268,0.36585) -- (0.33333,0.33333) -- (0.37500,0.37500) -- (0.35294,0.41176) -- (0.38462,0.42308) --
(0.37931,0.44828) -- (0.40000,0.45000) -- (0.40000,0.46667) -- (0.41379,0.46552) -- (0.41538,0.47692) --
(0.42500,0.47500) -- (0.42697,0.48315) -- (0.43396,0.48113) -- (0.43590,0.48718) -- (0.44118,0.48529) --
(0.44295,0.48993) -- (0.50000,0.50000) -- (0.56410,0.48718) -- (0.56660,0.48405) -- (0.56604,0.48113) --
(0.57046,0.48369) -- (0.57482,0.48175) -- (0.57606,0.47880) -- (0.57450,0.47785) -- (0.57500,0.47500) --
(0.57801,0.47548) -- (0.57825,0.47745) -- (0.58011,0.47790) -- (0.58462,0.47692) -- (0.58824,0.47059) --
(0.58595,0.46950) -- (0.58621,0.46552) -- (0.59044,0.46570) -- (0.59108,0.46840) -- (0.59293,0.46750) --
(0.59527,0.46864) -- (0.60000,0.46667) -- (0.60294,0.46324) -- (0.60396,0.46040) -- (0.60258,0.45911) --
(0.60406,0.45685) -- (0.60054,0.45576) -- (0.60000,0.45000) -- (0.60615,0.44923) -- (0.60773,0.45304) --
(0.61026,0.45128) -- (0.61176,0.45294) -- (0.61746,0.45087) -- (0.62325,0.44469) -- (0.62472,0.44045) --
(0.62353,0.43922) -- (0.62500,0.43750) -- (0.62247,0.43596) -- (0.62400,0.43200) -- (0.61826,0.43154) --
(0.61538,0.42308) -- (0.62439,0.41951) -- (0.62832,0.42478) -- (0.63158,0.42105) -- (0.63462,0.42308) --
(0.63590,0.42051) -- (0.63798,0.42136) -- (0.64706,0.41176) -- (0.64956,0.40465) -- (0.65000,0.40000) --
(0.64849,0.39885) -- (0.64981,0.39689) -- (0.64719,0.39551) -- (0.64865,0.39189) -- (0.64368,0.39080) --
(0.64384,0.38356) -- (0.63448,0.38621) -- (0.62500,0.37500) -- (0.63636,0.36364) -- (0.64615,0.36923) --
(0.64878,0.36098) -- (0.65517,0.36207) -- (0.65538,0.35692) -- (0.65946,0.35676) -- (0.65904,0.35343) --
(0.66176,0.35294) -- (0.66122,0.35067) -- (0.66313,0.35013) -- (0.66260,0.34850) -- (0.66459,0.34633) --
(0.66667,0.33333) -- (0.66422,0.31927) -- (0.66174,0.31678) -- (0.66230,0.31475) -- (0.65989,0.31423) --
(0.66038,0.31132) -- (0.65684,0.31099) -- (0.65693,0.30657) -- (0.65145,0.30705) -- (0.65000,0.30000) --
(0.64138,0.30345) -- (0.63415,0.29268) -- (0.62353,0.30588) -- (0.60000,0.30000) -- (0.60274,0.27397) --
(0.62162,0.27027) -- (0.61538,0.25641) -- (0.62500,0.25000) -- (0.61878,0.24309) -- (0.62376,0.23762) --
(0.61887,0.23396) -- (0.62162,0.22973) -- (0.61789,0.22764) -- (0.61951,0.22439) -- (0.61663,0.22312) --
(0.61765,0.22059) -- (0.61538,0.21978) -- (0.61605,0.21777) -- (0.60000,0.20000) -- (0.62139,0.21098) --
(0.62321,0.20986) -- (0.62454,0.21190) -- (0.62680,0.21031) -- (0.62871,0.21287) -- (0.63158,0.21053) --
(0.63448,0.21379) -- (0.63813,0.21012) -- (0.64286,0.21429) -- (0.64740,0.20809) -- (0.65574,0.21311) --
(0.66055,0.20183) -- (0.67647,0.20588) -- (0.67692,0.18462) -- (0.70588,0.17647) -- (0.71622,0.20270) --
(0.70270,0.21622) -- (0.71538,0.22308) -- (0.71233,0.23288) -- (0.72018,0.23394) -- (0.72000,0.24000) --
(0.72485,0.23964) -- (0.72539,0.24352) -- (0.72857,0.24286) -- (0.72924,0.24549) -- (0.73145,0.24481) --
(0.73210,0.24668) -- (0.75000,0.25000) -- (0.76481,0.24776) -- (0.76735,0.24550) -- (0.76923,0.24615) --
(0.76990,0.24394) -- (0.77253,0.24464) -- (0.77317,0.24146) -- (0.77707,0.24204) -- (0.77737,0.23723) --
(0.78351,0.23711) -- (0.78235,0.22941) -- (0.79245,0.22642) -- (0.78571,0.21429) -- (0.80000,0.20000) --
(0.81416,0.21239) -- (0.81034,0.22414) -- (0.81951,0.22439) -- (0.82051,0.23077) -- (0.82521,0.22923) --
(0.82673,0.23267) -- (0.82936,0.23119) -- (0.83067,0.23323) -- (0.83228,0.23203) -- (0.83666,0.23317) --
(0.84615,0.23077) -- (0.85632,0.22414) -- (0.85758,0.22052) -- (0.86000,0.22000) -- (0.85912,0.21709) --
(0.86275,0.21569) -- (0.86038,0.21132) -- (0.86585,0.20732) -- (0.85906,0.20134) -- (0.86486,0.18919) --
(0.87647,0.19412) -- (0.87640,0.20225) -- (0.88217,0.20064) -- (0.88398,0.20442) -- (0.88662,0.20260) --
(0.88818,0.20447) -- (0.90000,0.20000) -- (0.90542,0.19420) -- (0.90716,0.19098) -- (0.90615,0.18923) --
(0.90830,0.18777) -- (0.90609,0.18528) -- (0.90909,0.18182) -- (0.90367,0.17890) -- (0.90566,0.16981) --
(0.91429,0.17143) -- (0.91538,0.17692) -- (0.91904,0.17505) -- (0.92075,0.17736) -- (0.92229,0.17580) --
(0.92358,0.17686) -- (0.92762,0.17514) -- (0.93350,0.16904) -- (0.93538,0.16308) -- (0.93357,0.16158) --
(0.93529,0.15882) -- (0.93115,0.15738) -- (0.93151,0.15068) -- (0.93787,0.15089) -- (0.93923,0.15470) --
(0.94164,0.15300) -- (0.94309,0.15447) -- (0.94692,0.15287) -- (0.95000,0.15000) -- (0.95225,0.14461) --
(0.95093,0.14191) -- (0.95197,0.13974) -- (0.94878,0.13902) -- (0.94845,0.13402) -- (0.95323,0.13363) --
(0.95455,0.13636) -- (0.95621,0.13491) -- (0.95882,0.13529) -- (0.96226,0.13208) -- (0.96360,0.12652) --
(0.96244,0.12589) -- (0.96309,0.12416) -- (0.96060,0.12383) -- (0.96000,0.12000) -- (0.96367,0.11938) --
(0.96486,0.12141) -- (0.97059,0.11765) -- (1.00000,0.00000) -- (0.97059,-0.11765) -- (0.96486,-0.12141) --
(0.96367,-0.11938) -- (0.96000,-0.12000) -- (0.96060,-0.12383) -- (0.96309,-0.12416) -- (0.96244,-0.12589) --
(0.96360,-0.12652) -- (0.96226,-0.13208) -- (0.95882,-0.13529) -- (0.95621,-0.13491) -- (0.95455,-0.13636) --
(0.95323,-0.13363) -- (0.94845,-0.13402) -- (0.94878,-0.13902) -- (0.95197,-0.13974) -- (0.95093,-0.14191) --
(0.95225,-0.14461) -- (0.95000,-0.15000) -- (0.94692,-0.15287) -- (0.94309,-0.15447) -- (0.94164,-0.15300) --
(0.93923,-0.15470) -- (0.93787,-0.15089) -- (0.93151,-0.15068) -- (0.93115,-0.15738) -- (0.93529,-0.15882) --
(0.93357,-0.16158) -- (0.93538,-0.16308) -- (0.93350,-0.16904) -- (0.92762,-0.17514) -- (0.92358,-0.17686) --
(0.92229,-0.17580) -- (0.92075,-0.17736) -- (0.91904,-0.17505) -- (0.91538,-0.17692) -- (0.91429,-0.17143) --
(0.90566,-0.16981) -- (0.90367,-0.17890) -- (0.90909,-0.18182) -- (0.90609,-0.18528) -- (0.90830,-0.18777) --
(0.90615,-0.18923) -- (0.90716,-0.19098) -- (0.90542,-0.19420) -- (0.90000,-0.20000) -- (0.88818,-0.20447) --
(0.88662,-0.20260) -- (0.88398,-0.20442) -- (0.88217,-0.20064) -- (0.87640,-0.20225) -- (0.87647,-0.19412) --
(0.86486,-0.18919) -- (0.85906,-0.20134) -- (0.86585,-0.20732) -- (0.86038,-0.21132) -- (0.86275,-0.21569) --
(0.85912,-0.21709) -- (0.86000,-0.22000) -- (0.85758,-0.22052) -- (0.85632,-0.22414) -- (0.84615,-0.23077) --
(0.83666,-0.23317) -- (0.83228,-0.23203) -- (0.83067,-0.23323) -- (0.82936,-0.23119) -- (0.82673,-0.23267) --
(0.82521,-0.22923) -- (0.82051,-0.23077) -- (0.81951,-0.22439) -- (0.81034,-0.22414) -- (0.81416,-0.21239) --
(0.80000,-0.20000) -- (0.78571,-0.21429) -- (0.79245,-0.22642) -- (0.78235,-0.22941) -- (0.78351,-0.23711) --
(0.77737,-0.23723) -- (0.77707,-0.24204) -- (0.77317,-0.24146) -- (0.77253,-0.24464) -- (0.76990,-0.24394) --
(0.76923,-0.24615) -- (0.76735,-0.24550) -- (0.76481,-0.24776) -- (0.75000,-0.25000) -- (0.73210,-0.24668) --
(0.73145,-0.24481) -- (0.72924,-0.24549) -- (0.72857,-0.24286) -- (0.72539,-0.24352) -- (0.72485,-0.23964) --
(0.72000,-0.24000) -- (0.72018,-0.23394) -- (0.71233,-0.23288) -- (0.71538,-0.22308) -- (0.70270,-0.21622) --
(0.71622,-0.20270) -- (0.70588,-0.17647) -- (0.67692,-0.18462) -- (0.67647,-0.20588) -- (0.66055,-0.20183) --
(0.65574,-0.21311) -- (0.64740,-0.20809) -- (0.64286,-0.21429) -- (0.63813,-0.21012) -- (0.63448,-0.21379) --
(0.63158,-0.21053) -- (0.62871,-0.21287) -- (0.62680,-0.21031) -- (0.62454,-0.21190) -- (0.62321,-0.20986) --
(0.62139,-0.21098) -- (0.60000,-0.20000) -- (0.61605,-0.21777) -- (0.61538,-0.21978) -- (0.61765,-0.22059) --
(0.61663,-0.22312) -- (0.61951,-0.22439) -- (0.61789,-0.22764) -- (0.62162,-0.22973) -- (0.61887,-0.23396) --
(0.62376,-0.23762) -- (0.61878,-0.24309) -- (0.62500,-0.25000) -- (0.61538,-0.25641) -- (0.62162,-0.27027) --
(0.60274,-0.27397) -- (0.60000,-0.30000) -- (0.62353,-0.30588) -- (0.63415,-0.29268) -- (0.64138,-0.30345) --
(0.65000,-0.30000) -- (0.65145,-0.30705) -- (0.65693,-0.30657) -- (0.65684,-0.31099) -- (0.66038,-0.31132) --
(0.65989,-0.31423) -- (0.66230,-0.31475) -- (0.66174,-0.31678) -- (0.66422,-0.31927) -- (0.66667,-0.33333) --
(0.66459,-0.34633) -- (0.66260,-0.34850) -- (0.66313,-0.35013) -- (0.66122,-0.35067) -- (0.66176,-0.35294) --
(0.65904,-0.35343) -- (0.65946,-0.35676) -- (0.65538,-0.35692) -- (0.65517,-0.36207) -- (0.64878,-0.36098) --
(0.64615,-0.36923) -- (0.63636,-0.36364) -- (0.62500,-0.37500) -- (0.63448,-0.38621) -- (0.64384,-0.38356) --
(0.64368,-0.39080) -- (0.64865,-0.39189) -- (0.64719,-0.39551) -- (0.64981,-0.39689) -- (0.64849,-0.39885) --
(0.65000,-0.40000) -- (0.64956,-0.40465) -- (0.64706,-0.41176) -- (0.63798,-0.42136) -- (0.63590,-0.42051) --
(0.63462,-0.42308) -- (0.63158,-0.42105) -- (0.62832,-0.42478) -- (0.62439,-0.41951) -- (0.61538,-0.42308) --
(0.61826,-0.43154) -- (0.62400,-0.43200) -- (0.62247,-0.43596) -- (0.62500,-0.43750) -- (0.62353,-0.43922) --
(0.62472,-0.44045) -- (0.62325,-0.44469) -- (0.61746,-0.45087) -- (0.61176,-0.45294) -- (0.61026,-0.45128) --
(0.60773,-0.45304) -- (0.60615,-0.44923) -- (0.60000,-0.45000) -- (0.60054,-0.45576) -- (0.60406,-0.45685) --
(0.60258,-0.45911) -- (0.60396,-0.46040) -- (0.60294,-0.46324) -- (0.60000,-0.46667) -- (0.59527,-0.46864) --
(0.59293,-0.46750) -- (0.59108,-0.46840) -- (0.59044,-0.46570) -- (0.58621,-0.46552) -- (0.58595,-0.46950) --
(0.58824,-0.47059) -- (0.58462,-0.47692) -- (0.58011,-0.47790) -- (0.57825,-0.47745) -- (0.57801,-0.47548) --
(0.57500,-0.47500) -- (0.57450,-0.47785) -- (0.57606,-0.47880) -- (0.57482,-0.48175) -- (0.57046,-0.48369) --
(0.56604,-0.48113) -- (0.56660,-0.48405) -- (0.56410,-0.48718) -- (0.50000,-0.50000) -- (0.44295,-0.48993) --
(0.44118,-0.48529) -- (0.43590,-0.48718) -- (0.43396,-0.48113) -- (0.42697,-0.48315) -- (0.42500,-0.47500) --
(0.41538,-0.47692) -- (0.41379,-0.46552) -- (0.40000,-0.46667) -- (0.40000,-0.45000) -- (0.37931,-0.44828) --
(0.38462,-0.42308) -- (0.35294,-0.41176) -- (0.37500,-0.37500) -- (0.33333,-0.33333) -- (0.29268,-0.36585) --
(0.30000,-0.40000) -- (0.27397,-0.39726) -- (0.26829,-0.41463) -- (0.25600,-0.40800) -- (0.25000,-0.41667) --
(0.24365,-0.41117) -- (0.23894,-0.41593) -- (0.23529,-0.41176) -- (0.23171,-0.41463) -- (0.22943,-0.41147) --
(0.22667,-0.41333) -- (0.22514,-0.41088) -- (0.22297,-0.41216) -- (0.20000,-0.40000) -- (0.18333,-0.38333) --
(0.18377,-0.38132) -- (0.18149,-0.38078) -- (0.18218,-0.37822) -- (0.17925,-0.37736) -- (0.18037,-0.37401) --
(0.17647,-0.37255) -- (0.17844,-0.36803) -- (0.17308,-0.36538) -- (0.17680,-0.35912) -- (0.16923,-0.35385) --
(0.17699,-0.34513) -- (0.16667,-0.33333) -- (0.18462,-0.32308) -- (0.17647,-0.29412) -- (0.15000,-0.30000) --
(0.14634,-0.31707) -- (0.13514,-0.31081) -- (0.12941,-0.31765) -- (0.12500,-0.31250) -- (0.12081,-0.31544) --
(0.11881,-0.31188) -- (0.11588,-0.31330) -- (0.11486,-0.31081) -- (0.11276,-0.31157) -- (0.11220,-0.30976) --
(0.10909,-0.30909) -- (0.10000,-0.30000) -- (0.09415,-0.28959) -- (0.09426,-0.28689) -- (0.09291,-0.28606) --
(0.09392,-0.28453) -- (0.09215,-0.28328) -- (0.09375,-0.28125) -- (0.09137,-0.27919) -- (0.09412,-0.27647) --
(0.09091,-0.27273) -- (0.09615,-0.26923) -- (0.09231,-0.26154) -- (0.10345,-0.25862) -- (0.10345,-0.24138) --
(0.08759,-0.24088) -- (0.08333,-0.25000) -- (0.07782,-0.24514) -- (0.07383,-0.24832) -- (0.07191,-0.24494) --
(0.06923,-0.24615) -- (0.06847,-0.24394) -- (0.06667,-0.24444) -- (0.06322,-0.24138) -- (0.05882,-0.23529) --
(0.05588,-0.22647) -- (0.05680,-0.22367) -- (0.05556,-0.22222) -- (0.05745,-0.22083) -- (0.05584,-0.21827) --
(0.05935,-0.21662) -- (0.05769,-0.21154) -- (0.06486,-0.21081) -- (0.06667,-0.20000) -- (0.05660,-0.19811) --
(0.05310,-0.20354) -- (0.05000,-0.20000) -- (0.04721,-0.20172) -- (0.04624,-0.19942) -- (0.04293,-0.19873) --
(0.03846,-0.19231) -- (0.03711,-0.18351) -- (0.03846,-0.18269) -- (0.03754,-0.18089) -- (0.04000,-0.18000) --
(0.03922,-0.17647) -- (0.04412,-0.17647) -- (0.04615,-0.16923) -- (0.03934,-0.16721) -- (0.03659,-0.17073) --
(0.03466,-0.16811) -- (0.03264,-0.16914) -- (0.03082,-0.16781) -- (0.02703,-0.16216) -- (0.02689,-0.15403) --
(0.02869,-0.15352) -- (0.02830,-0.15094) -- (0.03183,-0.15119) -- (0.03371,-0.14607) -- (0.02885,-0.14423) --
(0.02667,-0.14667) -- (0.02190,-0.14355) -- (0.01980,-0.13531) -- (0.02135,-0.13167) -- (0.02400,-0.13200) --
(0.02564,-0.12821) -- (0.02202,-0.12661) -- (0.02027,-0.12838) -- (0.01538,-0.12308) -- (0.00000,-0.00000) -- cycle%
}
\newcommand{\TSbasegappath}{%
(0.60000,0.20000) -- (0.58280,0.18153) -- (0.58348,0.17926) -- (0.58159,0.17912) -- (0.58066,0.17763) --
(0.58199,0.17552) -- (0.57983,0.17537) -- (0.57865,0.17416) -- (0.57881,0.17150) -- (0.57973,0.17162) --
(0.58044,0.17035) -- (0.57705,0.16952) -- (0.57577,0.16639) -- (0.57664,0.16423) -- (0.57793,0.16457) --
(0.57919,0.16290) -- (0.57743,0.16150) -- (0.57624,0.16238) -- (0.57579,0.16137) -- (0.57503,0.16159) --
(0.57304,0.15699) -- (0.57507,0.15297) -- (0.57692,0.15385) -- (0.57931,0.15172) -- (0.57712,0.14905) --
(0.57500,0.15000) -- (0.57463,0.14829) -- (0.57336,0.14840) -- (0.57143,0.14286) -- (0.57297,0.13784) --
(0.57400,0.13782) -- (0.57412,0.13647) -- (0.57584,0.13691) -- (0.57692,0.13462) -- (0.57946,0.13692) --
(0.58427,0.13483) -- (0.58235,0.12941) -- (0.57838,0.12973) -- (0.57877,0.12671) -- (0.57658,0.12613) --
(0.57725,0.12446) -- (0.57598,0.12383) -- (0.57659,0.12283) -- (0.57580,0.12229) -- (0.57582,0.11981) --
(0.57692,0.11538) -- (0.57955,0.11118) -- (0.58161,0.11010) -- (0.58182,0.10909) -- (0.58302,0.10943) --
(0.58355,0.10797) -- (0.58529,0.10882) -- (0.58667,0.10667) -- (0.58911,0.10891) -- (0.59292,0.10619) --
(0.59483,0.11207) -- (0.60377,0.11321) -- (0.60622,0.10363) -- (0.60000,0.10000) -- (0.60383,0.09585) --
(0.60116,0.09249) -- (0.60412,0.09072) -- (0.60294,0.08824) -- (0.60508,0.08745) -- (0.60453,0.08564) --
(0.60609,0.08528) -- (0.60584,0.08394) -- (0.60701,0.08378) -- (0.60690,0.08276) -- (0.61538,0.07692) --
(0.60526,0.07895) -- (0.60460,0.07816) -- (0.60367,0.07890) -- (0.60287,0.07779) -- (0.60152,0.07868) --
(0.60057,0.07703) -- (0.59851,0.07807) -- (0.59748,0.07547) -- (0.59412,0.07647) -- (0.59344,0.07213) --
(0.58763,0.07216) -- (0.58919,0.06486) -- (0.58000,0.06000) -- (0.57466,0.06787) -- (0.57798,0.07339) --
(0.57326,0.07455) -- (0.57339,0.07798) -- (0.57078,0.07763) -- (0.57029,0.07958) -- (0.56878,0.07902) --
(0.56826,0.08020) -- (0.56731,0.07971) -- (0.56686,0.08047) -- (0.56000,0.08000) -- (0.55568,0.07801) --
(0.55362,0.07641) -- (0.55369,0.07540) -- (0.55248,0.07525) -- (0.55278,0.07378) -- (0.55096,0.07325) --
(0.55191,0.07104) -- (0.54913,0.06936) -- (0.55205,0.06625) -- (0.54878,0.06098) -- (0.54377,0.06366) --
(0.54404,0.06736) -- (0.54136,0.06676) -- (0.54061,0.06853) -- (0.53937,0.06774) -- (0.53869,0.06861) --
(0.53333,0.06667) -- (0.52974,0.06134) -- (0.53068,0.06028) -- (0.52941,0.05882) -- (0.53167,0.05758) --
(0.53077,0.05385) -- (0.52727,0.05455) -- (0.52681,0.05678) -- (0.52186,0.05594) -- (0.51963,0.05342) --
(0.51900,0.05107) -- (0.51972,0.05052) -- (0.51910,0.04944) -- (0.52070,0.04893) -- (0.52062,0.04639) --
(0.51823,0.04641) -- (0.51767,0.04782) -- (0.51509,0.04717) -- (0.51306,0.04386) -- (0.51460,0.04015) --
(0.51292,0.03994) -- (0.51241,0.04088) -- (0.50980,0.03922) -- (0.50947,0.03728) -- (0.51081,0.03514) --
(0.50790,0.03494) -- (0.50711,0.03302) -- (0.50830,0.03112) -- (0.50701,0.03133) -- (0.50566,0.03019) --
(0.50000,0.00000) -- (0.49434,0.03019) -- (0.49299,0.03133) -- (0.49170,0.03112) -- (0.49289,0.03302) --
(0.49210,0.03494) -- (0.48919,0.03514) -- (0.49053,0.03728) -- (0.49020,0.03922) -- (0.48759,0.04088) --
(0.48708,0.03994) -- (0.48540,0.04015) -- (0.48694,0.04386) -- (0.48491,0.04717) -- (0.48233,0.04782) --
(0.48177,0.04641) -- (0.47938,0.04639) -- (0.47930,0.04893) -- (0.48090,0.04944) -- (0.48028,0.05052) --
(0.48100,0.05107) -- (0.48037,0.05342) -- (0.47814,0.05594) -- (0.47319,0.05678) -- (0.47273,0.05455) --
(0.46923,0.05385) -- (0.46833,0.05758) -- (0.47059,0.05882) -- (0.46932,0.06028) -- (0.47026,0.06134) --
(0.46667,0.06667) -- (0.46131,0.06861) -- (0.46063,0.06774) -- (0.45939,0.06853) -- (0.45864,0.06676) --
(0.45596,0.06736) -- (0.45623,0.06366) -- (0.45122,0.06098) -- (0.44795,0.06625) -- (0.45087,0.06936) --
(0.44809,0.07104) -- (0.44904,0.07325) -- (0.44722,0.07378) -- (0.44752,0.07525) -- (0.44631,0.07540) --
(0.44638,0.07641) -- (0.44432,0.07801) -- (0.44000,0.08000) -- (0.43314,0.08047) -- (0.43269,0.07971) --
(0.43174,0.08020) -- (0.43122,0.07902) -- (0.42971,0.07958) -- (0.42922,0.07763) -- (0.42661,0.07798) --
(0.42674,0.07455) -- (0.42202,0.07339) -- (0.42534,0.06787) -- (0.42000,0.06000) -- (0.41081,0.06486) --
(0.41237,0.07216) -- (0.40656,0.07213) -- (0.40588,0.07647) -- (0.40252,0.07547) -- (0.40149,0.07807) --
(0.39943,0.07703) -- (0.39848,0.07868) -- (0.39713,0.07779) -- (0.39633,0.07890) -- (0.39540,0.07816) --
(0.39474,0.07895) -- (0.38462,0.07692) -- (0.39310,0.08276) -- (0.39299,0.08378) -- (0.39416,0.08394) --
(0.39391,0.08528) -- (0.39547,0.08564) -- (0.39492,0.08745) -- (0.39706,0.08824) -- (0.39588,0.09072) --
(0.39884,0.09249) -- (0.39617,0.09585) -- (0.40000,0.10000) -- (0.39378,0.10363) -- (0.39623,0.11321) --
(0.40517,0.11207) -- (0.40708,0.10619) -- (0.41089,0.10891) -- (0.41333,0.10667) -- (0.41471,0.10882) --
(0.41645,0.10797) -- (0.41698,0.10943) -- (0.41818,0.10909) -- (0.41839,0.11010) -- (0.42045,0.11118) --
(0.42308,0.11538) -- (0.42418,0.11981) -- (0.42420,0.12229) -- (0.42341,0.12283) -- (0.42402,0.12383) --
(0.42275,0.12446) -- (0.42342,0.12613) -- (0.42123,0.12671) -- (0.42162,0.12973) -- (0.41765,0.12941) --
(0.41573,0.13483) -- (0.42054,0.13692) -- (0.42308,0.13462) -- (0.42416,0.13691) -- (0.42588,0.13647) --
(0.42600,0.13782) -- (0.42703,0.13784) -- (0.42857,0.14286) -- (0.42664,0.14840) -- (0.42537,0.14829) --
(0.42500,0.15000) -- (0.42288,0.14905) -- (0.42069,0.15172) -- (0.42308,0.15385) -- (0.42493,0.15297) --
(0.42696,0.15699) -- (0.42497,0.16159) -- (0.42421,0.16137) -- (0.42376,0.16238) -- (0.42257,0.16150) --
(0.42081,0.16290) -- (0.42207,0.16457) -- (0.42336,0.16423) -- (0.42423,0.16639) -- (0.42295,0.16952) --
(0.41956,0.17035) -- (0.42027,0.17162) -- (0.42119,0.17150) -- (0.42135,0.17416) -- (0.42017,0.17537) --
(0.41801,0.17552) -- (0.41934,0.17763) -- (0.41841,0.17912) -- (0.41652,0.17926) -- (0.41720,0.18153) --
(0.40000,0.20000) -- (0.42271,0.18927) -- (0.42461,0.19064) -- (0.42535,0.18892) -- (0.42692,0.18852) --
(0.42857,0.19048) -- (0.42943,0.18853) -- (0.43094,0.18785) -- (0.43333,0.18889) -- (0.43291,0.18969) --
(0.43385,0.19077) -- (0.43575,0.18794) -- (0.43905,0.18784) -- (0.44071,0.18938) -- (0.43996,0.19043) --
(0.44105,0.19214) -- (0.44290,0.19104) -- (0.44253,0.18966) -- (0.44365,0.18883) -- (0.44849,0.18867) --
(0.45135,0.19189) -- (0.44993,0.19323) -- (0.45098,0.19608) -- (0.45410,0.19508) -- (0.45401,0.19288) --
(0.45564,0.19316) -- (0.45600,0.19200) -- (0.46154,0.19231) -- (0.46532,0.19546) -- (0.46496,0.19635) --
(0.46608,0.19694) -- (0.46509,0.19825) -- (0.46667,0.20000) -- (0.46380,0.20136) -- (0.46392,0.20619) --
(0.46917,0.20643) -- (0.47030,0.20297) -- (0.47270,0.20437) -- (0.47397,0.20274) -- (0.47512,0.20390) --
(0.47611,0.20307) -- (0.48276,0.20690) -- (0.48524,0.21056) -- (0.48613,0.21314) -- (0.48543,0.21399) --
(0.48643,0.21493) -- (0.48512,0.21604) -- (0.48638,0.21790) -- (0.48373,0.21909) -- (0.48462,0.22308) --
(0.47925,0.22264) -- (0.47541,0.22951) -- (0.48230,0.23451) -- (0.48718,0.23077) -- (0.48919,0.23514) --
(0.49268,0.23415) -- (0.49308,0.23702) -- (0.49538,0.23692) -- (0.49529,0.23882) -- (0.49686,0.23899) --
(0.49663,0.24030) -- (0.49829,0.24173) -- (0.50000,0.25000) -- (0.50171,0.24173) -- (0.50337,0.24030) --
(0.50314,0.23899) -- (0.50471,0.23882) -- (0.50462,0.23692) -- (0.50692,0.23702) -- (0.50732,0.23415) --
(0.51081,0.23514) -- (0.51282,0.23077) -- (0.51770,0.23451) -- (0.52459,0.22951) -- (0.52075,0.22264) --
(0.51538,0.22308) -- (0.51627,0.21909) -- (0.51362,0.21790) -- (0.51488,0.21604) -- (0.51357,0.21493) --
(0.51457,0.21399) -- (0.51387,0.21314) -- (0.51476,0.21056) -- (0.51724,0.20690) -- (0.52389,0.20307) --
(0.52488,0.20390) -- (0.52603,0.20274) -- (0.52730,0.20437) -- (0.52970,0.20297) -- (0.53083,0.20643) --
(0.53608,0.20619) -- (0.53620,0.20136) -- (0.53333,0.20000) -- (0.53491,0.19825) -- (0.53392,0.19694) --
(0.53504,0.19635) -- (0.53468,0.19546) -- (0.53846,0.19231) -- (0.54400,0.19200) -- (0.54436,0.19316) --
(0.54599,0.19288) -- (0.54590,0.19508) -- (0.54902,0.19608) -- (0.55007,0.19323) -- (0.54865,0.19189) --
(0.55151,0.18867) -- (0.55635,0.18883) -- (0.55747,0.18966) -- (0.55710,0.19104) -- (0.55895,0.19214) --
(0.56004,0.19043) -- (0.55929,0.18938) -- (0.56095,0.18784) -- (0.56425,0.18794) -- (0.56615,0.19077) --
(0.56709,0.18969) -- (0.56667,0.18889) -- (0.56906,0.18785) -- (0.57057,0.18853) -- (0.57143,0.19048) --
(0.57308,0.18852) -- (0.57465,0.18892) -- (0.57539,0.19064) -- (0.57729,0.18927) -- (0.60000,0.20000) -- cycle%
}
\newcommand{\TSimageonezeropath}{%
(1.00000,0.00000) -- (0.97059,0.11765) -- (0.96809,0.12033) -- (0.96703,0.12088) -- (0.96606,0.12018) --
(0.96486,0.12141) -- (0.96367,0.11938) -- (0.96000,0.12000) -- (0.96060,0.12383) -- (0.96309,0.12416) --
(0.96244,0.12589) -- (0.96360,0.12652) -- (0.96322,0.12998) -- (0.96015,0.13443) -- (0.95740,0.13590) --
(0.95621,0.13491) -- (0.95455,0.13636) -- (0.95323,0.13363) -- (0.94845,0.13402) -- (0.94878,0.13902) --
(0.95197,0.13974) -- (0.95093,0.14191) -- (0.95238,0.14286) -- (0.95151,0.14388) -- (0.95225,0.14461) --
(0.95150,0.14735) -- (0.94779,0.15225) -- (0.94505,0.15385) -- (0.94404,0.15321) -- (0.94309,0.15447) --
(0.94164,0.15300) -- (0.93923,0.15470) -- (0.93787,0.15089) -- (0.93151,0.15068) -- (0.93115,0.15738) --
(0.93529,0.15882) -- (0.93357,0.16158) -- (0.93538,0.16308) -- (0.93405,0.16432) -- (0.93494,0.16543) --
(0.93400,0.16608) -- (0.93409,0.16784) -- (0.93103,0.17241) -- (0.92358,0.17686) -- (0.92229,0.17580) --
(0.92075,0.17736) -- (0.91904,0.17505) -- (0.91538,0.17692) -- (0.91429,0.17143) -- (0.90566,0.16981) --
(0.90367,0.17890) -- (0.90909,0.18182) -- (0.90609,0.18528) -- (0.90830,0.18777) -- (0.90615,0.18923) --
(0.90716,0.19098) -- (0.90568,0.19168) -- (0.90619,0.19292) -- (0.90514,0.19330) -- (0.90431,0.19576) --
(0.90000,0.20000) -- (0.89240,0.20373) -- (0.89152,0.20310) -- (0.89072,0.20412) -- (0.88955,0.20309) --
(0.88818,0.20447) -- (0.88662,0.20260) -- (0.88398,0.20442) -- (0.88217,0.20064) -- (0.87640,0.20225) --
(0.87647,0.19412) -- (0.86486,0.18919) -- (0.85906,0.20134) -- (0.86585,0.20732) -- (0.86038,0.21132) --
(0.86275,0.21569) -- (0.85912,0.21709) -- (0.86000,0.22000) -- (0.85758,0.22052) -- (0.85791,0.22252) --
(0.85622,0.22270) -- (0.85632,0.22414) -- (0.85508,0.22418) -- (0.85412,0.22606) -- (0.84615,0.23077) --
(0.83666,0.23317) -- (0.83440,0.23239) -- (0.83333,0.23333) -- (0.83228,0.23203) -- (0.83067,0.23323) --
(0.82936,0.23119) -- (0.82673,0.23267) -- (0.82521,0.22923) -- (0.82051,0.23077) -- (0.81951,0.22439) --
(0.81034,0.22414) -- (0.81416,0.21239) -- (0.80000,0.20000) -- (0.78571,0.21429) -- (0.79245,0.22642) --
(0.78235,0.22941) -- (0.78351,0.23711) -- (0.77737,0.23723) -- (0.77707,0.24204) -- (0.77317,0.24146) --
(0.77253,0.24464) -- (0.76990,0.24394) -- (0.76923,0.24615) -- (0.76735,0.24550) -- (0.76674,0.24711) --
(0.76535,0.24653) -- (0.76481,0.24776) -- (0.75000,0.25000) -- (0.73428,0.24746) -- (0.73371,0.24607) --
(0.73210,0.24668) -- (0.73145,0.24481) -- (0.72924,0.24549) -- (0.72857,0.24286) -- (0.72539,0.24352) --
(0.72485,0.23964) -- (0.72000,0.24000) -- (0.72018,0.23394) -- (0.71233,0.23288) -- (0.71538,0.22308) --
(0.70270,0.21622) -- (0.71622,0.20270) -- (0.70588,0.17647) -- (0.67692,0.18462) -- (0.67647,0.20588) --
(0.66055,0.20183) -- (0.65574,0.21311) -- (0.64740,0.20809) -- (0.64286,0.21429) -- (0.63813,0.21012) --
(0.63448,0.21379) -- (0.63158,0.21053) -- (0.62871,0.21287) -- (0.62680,0.21031) -- (0.62454,0.21190) --
(0.62321,0.20986) -- (0.62139,0.21098) -- (0.60000,0.20000) -- (0.58280,0.18153) -- (0.58348,0.17926) --
(0.58159,0.17912) -- (0.58066,0.17763) -- (0.58199,0.17552) -- (0.57983,0.17537) -- (0.57865,0.17416) --
(0.57881,0.17150) -- (0.57973,0.17162) -- (0.58044,0.17035) -- (0.57705,0.16952) -- (0.57577,0.16639) --
(0.57664,0.16423) -- (0.57793,0.16457) -- (0.57919,0.16290) -- (0.57743,0.16150) -- (0.57624,0.16238) --
(0.57579,0.16137) -- (0.57503,0.16159) -- (0.57304,0.15699) -- (0.57507,0.15297) -- (0.57692,0.15385) --
(0.57931,0.15172) -- (0.57712,0.14905) -- (0.57500,0.15000) -- (0.57463,0.14829) -- (0.57336,0.14840) --
(0.57143,0.14286) -- (0.57297,0.13784) -- (0.57400,0.13782) -- (0.57412,0.13647) -- (0.57584,0.13691) --
(0.57692,0.13462) -- (0.57946,0.13692) -- (0.58427,0.13483) -- (0.58235,0.12941) -- (0.57838,0.12973) --
(0.57877,0.12671) -- (0.57658,0.12613) -- (0.57725,0.12446) -- (0.57598,0.12383) -- (0.57659,0.12283) --
(0.57580,0.12229) -- (0.57582,0.11981) -- (0.57692,0.11538) -- (0.57955,0.11118) -- (0.58161,0.11010) --
(0.58182,0.10909) -- (0.58302,0.10943) -- (0.58355,0.10797) -- (0.58529,0.10882) -- (0.58667,0.10667) --
(0.58911,0.10891) -- (0.59292,0.10619) -- (0.59483,0.11207) -- (0.60377,0.11321) -- (0.60622,0.10363) --
(0.60000,0.10000) -- (0.60383,0.09585) -- (0.60116,0.09249) -- (0.60412,0.09072) -- (0.60294,0.08824) --
(0.60508,0.08745) -- (0.60453,0.08564) -- (0.60609,0.08528) -- (0.60584,0.08394) -- (0.60701,0.08378) --
(0.60690,0.08276) -- (0.61538,0.07692) -- (0.60526,0.07895) -- (0.60460,0.07816) -- (0.60367,0.07890) --
(0.60287,0.07779) -- (0.60152,0.07868) -- (0.60057,0.07703) -- (0.59851,0.07807) -- (0.59748,0.07547) --
(0.59412,0.07647) -- (0.59344,0.07213) -- (0.58763,0.07216) -- (0.58919,0.06486) -- (0.58000,0.06000) --
(0.57466,0.06787) -- (0.57798,0.07339) -- (0.57326,0.07455) -- (0.57339,0.07798) -- (0.57078,0.07763) --
(0.57029,0.07958) -- (0.56878,0.07902) -- (0.56826,0.08020) -- (0.56731,0.07971) -- (0.56686,0.08047) --
(0.56000,0.08000) -- (0.55568,0.07801) -- (0.55362,0.07641) -- (0.55369,0.07540) -- (0.55248,0.07525) --
(0.55278,0.07378) -- (0.55096,0.07325) -- (0.55191,0.07104) -- (0.54913,0.06936) -- (0.55205,0.06625) --
(0.54878,0.06098) -- (0.54377,0.06366) -- (0.54404,0.06736) -- (0.54136,0.06676) -- (0.54061,0.06853) --
(0.53937,0.06774) -- (0.53869,0.06861) -- (0.53333,0.06667) -- (0.52974,0.06134) -- (0.53068,0.06028) --
(0.52941,0.05882) -- (0.53167,0.05758) -- (0.53077,0.05385) -- (0.52727,0.05455) -- (0.52681,0.05678) --
(0.52186,0.05594) -- (0.51963,0.05342) -- (0.51900,0.05107) -- (0.51972,0.05052) -- (0.51910,0.04944) --
(0.52070,0.04893) -- (0.52062,0.04639) -- (0.51823,0.04641) -- (0.51767,0.04782) -- (0.51509,0.04717) --
(0.51306,0.04386) -- (0.51460,0.04015) -- (0.51292,0.03994) -- (0.51241,0.04088) -- (0.50980,0.03922) --
(0.50947,0.03728) -- (0.51081,0.03514) -- (0.50790,0.03494) -- (0.50711,0.03302) -- (0.50830,0.03112) --
(0.50701,0.03133) -- (0.50566,0.03019) -- (0.50000,0.00000) -- (0.50566,-0.03019) -- (0.50701,-0.03133) --
(0.50830,-0.03112) -- (0.50711,-0.03302) -- (0.50790,-0.03494) -- (0.51081,-0.03514) -- (0.50947,-0.03728) --
(0.50980,-0.03922) -- (0.51241,-0.04088) -- (0.51292,-0.03994) -- (0.51460,-0.04015) -- (0.51306,-0.04386) --
(0.51509,-0.04717) -- (0.51767,-0.04782) -- (0.51823,-0.04641) -- (0.52062,-0.04639) -- (0.52070,-0.04893) --
(0.51910,-0.04944) -- (0.51972,-0.05052) -- (0.51900,-0.05107) -- (0.51963,-0.05342) -- (0.52186,-0.05594) --
(0.52681,-0.05678) -- (0.52727,-0.05455) -- (0.53077,-0.05385) -- (0.53167,-0.05758) -- (0.52941,-0.05882) --
(0.53068,-0.06028) -- (0.52974,-0.06134) -- (0.53333,-0.06667) -- (0.53869,-0.06861) -- (0.53937,-0.06774) --
(0.54061,-0.06853) -- (0.54136,-0.06676) -- (0.54404,-0.06736) -- (0.54377,-0.06366) -- (0.54878,-0.06098) --
(0.55205,-0.06625) -- (0.54913,-0.06936) -- (0.55191,-0.07104) -- (0.55096,-0.07325) -- (0.55278,-0.07378) --
(0.55248,-0.07525) -- (0.55369,-0.07540) -- (0.55362,-0.07641) -- (0.55568,-0.07801) -- (0.56000,-0.08000) --
(0.56686,-0.08047) -- (0.56731,-0.07971) -- (0.56826,-0.08020) -- (0.56878,-0.07902) -- (0.57029,-0.07958) --
(0.57078,-0.07763) -- (0.57339,-0.07798) -- (0.57326,-0.07455) -- (0.57798,-0.07339) -- (0.57466,-0.06787) --
(0.58000,-0.06000) -- (0.58919,-0.06486) -- (0.58763,-0.07216) -- (0.59344,-0.07213) -- (0.59412,-0.07647) --
(0.59748,-0.07547) -- (0.59851,-0.07807) -- (0.60057,-0.07703) -- (0.60152,-0.07868) -- (0.60287,-0.07779) --
(0.60367,-0.07890) -- (0.60460,-0.07816) -- (0.60526,-0.07895) -- (0.61538,-0.07692) -- (0.60690,-0.08276) --
(0.60701,-0.08378) -- (0.60584,-0.08394) -- (0.60609,-0.08528) -- (0.60453,-0.08564) -- (0.60508,-0.08745) --
(0.60294,-0.08824) -- (0.60412,-0.09072) -- (0.60116,-0.09249) -- (0.60383,-0.09585) -- (0.60000,-0.10000) --
(0.60622,-0.10363) -- (0.60377,-0.11321) -- (0.59483,-0.11207) -- (0.59292,-0.10619) -- (0.58911,-0.10891) --
(0.58667,-0.10667) -- (0.58529,-0.10882) -- (0.58355,-0.10797) -- (0.58302,-0.10943) -- (0.58182,-0.10909) --
(0.58161,-0.11010) -- (0.57955,-0.11118) -- (0.57692,-0.11538) -- (0.57582,-0.11981) -- (0.57580,-0.12229) --
(0.57659,-0.12283) -- (0.57598,-0.12383) -- (0.57725,-0.12446) -- (0.57658,-0.12613) -- (0.57877,-0.12671) --
(0.57838,-0.12973) -- (0.58235,-0.12941) -- (0.58427,-0.13483) -- (0.57946,-0.13692) -- (0.57692,-0.13462) --
(0.57584,-0.13691) -- (0.57412,-0.13647) -- (0.57400,-0.13782) -- (0.57297,-0.13784) -- (0.57143,-0.14286) --
(0.57336,-0.14840) -- (0.57463,-0.14829) -- (0.57500,-0.15000) -- (0.57712,-0.14905) -- (0.57931,-0.15172) --
(0.57692,-0.15385) -- (0.57507,-0.15297) -- (0.57304,-0.15699) -- (0.57503,-0.16159) -- (0.57579,-0.16137) --
(0.57624,-0.16238) -- (0.57743,-0.16150) -- (0.57919,-0.16290) -- (0.57793,-0.16457) -- (0.57664,-0.16423) --
(0.57577,-0.16639) -- (0.57705,-0.16952) -- (0.58044,-0.17035) -- (0.57973,-0.17162) -- (0.57881,-0.17150) --
(0.57865,-0.17416) -- (0.57983,-0.17537) -- (0.58199,-0.17552) -- (0.58066,-0.17763) -- (0.58159,-0.17912) --
(0.58348,-0.17926) -- (0.58280,-0.18153) -- (0.60000,-0.20000) -- (0.62139,-0.21098) -- (0.62321,-0.20986) --
(0.62454,-0.21190) -- (0.62680,-0.21031) -- (0.62871,-0.21287) -- (0.63158,-0.21053) -- (0.63448,-0.21379) --
(0.63813,-0.21012) -- (0.64286,-0.21429) -- (0.64740,-0.20809) -- (0.65574,-0.21311) -- (0.66055,-0.20183) --
(0.67647,-0.20588) -- (0.67692,-0.18462) -- (0.70588,-0.17647) -- (0.71622,-0.20270) -- (0.70270,-0.21622) --
(0.71538,-0.22308) -- (0.71233,-0.23288) -- (0.72018,-0.23394) -- (0.72000,-0.24000) -- (0.72485,-0.23964) --
(0.72539,-0.24352) -- (0.72857,-0.24286) -- (0.72924,-0.24549) -- (0.73145,-0.24481) -- (0.73210,-0.24668) --
(0.73371,-0.24607) -- (0.73428,-0.24746) -- (0.75000,-0.25000) -- (0.76481,-0.24776) -- (0.76535,-0.24653) --
(0.76674,-0.24711) -- (0.76735,-0.24550) -- (0.76923,-0.24615) -- (0.76990,-0.24394) -- (0.77253,-0.24464) --
(0.77317,-0.24146) -- (0.77707,-0.24204) -- (0.77737,-0.23723) -- (0.78351,-0.23711) -- (0.78235,-0.22941) --
(0.79245,-0.22642) -- (0.78571,-0.21429) -- (0.80000,-0.20000) -- (0.81416,-0.21239) -- (0.81034,-0.22414) --
(0.81951,-0.22439) -- (0.82051,-0.23077) -- (0.82521,-0.22923) -- (0.82673,-0.23267) -- (0.82936,-0.23119) --
(0.83067,-0.23323) -- (0.83228,-0.23203) -- (0.83333,-0.23333) -- (0.83440,-0.23239) -- (0.83666,-0.23317) --
(0.84615,-0.23077) -- (0.85412,-0.22606) -- (0.85508,-0.22418) -- (0.85632,-0.22414) -- (0.85622,-0.22270) --
(0.85791,-0.22252) -- (0.85758,-0.22052) -- (0.86000,-0.22000) -- (0.85912,-0.21709) -- (0.86275,-0.21569) --
(0.86038,-0.21132) -- (0.86585,-0.20732) -- (0.85906,-0.20134) -- (0.86486,-0.18919) -- (0.87647,-0.19412) --
(0.87640,-0.20225) -- (0.88217,-0.20064) -- (0.88398,-0.20442) -- (0.88662,-0.20260) -- (0.88818,-0.20447) --
(0.88955,-0.20309) -- (0.89072,-0.20412) -- (0.89152,-0.20310) -- (0.89240,-0.20373) -- (0.90000,-0.20000) --
(0.90431,-0.19576) -- (0.90514,-0.19330) -- (0.90619,-0.19292) -- (0.90568,-0.19168) -- (0.90716,-0.19098) --
(0.90615,-0.18923) -- (0.90830,-0.18777) -- (0.90609,-0.18528) -- (0.90909,-0.18182) -- (0.90367,-0.17890) --
(0.90566,-0.16981) -- (0.91429,-0.17143) -- (0.91538,-0.17692) -- (0.91904,-0.17505) -- (0.92075,-0.17736) --
(0.92229,-0.17580) -- (0.92358,-0.17686) -- (0.93103,-0.17241) -- (0.93409,-0.16784) -- (0.93400,-0.16608) --
(0.93494,-0.16543) -- (0.93405,-0.16432) -- (0.93538,-0.16308) -- (0.93357,-0.16158) -- (0.93529,-0.15882) --
(0.93115,-0.15738) -- (0.93151,-0.15068) -- (0.93787,-0.15089) -- (0.93923,-0.15470) -- (0.94164,-0.15300) --
(0.94309,-0.15447) -- (0.94404,-0.15321) -- (0.94505,-0.15385) -- (0.94779,-0.15225) -- (0.95150,-0.14735) --
(0.95225,-0.14461) -- (0.95151,-0.14388) -- (0.95238,-0.14286) -- (0.95093,-0.14191) -- (0.95197,-0.13974) --
(0.94878,-0.13902) -- (0.94845,-0.13402) -- (0.95323,-0.13363) -- (0.95455,-0.13636) -- (0.95621,-0.13491) --
(0.95740,-0.13590) -- (0.96015,-0.13443) -- (0.96322,-0.12998) -- (0.96360,-0.12652) -- (0.96244,-0.12589) --
(0.96309,-0.12416) -- (0.96060,-0.12383) -- (0.96000,-0.12000) -- (0.96367,-0.11938) -- (0.96486,-0.12141) --
(0.96606,-0.12018) -- (0.96703,-0.12088) -- (0.96809,-0.12033) -- (0.97059,-0.11765) -- (1.00000,0.00000) -- cycle%
}
\newcommand{\TSimageoneonepath}{%
(0.50000,0.50000) -- (0.44295,0.48993) -- (0.44088,0.48759) -- (0.44171,0.48692) -- (0.44118,0.48529) --
(0.43948,0.48584) -- (0.43951,0.48698) -- (0.43849,0.48738) -- (0.43590,0.48718) -- (0.43340,0.48405) --
(0.43452,0.48325) -- (0.43396,0.48113) -- (0.43174,0.48169) -- (0.43168,0.48317) -- (0.42954,0.48369) --
(0.42518,0.48175) -- (0.42394,0.47880) -- (0.42550,0.47785) -- (0.42500,0.47500) -- (0.42199,0.47548) --
(0.42175,0.47745) -- (0.42037,0.47696) -- (0.41989,0.47790) -- (0.41710,0.47766) -- (0.41385,0.47572) --
(0.41216,0.47297) -- (0.41298,0.47198) -- (0.41176,0.47059) -- (0.41405,0.46950) -- (0.41379,0.46552) --
(0.40956,0.46570) -- (0.40892,0.46840) -- (0.40707,0.46750) -- (0.40625,0.46875) -- (0.40234,0.46799) --
(0.39799,0.46468) -- (0.39658,0.46220) -- (0.39717,0.46128) -- (0.39604,0.46040) -- (0.39742,0.45911) --
(0.39594,0.45685) -- (0.39946,0.45576) -- (0.40000,0.45000) -- (0.39385,0.44923) -- (0.39227,0.45304) --
(0.38974,0.45128) -- (0.38824,0.45294) -- (0.38710,0.45161) -- (0.38600,0.45242) -- (0.38541,0.45148) --
(0.38369,0.45150) -- (0.37931,0.44828) -- (0.37675,0.44469) -- (0.37572,0.44220) -- (0.37635,0.44130) --
(0.37528,0.44045) -- (0.37647,0.43922) -- (0.37500,0.43750) -- (0.37753,0.43596) -- (0.37600,0.43200) --
(0.38174,0.43154) -- (0.38462,0.42308) -- (0.37561,0.41951) -- (0.37168,0.42478) -- (0.36842,0.42105) --
(0.36538,0.42308) -- (0.36410,0.42051) -- (0.36202,0.42136) -- (0.36146,0.41961) -- (0.36000,0.42000) --
(0.35974,0.41876) -- (0.35868,0.41894) -- (0.35708,0.41744) -- (0.35294,0.41176) -- (0.35009,0.40208) --
(0.35103,0.40118) -- (0.35000,0.40000) -- (0.35151,0.39885) -- (0.35019,0.39689) -- (0.35281,0.39551) --
(0.35135,0.39189) -- (0.35632,0.39080) -- (0.35616,0.38356) -- (0.36552,0.38621) -- (0.37500,0.37500) --
(0.36364,0.36364) -- (0.35385,0.36923) -- (0.35122,0.36098) -- (0.34483,0.36207) -- (0.34462,0.35692) --
(0.34054,0.35676) -- (0.34096,0.35343) -- (0.33824,0.35294) -- (0.33878,0.35067) -- (0.33687,0.35013) --
(0.33740,0.34850) -- (0.33600,0.34800) -- (0.33648,0.34678) -- (0.33541,0.34633) -- (0.33333,0.33333) --
(0.33578,0.31927) -- (0.33706,0.31878) -- (0.33681,0.31691) -- (0.33826,0.31678) -- (0.33794,0.31441) --
(0.34011,0.31423) -- (0.33929,0.31268) -- (0.34000,0.31086) -- (0.34162,0.31027) -- (0.34316,0.31099) --
(0.34229,0.30856) -- (0.34307,0.30657) -- (0.34642,0.30546) -- (0.34667,0.30667) -- (0.34855,0.30705) --
(0.34906,0.30503) -- (0.34783,0.30435) -- (0.34800,0.30297) -- (0.35000,0.30000) -- (0.35304,0.29892) --
(0.35455,0.30000) -- (0.35608,0.29970) -- (0.35586,0.30180) -- (0.35862,0.30345) -- (0.36066,0.30055) --
(0.35906,0.29866) -- (0.36073,0.29776) -- (0.36023,0.29644) -- (0.36132,0.29617) -- (0.36118,0.29529) --
(0.36585,0.29268) -- (0.36900,0.29251) -- (0.37213,0.29344) -- (0.37231,0.29467) -- (0.37394,0.29462) --
(0.37363,0.29670) -- (0.37640,0.29775) -- (0.37398,0.30081) -- (0.37647,0.30588) -- (0.38235,0.30392) --
(0.38217,0.29936) -- (0.38571,0.30000) -- (0.38662,0.29740) -- (0.38859,0.29841) -- (0.38955,0.29691) --
(0.39071,0.29781) -- (0.39152,0.29690) -- (0.39225,0.29763) -- (0.39391,0.29722) -- (0.40000,0.30000) --
(0.39548,0.29502) -- (0.39530,0.29329) -- (0.39434,0.29285) -- (0.39493,0.29174) -- (0.39364,0.29095) --
(0.39474,0.28947) -- (0.39300,0.28794) -- (0.39520,0.28603) -- (0.39310,0.28276) -- (0.39781,0.28102) --
(0.39726,0.27397) -- (0.39077,0.27385) -- (0.38889,0.27778) -- (0.38648,0.27556) -- (0.38462,0.27692) --
(0.38383,0.27533) -- (0.38256,0.27580) -- (0.37838,0.27027) -- (0.37778,0.26667) -- (0.37805,0.26423) --
(0.37899,0.26381) -- (0.37856,0.26258) -- (0.38018,0.26223) -- (0.38000,0.26000) -- (0.38293,0.26039) --
(0.38462,0.25641) -- (0.38104,0.25465) -- (0.37906,0.25632) -- (0.37830,0.25456) -- (0.37699,0.25487) --
(0.37551,0.25262) -- (0.37500,0.25000) -- (0.37591,0.24656) -- (0.37749,0.24579) -- (0.37778,0.24444) --
(0.37945,0.24521) -- (0.38122,0.24309) -- (0.37931,0.24138) -- (0.37783,0.24208) -- (0.37643,0.24013) --
(0.37624,0.23762) -- (0.37770,0.23509) -- (0.37869,0.23443) -- (0.37969,0.23513) -- (0.38113,0.23396) --
(0.38006,0.23258) -- (0.37900,0.23288) -- (0.37821,0.23057) -- (0.37960,0.22812) -- (0.38211,0.22764) --
(0.38069,0.22668) -- (0.38031,0.22498) -- (0.38148,0.22331) -- (0.38337,0.22312) -- (0.38216,0.22117) --
(0.38316,0.21982) -- (0.38462,0.21978) -- (0.38395,0.21777) -- (0.40000,0.20000) -- (0.42271,0.18927) --
(0.42461,0.19064) -- (0.42535,0.18892) -- (0.42692,0.18852) -- (0.42857,0.19048) -- (0.42943,0.18853) --
(0.43164,0.18786) -- (0.43333,0.18889) -- (0.43291,0.18969) -- (0.43385,0.19077) -- (0.43529,0.18824) --
(0.43848,0.18763) -- (0.44071,0.18938) -- (0.43996,0.19043) -- (0.44105,0.19214) -- (0.44290,0.19104) --
(0.44253,0.18966) -- (0.44365,0.18883) -- (0.44706,0.18824) -- (0.44977,0.18950) -- (0.45011,0.19117) --
(0.45135,0.19189) -- (0.44993,0.19323) -- (0.45098,0.19608) -- (0.45410,0.19508) -- (0.45401,0.19288) --
(0.45564,0.19316) -- (0.45600,0.19200) -- (0.46154,0.19231) -- (0.46532,0.19546) -- (0.46496,0.19635) --
(0.46608,0.19694) -- (0.46509,0.19825) -- (0.46667,0.20000) -- (0.46380,0.20136) -- (0.46392,0.20619) --
(0.46917,0.20643) -- (0.47030,0.20297) -- (0.47270,0.20437) -- (0.47397,0.20274) -- (0.47512,0.20390) --
(0.47611,0.20307) -- (0.47672,0.20393) -- (0.47902,0.20413) -- (0.48276,0.20690) -- (0.48580,0.21197) --
(0.48543,0.21399) -- (0.48643,0.21493) -- (0.48512,0.21604) -- (0.48638,0.21790) -- (0.48373,0.21909) --
(0.48462,0.22308) -- (0.47925,0.22264) -- (0.47541,0.22951) -- (0.48230,0.23451) -- (0.48718,0.23077) --
(0.48919,0.23514) -- (0.49268,0.23415) -- (0.49308,0.23702) -- (0.49538,0.23692) -- (0.49529,0.23882) --
(0.49686,0.23899) -- (0.49663,0.24030) -- (0.49829,0.24173) -- (0.50000,0.25000) -- (0.50171,0.24173) --
(0.50337,0.24030) -- (0.50314,0.23899) -- (0.50471,0.23882) -- (0.50462,0.23692) -- (0.50692,0.23702) --
(0.50732,0.23415) -- (0.51081,0.23514) -- (0.51282,0.23077) -- (0.51770,0.23451) -- (0.52459,0.22951) --
(0.52075,0.22264) -- (0.51538,0.22308) -- (0.51627,0.21909) -- (0.51362,0.21790) -- (0.51488,0.21604) --
(0.51357,0.21493) -- (0.51457,0.21399) -- (0.51387,0.21314) -- (0.51476,0.21056) -- (0.51724,0.20690) --
(0.52389,0.20307) -- (0.52488,0.20390) -- (0.52603,0.20274) -- (0.52730,0.20437) -- (0.52970,0.20297) --
(0.53083,0.20643) -- (0.53608,0.20619) -- (0.53620,0.20136) -- (0.53333,0.20000) -- (0.53491,0.19825) --
(0.53392,0.19694) -- (0.53504,0.19635) -- (0.53468,0.19546) -- (0.53846,0.19231) -- (0.54400,0.19200) --
(0.54436,0.19316) -- (0.54599,0.19288) -- (0.54590,0.19508) -- (0.54902,0.19608) -- (0.55007,0.19323) --
(0.54865,0.19189) -- (0.55151,0.18867) -- (0.55635,0.18883) -- (0.55747,0.18966) -- (0.55710,0.19104) --
(0.55895,0.19214) -- (0.56004,0.19043) -- (0.55929,0.18938) -- (0.56095,0.18784) -- (0.56425,0.18794) --
(0.56615,0.19077) -- (0.56709,0.18969) -- (0.56667,0.18889) -- (0.56906,0.18785) -- (0.57057,0.18853) --
(0.57143,0.19048) -- (0.57308,0.18852) -- (0.57465,0.18892) -- (0.57539,0.19064) -- (0.57729,0.18927) --
(0.60000,0.20000) -- (0.61605,0.21777) -- (0.61538,0.21978) -- (0.61765,0.22059) -- (0.61663,0.22312) --
(0.61951,0.22439) -- (0.61789,0.22764) -- (0.62162,0.22973) -- (0.61887,0.23396) -- (0.62376,0.23762) --
(0.61878,0.24309) -- (0.62500,0.25000) -- (0.61538,0.25641) -- (0.62162,0.27027) -- (0.60274,0.27397) --
(0.60000,0.30000) -- (0.62353,0.30588) -- (0.63415,0.29268) -- (0.64138,0.30345) -- (0.65000,0.30000) --
(0.65145,0.30705) -- (0.65693,0.30657) -- (0.65684,0.31099) -- (0.66038,0.31132) -- (0.65989,0.31423) --
(0.66230,0.31475) -- (0.66174,0.31678) -- (0.66346,0.31731) -- (0.66294,0.31878) -- (0.66422,0.31927) --
(0.66667,0.33333) -- (0.66459,0.34633) -- (0.66352,0.34678) -- (0.66400,0.34800) -- (0.66260,0.34850) --
(0.66313,0.35013) -- (0.66122,0.35067) -- (0.66176,0.35294) -- (0.65904,0.35343) -- (0.65946,0.35676) --
(0.65538,0.35692) -- (0.65517,0.36207) -- (0.64878,0.36098) -- (0.64615,0.36923) -- (0.63636,0.36364) --
(0.62500,0.37500) -- (0.63448,0.38621) -- (0.64384,0.38356) -- (0.64368,0.39080) -- (0.64865,0.39189) --
(0.64719,0.39551) -- (0.64981,0.39689) -- (0.64849,0.39885) -- (0.65000,0.40000) -- (0.64897,0.40118) --
(0.64991,0.40208) -- (0.64706,0.41176) -- (0.64292,0.41744) -- (0.64132,0.41894) -- (0.64026,0.41876) --
(0.64000,0.42000) -- (0.63854,0.41961) -- (0.63798,0.42136) -- (0.63590,0.42051) -- (0.63462,0.42308) --
(0.63158,0.42105) -- (0.62832,0.42478) -- (0.62439,0.41951) -- (0.61538,0.42308) -- (0.61826,0.43154) --
(0.62400,0.43200) -- (0.62247,0.43596) -- (0.62500,0.43750) -- (0.62353,0.43922) -- (0.62472,0.44045) --
(0.62365,0.44130) -- (0.62428,0.44220) -- (0.62325,0.44469) -- (0.62069,0.44828) -- (0.61631,0.45150) --
(0.61459,0.45148) -- (0.61400,0.45242) -- (0.61290,0.45161) -- (0.61176,0.45294) -- (0.61026,0.45128) --
(0.60773,0.45304) -- (0.60615,0.44923) -- (0.60000,0.45000) -- (0.60054,0.45576) -- (0.60406,0.45685) --
(0.60258,0.45911) -- (0.60396,0.46040) -- (0.60283,0.46128) -- (0.60342,0.46220) -- (0.60201,0.46468) --
(0.59766,0.46799) -- (0.59375,0.46875) -- (0.59293,0.46750) -- (0.59108,0.46840) -- (0.59044,0.46570) --
(0.58621,0.46552) -- (0.58595,0.46950) -- (0.58824,0.47059) -- (0.58702,0.47198) -- (0.58784,0.47297) --
(0.58615,0.47572) -- (0.58290,0.47766) -- (0.58011,0.47790) -- (0.57963,0.47696) -- (0.57825,0.47745) --
(0.57801,0.47548) -- (0.57500,0.47500) -- (0.57450,0.47785) -- (0.57606,0.47880) -- (0.57482,0.48175) --
(0.57046,0.48369) -- (0.56832,0.48317) -- (0.56826,0.48169) -- (0.56604,0.48113) -- (0.56548,0.48325) --
(0.56660,0.48405) -- (0.56410,0.48718) -- (0.50000,0.50000) -- cycle%
}
\newcommand{\TSimagegappath}{%
(0.61538,0.07692) -- (0.62359,0.07152) -- (0.62353,0.07059) -- (0.62427,0.07070) -- (0.62476,0.07021) --
(0.62443,0.06928) -- (0.62584,0.06904) -- (0.62600,0.06800) -- (0.62547,0.06742) -- (0.62685,0.06738) --
(0.62761,0.06627) -- (0.62745,0.06536) -- (0.62692,0.06538) -- (0.62657,0.06463) -- (0.62736,0.06423) --
(0.62776,0.06467) -- (0.62830,0.06446) -- (0.62944,0.06282) -- (0.62896,0.06109) -- (0.62817,0.06128) --
(0.62740,0.06027) -- (0.62845,0.05939) -- (0.62921,0.05993) -- (0.62949,0.05928) -- (0.62998,0.05942) --
(0.63115,0.05738) -- (0.63089,0.05528) -- (0.63049,0.05521) -- (0.63054,0.05467) -- (0.62983,0.05472) --
(0.62956,0.05374) -- (0.62840,0.05447) -- (0.62667,0.05333) -- (0.62777,0.05134) -- (0.62931,0.05172) --
(0.62935,0.05051) -- (0.63025,0.05042) -- (0.63009,0.04972) -- (0.63063,0.04955) -- (0.63077,0.04615) --
(0.62997,0.04434) -- (0.62919,0.04339) -- (0.62870,0.04346) -- (0.62857,0.04286) -- (0.62784,0.04310) --
(0.62742,0.04218) -- (0.62634,0.04293) -- (0.62500,0.04167) -- (0.62395,0.04384) -- (0.62044,0.04380) --
(0.62000,0.04000) -- (0.62257,0.03891) -- (0.62129,0.03713) -- (0.62247,0.03596) -- (0.62141,0.03514) --
(0.62197,0.03424) -- (0.62118,0.03384) -- (0.62146,0.03317) -- (0.62088,0.03297) -- (0.62067,0.03197) --
(0.61765,0.02941) -- (0.62145,0.03056) -- (0.62242,0.03021) -- (0.62290,0.03060) -- (0.62333,0.03000) --
(0.62409,0.03048) -- (0.62459,0.02951) -- (0.62587,0.03002) -- (0.62629,0.02835) -- (0.62857,0.02857) --
(0.62821,0.02564) -- (0.63200,0.02400) -- (0.63388,0.02732) -- (0.63235,0.02941) -- (0.63420,0.03005) --
(0.63401,0.03142) -- (0.63508,0.03138) -- (0.63519,0.03219) -- (0.63582,0.03203) -- (0.63654,0.03269) --
(0.63934,0.03279) -- (0.64262,0.03115) -- (0.64256,0.03053) -- (0.64333,0.03038) -- (0.64302,0.02943) --
(0.64423,0.02885) -- (0.64314,0.02745) -- (0.64467,0.02538) -- (0.64667,0.02667) -- (0.64642,0.02820) --
(0.64756,0.02805) -- (0.64781,0.02882) -- (0.64836,0.02853) -- (0.64862,0.02892) -- (0.65094,0.02830) --
(0.65266,0.02617) -- (0.65229,0.02569) -- (0.65288,0.02511) -- (0.65196,0.02451) -- (0.65246,0.02295) --
(0.65393,0.02335) -- (0.65405,0.02432) -- (0.65620,0.02412) -- (0.65758,0.02211) -- (0.65759,0.02140) --
(0.65691,0.02114) -- (0.65702,0.02004) -- (0.65805,0.02011) -- (0.65825,0.02074) -- (0.65939,0.02053) --
(0.66036,0.01914) -- (0.65978,0.01749) -- (0.66051,0.01744) -- (0.66071,0.01786) -- (0.66189,0.01719) --
(0.66208,0.01635) -- (0.66154,0.01538) -- (0.66287,0.01531) -- (0.66319,0.01438) -- (0.66272,0.01367) --
(0.66389,0.01331) -- (0.66667,0.00000) -- (0.66892,0.01351) -- (0.67008,0.01398) -- (0.66952,0.01481) --
(0.66983,0.01568) -- (0.67113,0.01583) -- (0.67048,0.01677) -- (0.67059,0.01765) -- (0.67172,0.01846) --
(0.67197,0.01805) -- (0.67273,0.01818) -- (0.67194,0.01982) -- (0.67276,0.02137) -- (0.67391,0.02174) --
(0.67421,0.02112) -- (0.67529,0.02118) -- (0.67526,0.02234) -- (0.67451,0.02252) -- (0.67476,0.02303) --
(0.67442,0.02326) -- (0.67556,0.02557) -- (0.67779,0.02612) -- (0.67808,0.02511) -- (0.67972,0.02491) --
(0.68000,0.02667) -- (0.67891,0.02716) -- (0.67944,0.02787) -- (0.67897,0.02833) -- (0.68041,0.03093) --
(0.68281,0.03206) -- (0.68317,0.03168) -- (0.68371,0.03210) -- (0.68414,0.03131) -- (0.68537,0.03171) --
(0.68539,0.02996) -- (0.68786,0.02890) -- (0.68919,0.03153) -- (0.68767,0.03288) -- (0.68891,0.03380) --
(0.68835,0.03480) -- (0.68919,0.03514) -- (0.68897,0.03582) -- (0.69231,0.03846) -- (0.69558,0.03906) --
(0.69584,0.03871) -- (0.69627,0.03900) -- (0.69658,0.03846) -- (0.69728,0.03881) -- (0.69762,0.03789) --
(0.69888,0.03820) -- (0.69899,0.03652) -- (0.70136,0.03620) -- (0.70000,0.03333) -- (0.70297,0.02970) --
(0.70732,0.03252) -- (0.70619,0.03608) -- (0.70909,0.03636) -- (0.70920,0.03858) -- (0.71095,0.03826) --
(0.71132,0.03962) -- (0.71242,0.03922) -- (0.71281,0.04010) -- (0.71354,0.03973) -- (0.71388,0.04034) --
(0.71440,0.04002) -- (0.71469,0.04045) -- (0.72000,0.04000) -- (0.71530,0.04249) -- (0.71529,0.04302) --
(0.71469,0.04303) -- (0.71473,0.04373) -- (0.71392,0.04381) -- (0.71408,0.04477) -- (0.71295,0.04503) --
(0.71338,0.04636) -- (0.71176,0.04706) -- (0.71289,0.04894) -- (0.71066,0.05076) -- (0.71353,0.05305) --
(0.71154,0.05769) -- (0.70716,0.05640) -- (0.70667,0.05333) -- (0.70457,0.05439) -- (0.70354,0.05310) --
(0.70270,0.05405) -- (0.70191,0.05350) -- (0.70154,0.05418) -- (0.70098,0.05392) -- (0.70080,0.05440) --
(0.70040,0.05427) -- (0.69811,0.05660) -- (0.69697,0.06061) -- (0.69753,0.06102) -- (0.69706,0.06176) --
(0.69807,0.06224) -- (0.69761,0.06366) -- (0.69956,0.06386) -- (0.70000,0.06667) -- (0.69748,0.06723) --
(0.69647,0.06588) -- (0.69574,0.06689) -- (0.69495,0.06651) -- (0.69477,0.06715) -- (0.69428,0.06706) --
(0.69307,0.06931) -- (0.69344,0.07213) -- (0.69406,0.07221) -- (0.69406,0.07306) -- (0.69517,0.07282) --
(0.69595,0.07432) -- (0.69458,0.07509) -- (0.69379,0.07448) -- (0.69241,0.07618) -- (0.69286,0.07857) --
(0.69335,0.07907) -- (0.69401,0.07879) -- (0.69469,0.07965) -- (0.69391,0.08030) -- (0.69333,0.08000) --
(0.69268,0.08092) -- (0.69293,0.08255) -- (0.69444,0.08333) -- (0.69396,0.08386) -- (0.69354,0.08369) --
(0.69315,0.08493) -- (0.69356,0.08564) -- (0.69457,0.08597) -- (0.69369,0.08681) -- (0.69395,0.08764) --
(0.69483,0.08793) -- (0.69423,0.08892) -- (0.70000,0.10000) -- (0.69066,0.09188) -- (0.68960,0.09228) --
(0.68954,0.09150) -- (0.68879,0.09100) -- (0.68777,0.09170) -- (0.68762,0.09069) -- (0.68700,0.09019) --
(0.68576,0.09037) -- (0.68529,0.09118) -- (0.68477,0.08964) -- (0.68326,0.08919) -- (0.68231,0.08969) --
(0.68253,0.09026) -- (0.68182,0.09091) -- (0.68111,0.09018) -- (0.68145,0.08959) -- (0.68103,0.08908) --
(0.67886,0.08842) -- (0.67718,0.08953) -- (0.67765,0.09031) -- (0.67683,0.09146) -- (0.67555,0.09063) --
(0.67586,0.08966) -- (0.67510,0.08958) -- (0.67507,0.08902) -- (0.67257,0.08850) -- (0.67051,0.08944) --
(0.67056,0.08988) -- (0.67000,0.09000) -- (0.67028,0.09070) -- (0.66937,0.09128) -- (0.67047,0.09223) --
(0.66981,0.09434) -- (0.66748,0.09379) -- (0.66742,0.09213) -- (0.66620,0.09245) -- (0.66584,0.09158) --
(0.66520,0.09195) -- (0.66487,0.09147) -- (0.66154,0.09231) -- (0.65984,0.09379) -- (0.65933,0.09456) --
(0.65952,0.09501) -- (0.65898,0.09529) -- (0.65939,0.09592) -- (0.65862,0.09655) -- (0.65959,0.09740) --
(0.65870,0.09898) -- (0.66105,0.09949) -- (0.66176,0.10294) -- (0.65815,0.10413) -- (0.65660,0.10189) --
(0.65517,0.10345) -- (0.65385,0.10256) -- (0.65329,0.10371) -- (0.65235,0.10336) -- (0.65213,0.10416) --
(0.65146,0.10401) -- (0.65138,0.10459) -- (0.65050,0.10495) -- (0.64865,0.10811) -- (0.64909,0.10448) --
(0.64860,0.10367) -- (0.64887,0.10317) -- (0.64825,0.10289) -- (0.64854,0.10212) -- (0.64758,0.10186) --
(0.64780,0.10063) -- (0.64624,0.10058) -- (0.64599,0.09854) -- (0.64353,0.09944) -- (0.64138,0.09655) --
(0.64377,0.09425) -- (0.64590,0.09508) -- (0.64603,0.09335) -- (0.64725,0.09318) -- (0.64696,0.09227) --
(0.64763,0.09197) -- (0.64733,0.09146) -- (0.64772,0.09119) -- (0.64766,0.09003) -- (0.64706,0.08824) --
(0.64477,0.08592) -- (0.64427,0.08615) -- (0.64393,0.08555) -- (0.64323,0.08607) -- (0.64241,0.08524) --
(0.64157,0.08652) -- (0.63948,0.08584) -- (0.63996,0.08388) -- (0.64126,0.08364) -- (0.64081,0.08277) --
(0.64135,0.08234) -- (0.64096,0.08199) -- (0.64120,0.08166) -- (0.64000,0.08000) -- (0.63781,0.07931) --
(0.63754,0.07974) -- (0.63692,0.07946) -- (0.63673,0.08035) -- (0.63539,0.08043) -- (0.63526,0.07919) --
(0.63596,0.07880) -- (0.63514,0.07724) -- (0.63321,0.07683) -- (0.63268,0.07704) -- (0.63270,0.07762) --
(0.63186,0.07788) -- (0.63160,0.07710) -- (0.63199,0.07676) -- (0.63149,0.07599) -- (0.63019,0.07572) --
(0.62917,0.07664) -- (0.62915,0.07586) -- (0.62832,0.07522) -- (0.62715,0.07602) -- (0.62674,0.07513) --
(0.62605,0.07511) -- (0.62560,0.07571) -- (0.62500,0.07500) -- (0.61538,0.07692) -- cycle%
}
\usepackage{hyperref}
\hypersetup{
  colorlinks=true,
  linkcolor=blue,
  linktoc=all,
  filecolor=magenta,
  urlcolor=cyan,
  pdftitle={Topological Properties of Multidimensional Continued-Fraction Limit Sets}
}
\allowdisplaybreaks
\newcommand{\R}{\mathbb R}
\newcommand{\N}{\mathbb N}
\newcommand{\Z}{\mathbb Z}
\newcommand{\e}{\mathbf{e}}
\newcommand{\zero}{\mathbf{0}}
\newcommand{\dimh}{\dim_{\mathcal H}}
\DeclareMathOperator{\Int}{Int}
\newcommand{\CJ}{\overline J_d}
\newcommand{\HH}{\mathbb H}
\newcommand{\CH}{\check H}
\newcommand{\ZH}{\bigoplus_{n=1}^{\infty}\Z}
\newcommand{\ee}[2]{\begin{equation}\label{eq:#1}#2\end{equation}}
\theoremstyle{plain}
\newtheorem{theorem}{Theorem}[section]
\newtheorem{lemma}[theorem]{Lemma}
\newtheorem{corollary}[theorem]{Corollary}
\theoremstyle{definition}
\newtheorem{proposition}[theorem]{Proposition}
\newtheorem{claim}[theorem]{Claim}
\newtheorem{definition}[theorem]{Definition}

\newtheorem{remark}[theorem]{Remark}
\numberwithin{equation}{section}
\BeforeBeginEnvironment{theorem}{\Needspace{6\baselineskip}}
\BeforeBeginEnvironment{lemma}{\Needspace{6\baselineskip}}
\BeforeBeginEnvironment{proposition}{\Needspace{6\baselineskip}}
\BeforeBeginEnvironment{corollary}{\Needspace{6\baselineskip}}
\BeforeBeginEnvironment{claim}{\Needspace{6\baselineskip}}
\BeforeBeginEnvironment{definition}{\Needspace{6\baselineskip}}
\BeforeBeginEnvironment{observation}{\Needspace{6\baselineskip}}
\BeforeBeginEnvironment{remark}{\Needspace{6\baselineskip}}
\title[Multidimensional Continued-Fraction Limit Sets]{Topology and Geometry of Multidimensional Continued-Fraction Limit Sets}
\author{Vasileios Chousionis}
\address{Department of Mathematics, University of Connecticut}
\email{vasileios.chousionis@uconn.edu}

\author{Mariusz Urba\'nski}
\address{Department of Mathematics, University of North Texas}
\email{mariusz.urbanski@unt.edu}

\thanks{V.~C.\ was supported by NSF grants 2247117 and 2513639.
M.~U.\ was supported by Simons Foundation Collaboration grant 581668.}

\date{}
\begin{document}
\begin{abstract}
\emergencystretch=1em
In this paper we study the topology and geometry of the limit-sets $J_d$ of multidimensional continued-fraction systems.
For every $d\geq2$, we prove that $\CJ$ is a Peano continuum with
$\operatorname{TD}(\CJ)=1$ and contains a homeomorphic copy of the
Wa\.{z}ewski universal dendrite. In particular, every dendrite embeds
in $\CJ$. We also prove that $\CJ$ is regular in the sense of Menger
and hence rational. We construct H\"older parametrizations of $\CJ$ with exponents
arbitrarily close to $1/h_d$, where $h_d$ is the
Hausdorff dimension of $\CJ$. 

In the planar case, we prove that $\overline J_2$ has no
cut points and that all its complementary-domain boundaries are
Jordan curves with a common Hausdorff dimension strictly greater
than one. 

Finally, we compute the singular homology and \v Cech
cohomology of $\CJ$. Its first singular homology group is isomorphic
to that of the Hawaiian earring, while its first \v Cech cohomology
group is free abelian of countably infinite rank. Alexander duality
then yields the homology of the spherical complement.
\end{abstract}

\maketitle
\tableofcontents

\section{Introduction}\label{sec:introduction}

For a nonempty set
$E\subseteq\N$, consider the set of irrational numbers
\[
J_E:=\{[0;a_1,a_2,\ldots]:a_j\in E\text{ for every }j\geq1\},
\]
where $[0;a_1,a_2,\ldots]$ denotes the usual continued-fraction
expansion. The set $J_E$ is invariant under the Gauss map and is also
the limit set generated by the family
\[
\left\{\phi_a:[0,1]\to[0,1]:
\phi_a(x)=\frac1{a+x},\quad a\in E\right\}.
\]
The metric and geometric properties of the sets $J_E$ have been
studied extensively since the classical work of Jarn\'ik
\cite{Jarnik1928}; see \cite{CLU2020} and the references therein.
Estimates for their Hausdorff dimensions have also found important
applications in Diophantine approximation, notably in the study of
the Markoff and Lagrange spectra \cite{CusickFlahive1989} and in
work on Zaremba's conjecture \cite{BourgainKontorovich2014}.

Multidimensional analogues of these systems arise naturally by replacing inversion on
the real line with inversion in the unit sphere and integer digits
with lattice vectors. These continued-fraction systems are among the
most natural examples of \textit{conformal iterated function systems (CIFS)} whose
generators are not similarities. The theory of infinite CIFSs developed by Mauldin and Urba\'nski in \cite{MU96,MU} provides a general framework for studying limit sets arising from multidimensional continued fractions. Dimension estimates for multidimensional continued fractions were obtained in \cite{CLUW}, while porosity properties of complex continued-fraction limit sets were studied in \cite{CU}. In this paper, we investigate geometric and topological properties of continued-fraction limit sets in $\R^d$, $d\geq2$. 

To describe the multidimensional continued-fraction systems precisely, let $\e_1$ be the first standard
basis vector of $\R^d$ and put $E_d:=\N\times\Z^{d-1}$, $X_d:=\overline B\left(\frac{\e_1}{2},\frac12\right)$. The $d$-dimensional continued-fraction system consists of the maps
\[
\mathcal S_d:=\{\phi_b:X_d\to X_d:b\in E_d\},
\qquad
\phi_b(x):=\frac{x+b}{|x+b|^2},
\]
where $|\cdot|$ denotes the Euclidean norm. Note that every map in $\mathcal S_d$ is inversion in the unit sphere composed with a lattice translation.
While $\mathcal S_d$ is not uniformly contracting, the system
$\{\phi_a\circ\phi_b:a,b\in E_d\}$ is uniformly contracting, with
Lipschitz constants at most $1/4$, and both systems have the same
limit set $J_d$. So the theory developed in \cite{MU96,MU} applies without issues.

The projection (or coding) map is defined by
\[
\pi_d(\omega):=\lim_{n\to\infty}
\phi_{\omega_1}\circ\cdots\circ\phi_{\omega_n}(\zero),
\qquad \omega\in E_d^\N,
\]
and we write $J_d:=\pi_d(E_d^\N)$ for the limit set.
For the product topology of the discrete alphabet $E_d$, the map
$\pi_d:E_d^\N\to J_d$ is a homeomorphism. In particular, $J_d$ is
zero-dimensional. These coding properties are established in
Proposition~\ref{p2tls13} and Lemma~\ref{l1tls25}.

There is already a topological distinction between the limit sets of systems with finite and
infinite alphabets in the real case ($1$-dimensional alphabet). If $E$ is finite and contains
at least two digits, then $J_E$ is a Cantor set. On the other hand,
when $E=\N$, the limit set consists of all irrational numbers in
$[0,1]$ and its closure is the whole interval. 
As in the real case, taking the closure adds the points corresponding
to finite expansions. More precisely,
\begin{equation}\label{eq:intro-closure}
\CJ=J_d\cup\{\phi_\tau(\zero):\tau\in E_d^*\},
\end{equation}
where $E_d^*$ denotes the set of finite words, including the empty
word, $\phi_\tau$ is the corresponding composition, and
$\phi_\emptyset=\operatorname{id}$. Although the added set is
countable, its points include all the intersections between distinct
first-level iterations. These intersections and the accumulation of
iterations at $\zero$ are essential for the topology of $\CJ$.

Our first result establishes connectedness, local connectedness,
and regularity in the sense of Menger.
Recall that a Peano continuum is a compact, connected, locally
connected metric space.
A continuum is regular in Menger's sense if it has a basis of
relatively open sets with finite boundaries, and rational if it has
such a basis with at most countable boundaries; see
Definition~\ref{def:menger-regular-rational}.
\begin{theorem}\label{thm:intro-connectivity}
For every $d\geq2$, the set $\CJ$ is connected and locally connected.
Consequently, it is a Peano continuum and a continuous image of
$[0,1]$. We have $\operatorname{TD}(\CJ)=1$, and $\CJ$ is regular
in the sense of Menger and hence rational.
In particular, it is arcwise connected and locally arcwise
connected. Moreover, $\CJ$ contains a simple closed curve.
In fact, it contains a sequence of piecewise real-analytic
Jordan curves with positive diameters tending to zero.
\end{theorem}

To prove connectedness, we define
\[
Z_n:=\bigcup_{\substack{\omega\in E_d^\ast, |\omega| \leq n}}
\phi_\omega([\zero,\e_1]),\qquad n\geq0,
\]
and show by induction that each $Z_n$ is connected. Since
$Z_n\subseteq Z_{n+1}$ and
$\CJ=\overline{\bigcup_{n=0}^{\infty}Z_n}$, it follows that
$\CJ$ is connected. For local connectedness, the main point is to construct finite
covers by small continua despite the presence of infinitely many
first-level iterations. We do this by grouping the iterations that
accumulate at $\zero$ into connected sets of small diameter.
The construction of a simple closed curve then uses a cycle of four
neighboring iterations. We also construct Jordan curves with additional regularity:
each consists of four regular real-analytic arcs; see
Theorem~\ref{t:piecewise-analytic-jordan-curves}. 

For regularity, we use the fact that each first-level image meets
at most $2d$ other first-level images and each nonempty intersection
is a singleton. Refining finite compact covers gives covers whose
members have arbitrarily small diameters and finite pairwise
intersections. These yield relatively open neighborhoods with
finite boundaries; see Theorem~\ref{thm:menger-regular}.
The TD and regularity conclusions also hold for $d=1$, when
$\overline J_1=[0,1]$.

Recall that a dendrite is a
locally connected continuum containing no simple closed curve. Moreover, the \textit{Wa\.{z}ewski universal dendrite} contains a homeomorphic copy of every
dendrite; it is characterized by a dense set of branch points, each
of which leaves countably infinitely many connected components when
removed; see \cite[Theorem~6.1]{HLP}. Since, by Theorem~\ref{thm:intro-connectivity}, $\CJ$ contains a simple closed curve it cannot be a
dendrite. However, using suitable restrictions on the alphabet we can find a homeomorphic copy of the Wa\.{z}ewski universal dendrite inside $\CJ$.  

\begin{theorem}\label{thm:intro-dendrite}
For every $d\geq2$, the continuum $\CJ$ contains a homeomorphic copy
of the Wa\.{z}ewski universal dendrite. Consequently, it contains a
homeomorphic copy of every dendrite.
\end{theorem}

We prove Theorem \ref{thm:intro-dendrite} by constructing a subsystem of $\mathcal{S}_d$ whose first-level iterations form
countably many chains accumulating at $\zero$. Within each chain,
consecutive iterations intersect in exactly one point,
nonconsecutive iterations are disjoint, and the closures of distinct
chains meet only at $\zero$. We then show that the closure of the
subsystem's limit set is a dendrite whose branch points are precisely
the images of $\zero$ under finite compositions of the subsystem
maps. These branch points are dense, and
removing any one of them leaves countably infinitely many connected
components. Thus the Wa\.{z}ewski characterization 
\cite[Theorem~6.1]{HLP} applies.

We next study the regularity of parametrizations of $\CJ$, improving the Peano property from Theorem \ref{thm:intro-connectivity}. We show that there exists a surjective $\alpha$-H\"older map $[0,1]\to \CJ$ for any $0<\alpha<1/h_d$ where $h_d:=\dimh \CJ=\dimh J_d$ and $\dimh$ denotes Hausdorff dimension.

\begin{theorem}\label{thm:intro-holder}
For every $d\geq2$ and every $0<\alpha<1/h_d$, there is a surjective
$\alpha$-H\"older map $[0,1]\to \CJ$. Conversely, the existence of
such a map implies $\alpha\leq1/h_d$.
\end{theorem}

To obtain our H\"older parametrization, we first build curves using orderings of finite lattice sets based
on the construction described by He and Owen~\cite[Section~2]{HO}, and then use these curves to visit the points $\phi_\tau(\zero)$ up to any prescribed word length for $\tau$. We then construct an auxiliary system with limit set exactly $\CJ$, which allows us to apply
the parametrization theorem of Shaw and Vellis \cite{SV}. We finally fine tune the required pressure
estimates to obtain the stated range of exponents. 

In the plane, we also study the regions enclosed by $\overline J_2$, namely
the bounded connected components of $\R^2\setminus \overline J_2$. We describe
their arrangement and compare the geometry of their boundaries.
We first prove that $\overline J_2$ has no cut points, so
removing any single point leaves it connected. The Moore--Whyburn theorem then implies that the boundary of every
connected component of $\R^2\setminus \overline J_2$ is a Jordan curve. We then show that all these boundaries have the same Hausdorff
dimension, strictly greater than one.

\begin{theorem}\label{thm:intro-boundaries}
The continuum $\overline J_2$ has no cut points, and
$\R^2\setminus \overline J_2$ has countably infinitely many bounded components.
There exists a number $\delta>1$ such that, for every connected
component $U$ of $\R^2\setminus \overline J_2$, the boundary $\partial U$ is a
Jordan curve and $\dimh(\partial U)=\delta$. 
\end{theorem}

For the proof of Theorem \ref{thm:intro-boundaries} we show that every bounded complementary domain is obtained from
a gap between the first-level iterations by applying a finite
composition of the system maps; see
Figure~\ref{fig:component-pullback}. To describe these gaps, we
apply inversion to the closed regions enclosed by the outer
boundaries of the first-level iterations. The resulting regions
are translates of a single closed Jordan domain by integer lattice
vectors. A homeomorphism of the plane maps each region onto the
disk inscribed in the corresponding unit square of the lattice
tiling. Their bounded gaps therefore correspond to those between
four neighboring disks; see Figures~\ref{fig:packing-comparison}
and~\ref{fig:packing-inversion}. We then use the recursion for the
outer-boundary arcs to show that the outer boundary of $\overline J_2$ has
Hausdorff dimension $\delta>1$. Every complementary-domain boundary
is a finite union of bi-Lipschitz images of the same four arcs,
and hence also has Hausdorff dimension $\delta$.

The occurrence of small simple closed curves also leads to the
homological questions considered in the last two sections. For every
$d\geq2$, we prove that $\operatorname{TD}(\CJ)=1$ and that $\CJ$ contains
essential loops in arbitrarily small neighborhoods of $\zero$.
Together with Eda's theorem \cite{Ed}, these facts identify its first
singular homology group. Let $\mathbb H$ denote the Hawaiian earring,
the union of the circles in $\R^2$ with centers $(1/m,0)$ and radii
$1/m$, $m\geq1$.

\begin{theorem}\label{thm:intro-homology}
For every $d\geq2$,
\[
H_1(\CJ;\Z)\cong H_1(\mathbb H;\Z),
\qquad
\CH^1(\CJ;\Z)\cong\bigoplus_{m=1}^{\infty}\Z.
\]
Moreover, $H_k(\CJ;\Z)=\CH^k(\CJ;\Z)=0$ for $k\geq2$, and
$H_0(\CJ;\Z)\cong\CH^0(\CJ;\Z)\cong\Z$.
\end{theorem}

Thus the first singular homology group is uncountable, while the
first \v Cech cohomology group is free abelian of countably infinite
rank. An explicit description of the singular group is given in
\eqref{eq:limit-set-explicit-homology}. Alexander duality then
determines the homology of the spherical complement. For $d\geq3$,
the space $\Omega_d:=\widehat{\R}^d\setminus \CJ$ is path connected,
and its only nonzero reduced singular homology group is
\[
\widetilde H_{d-2}(\Omega_d;\Z)
\cong\bigoplus_{m=1}^{\infty}\Z.
\]
Here $\widehat{\R}^d=\R^d\cup\{\infty\}$ is the one-point
compactification.

The paper is organized as follows. Section~\ref{sec:prelim}
introduces the system and its symbolic coding.
Section~\ref{sec:connectivity} proves connectedness and local
connectedness, establishes $\operatorname{TD}(\CJ)=1$ and regularity
in the sense of Menger, and constructs a simple closed curve in $\CJ$. The universal
dendrite is constructed in Section~\ref{sec:dendrite}, followed by
H\"older parametrizations in Section~\ref{sec:holder}.
Section~\ref{sec:complement-boundaries} studies the planar
complementary domains. Finally, Sections~\ref{sec:singular-homology}
and~\ref{sec:cech-complements} compute the singular homology,
\v Cech cohomology, and homology of the spherical complements.

\section{Preliminaries}\label{sec:prelim}

In this section we introduce the multidimensional continued fraction
system and the symbolic notation used throughout the paper. We then
record the contraction and separation properties needed to study the
topology of its limit set and its closure. We conclude with symbolic
criteria for convergence to points of the limit set and its closure.

\subsection{The continued fraction system}\label{subsec:continued-fractions}

We write $\N=\{1,2,\ldots\}$ and $\N_0=\N\cup\{0\}$.
For $d\geq1$, let $\e_1,\ldots,\e_d$ be the standard basis of
$\R^d$. We use $|\cdot|$ for the Euclidean norm and
$\|Df(x)\|$ for the operator norm of the derivative of a map $f$.
We write $\dimh$ for Hausdorff dimension and $\operatorname{TD}$ for topological
dimension. The zero vector and the center of the domain are
\ee{2tls12}{\zero=(0,\ldots,0),\qquad
v_{1/2}:=\frac12\e_1=(1/2,0,\ldots,0).}
The alphabet and the compact domain of the system are
\[
E_d:=\N\times\Z^{d-1},\qquad
X_d:=\overline B(v_{1/2},1/2)
=\{x\in\R^d:|x|^2\leq x_1\}.
\]
Let $S$ denote inversion in the unit sphere, extended to the
one-point compactification $\widehat{\R}^d=\R^d\cup\{\infty\}$ by
\[
S(x):=\frac{x}{|x|^2}\quad(x\ne\zero),\qquad
S(\zero):=\infty,\qquad S(\infty):=\zero.
\]
Thus $S\circ S=\operatorname{id}$. When the dimension needs to be
specified, we write $S_d$ for this inversion.
The $d$-dimensional continued fraction system is the family $\mathcal S_d:=\{\phi_b:X_d\to X_d:b\in E_d\}$, where
\ee{1tls12}{\phi_b(x):=S(x+b)=\frac{x+b}{|x+b|^2},
\qquad b\in E_d,\quad x\in X_d.}
The fact that every $\phi_b$ maps $X_d$ into itself is included
in the following lemma. Each generator is nonexpanding, and every two-letter composition
is uniformly contracting, as shown below.

\subsection{Symbolic notation and the limit set}\label{subsec:symbolic-notation}

We use the standard notation $E_d^*:=\bigcup_{n=0}^{\infty}E_d^n$, $E_d^0:=\{\emptyset\}$, for the set of finite words, including the empty word. For
$\omega\in E_d^n$, we write $|\omega|=n$ and call this the
length of $\omega$. The space $E_d^{\N}$ of infinite words is
equipped with the product topology of the discrete alphabet $E_d$.
For $\omega\in E_d^{\N}$ and $n\in\N_0$, put $\omega|_n:=\omega_1\cdots\omega_n$, $\omega|_0:=\emptyset$. For $\tau\in E_d^*$ and $\omega\in E_d^*\cup E_d^{\N}$,
$\tau\omega$ denotes concatenation. The shift map
$\sigma:E_d^{\N}\to E_d^{\N}$ is defined by $\sigma(\omega_1,\omega_2,\ldots)=(\omega_2,\omega_3,\ldots)$. For $\omega\in E_d^n$, define
\[
\phi_\omega:=\phi_{\omega_1}\circ\cdots\circ\phi_{\omega_n},
\qquad \phi_\emptyset:=\operatorname{id}_{X_d}.
\]
We also write $L_\omega:=\operatorname{Lip}(\phi_\omega|_{X_d})$, $L_\emptyset=1$.

\begin{lemma}[Uniform shrinking]\label{l:uniform-shrinking}
Every generator $\phi_b$ maps $X_d$ into itself and is nonexpanding
there. Moreover, for all $a,b\in E_d$,
\[
\operatorname{Lip}(\phi_a\circ\phi_b|_{X_d})\leq\frac14.
\]
Consequently, for every $\omega\in E_d^n$,
\[
L_\omega\leq4^{-\lfloor n/2\rfloor},\qquad
\operatorname{diam}(\phi_\omega(X_d))
\leq4^{-\lfloor n/2\rfloor}.
\]
\end{lemma}
\begin{proof}
If $x\in X_d$ and $b\in E_d$, then $x_1\geq0$ and $b_1\geq1$.
For $y=\phi_b(x)$, we therefore have
\[
|y|^2=\frac1{|x+b|^2}
\leq\frac{x_1+b_1}{|x+b|^2}=y_1,
\]
so $y\in X_d$. The derivative of inversion has operator norm
$|x|^{-2}$, and hence $\|D\phi_b(x)\|=|x+b|^{-2}\leq1$. Since $X_d$ is convex, each generator is nonexpanding. More precisely,
\[
L_b\leq\lambda_b:=\bigl(|b+v_{1/2}|-1/2\bigr)^{-2}.
\]
Since $b_1\geq1$, we have $|b+v_{1/2}|^2=|b|^2+b_1+\frac14\geq|b|^2$. As $|b|\geq1$, it follows that
\[
|b+v_{1/2}|-\frac12
\geq|b|-\frac12\geq\frac{|b|}{2},
\]
and hence
\begin{equation}\label{eq:libbound}
L_b\leq\lambda_b\leq4|b|^{-2}.
\end{equation}

For the two-step estimate, put $y=x+b$. Conformality and the
chain rule give
\[
\|D(\phi_a\circ\phi_b)(x)\|
=\frac1{|a|^2\left|y+\frac{a}{|a|^2}\right|^2}.
\]
Here $y_1\geq1$, $a_1\geq1$, and $|a|\geq1$, so
\[
|a|\left|y+\frac{a}{|a|^2}\right|
\geq |a|y_1+\frac{a_1}{|a|}
\geq |a|+\frac1{|a|}\geq2.
\]
Thus the derivative norm is at most $1/4$, and convexity gives
the same Lipschitz bound. Grouping a word of length $n$ into
$\lfloor n/2\rfloor$ consecutive pairs and at most one remaining
generator proves the last assertion, since $\operatorname{diam}X_d=1$.
\end{proof}

For every $\omega\in E_d^{\N}$, the sets
$\phi_{\omega|_n}(X_d)$ are nonempty, compact, and nested, and their
diameters tend to zero. Their intersection therefore consists of one
point. This defines the coding map
\[
\pi_d:E_d^{\N}\to X_d,\qquad
\{\pi_d(\omega)\}:=\bigcap_{n=1}^{\infty}
\phi_{\omega|_n}(X_d).
\]
The set $J_d:=\pi_d(E_d^{\N})$ is called the limit set of $\mathcal S_d$. We distinguish $J_d$ from
its closure $\overline J_d$; no closure is taken in the definition
of the limit set. The contraction estimate also gives
\[
\pi_d(\omega)=\lim_{n\to\infty}\phi_{\omega|_n}(\zero),\qquad
\pi_d(b\omega)=\phi_b(\pi_d(\omega)).
\]
If two infinite words have the same first $n$ symbols, their images
under $\pi_d$ are at distance at most $4^{-\lfloor n/2\rfloor}$.
In particular, $\pi_d$ is continuous. Grouping symbols into consecutive
pairs shows that $\mathcal S_d$ and the uniformly contracting system $\mathcal S_d^{(2)}:=\{\phi_a\circ\phi_b:(a,b)\in E_d^2\}$ have the same limit set.

For $d=1$, this definition agrees with the usual continued fraction
expansion.

\begin{theorem}\label{t1tls12}
If $d=1$, then $J_d$ is the set of all irrational numbers in the interval
$[0,1]$, and $\overline J_1=[0,1]$.
\end{theorem}

Throughout the remainder of the paper we assume that $d\geq2$, unless stated otherwise.

\subsection{Basic geometric and coding properties}\label{subsec:basic-identities}

We start by collecting some basic geometric and coding identities in one lemma.

\begin{lemma}\label{lem:basic-identities}
Put $K:=\overline J_d$. The following statements hold.
\begin{enumerate}
\item For every $b\in E_d$,
\ee{3tls12}{\zero\notin\phi_b(X_d),\qquad
(\phi_b(X_d))_1\subseteq(0,+\infty).}
More generally, for every nonempty $\omega\in E_d^*$,
\ee{4tls12}{\zero\notin\phi_\omega(X_d),\qquad
(\phi_\omega(X_d))_1\subseteq(0,+\infty).}

\item For $b\in E_d$ and $z\in X_d$,
\ee{5tls12}{\phi_b(z)=\e_1\quad\Longleftrightarrow\quad
b=\e_1\text{ and }z=\zero.}
Moreover,
\ee{6tls12}{\partial X_d\cap\phi_b(X_d)\ne\emptyset
\quad\Longleftrightarrow\quad b_1=1.}

\item For every $n\geq1$,
\ee{1tls12a}{J_d=\bigcup_{\omega\in E_d^n}\phi_\omega(J_d),
\qquad\text{in particular }J_d=\bigcup_{b\in E_d}\phi_b(J_d).}
The closure of the limit set is
\ee{2tls12a}{K=J_d\cup\{\phi_\omega(\zero):\omega\in E_d^*\}.}

\item For $|b|>1$,
\begin{equation}\label{eq:fbzbound}
\sup_{z\in X_d}|\phi_b(z)|
\leq\frac1{|b|-1}\longrightarrow0
\qquad\text{as }|b|\to\infty.
\end{equation}
Furthermore,
\ee{*tls12a}{K=\{\zero\}\cup\bigcup_{b\in E_d}\phi_b(K),}
so also
\ee{3tls12a}{K=J_d\cup\{\zero\}\cup\bigcup_{b\in E_d}\phi_b(K).}

\item If $b_1=1$, then the boundary intersection is precisely
\ee{1tls13}{\partial X_d\cap\phi_b(X_d)=\{\phi_b(\zero)\}.}
\end{enumerate}
\end{lemma}
\begin{proof}
For $z\in X_d$ and $b\in E_d$, we have $z_1\geq0$ and $b_1\geq1$.
Hence
\[
(\phi_b(z))_1=\frac{z_1+b_1}{|z+b|^2}>0,
\]
which proves \eqref{eq:3tls12}. If $\omega=b\tau$ is nonempty,
then $\phi_\tau(X_d)\subseteq X_d$, so $\phi_\omega(X_d)\subseteq\phi_b(X_d)$. This proves \eqref{eq:4tls12}.

Since $S$ is an involution and $S(\e_1)=\e_1$, $\phi_b(z)=\e_1\quad\Longleftrightarrow\quad z+b=\e_1$. The latter equality implies $z_1=1-b_1\geq0$, and therefore
$b_1=1$ and $z_1=0$. The only point of $X_d$ with first coordinate
zero is $\zero$, so $z=\zero$ and $b=\e_1$. Conversely,
$\phi_{\e_1}(\zero)=\e_1$, proving \eqref{eq:5tls12}.

For the boundary assertions, recall that
$x\in\partial X_d$ if and only if $|x|^2=x_1$. If $x=\phi_b(z)$,
then $|x|^2=\frac1{|z+b|^2}$, $x_1=\frac{z_1+b_1}{|z+b|^2}$. Thus $x\in\partial X_d$ if and only if $z_1+b_1=1$, which is
equivalent to $b_1=1$ and $z=\zero$. This proves both
\eqref{eq:6tls12} and \eqref{eq:1tls13}.

The coding identity
$\pi_d(b\omega)=\phi_b(\pi_d(\omega))$ gives
$J_d=\bigcup_b\phi_b(J_d)$. Iterating this equality proves
\eqref{eq:1tls12a}. To establish the assertions about $K$, first note
that $|z|\leq1$ for $z\in X_d$. Hence, when $|b|>1$,
\[
|\phi_b(z)|=\frac1{|z+b|}\leq\frac1{|b|-1},
\]
proving \eqref{eq:fbzbound}. Since $E_d$ is unbounded and
$\phi_b(J_d)\subseteq J_d$, this estimate implies $\zero\in K$.

Fix $x\in K\setminus\{\zero\}$ and choose a neighborhood $U$ of
$x$ whose closure avoids $\zero$. By \eqref{eq:fbzbound}, the set $F:=\{b\in E_d:U\cap\phi_b(X_d)\ne\emptyset\}$ is finite. Every neighborhood of $x$ meets $U\cap J_d$ and therefore
$\bigcup_{b\in F}\phi_b(J_d)$. Consequently,
\[
x\in\bigcup_{b\in F}\overline{\phi_b(J_d)}
=\bigcup_{b\in F}\phi_b(K).
\]
The equality follows from continuity of each $\phi_b$ and compactness
of $K$. Conversely, $\phi_b(K)=\overline{\phi_b(J_d)}\subseteq K$
for every $b$. Together with $\zero\in K$, this proves
\eqref{eq:*tls12a}; adjoining $J_d\subseteq K$ gives
\eqref{eq:3tls12a}.

It remains to prove \eqref{eq:2tls12a}. The inclusion
$\phi_b(K)\subseteq K$ and the fact that $\zero\in K$ show that
$\phi_\omega(\zero)\in K$ for every finite word $\omega$, giving
one inclusion. For the other, take $x\in K$ and apply
\eqref{eq:*tls12a} recursively. Either the procedure reaches
$\zero$ after finitely many steps, in which case
$x=\phi_\omega(\zero)$ for a finite word $\omega$, or it gives an
infinite word $\omega$ with $x\in\phi_{\omega|_n}(K)\subseteq\phi_{\omega|_n}(X_d) \quad(n\geq1)$. Uniform shrinking then gives $x=\pi_d(\omega)\in J_d$.
This proves the remaining inclusion.
\end{proof}

In the next lemma we prove that compositions of length at least two map the domain into its interior.

\begin{lemma}\label{l1tls13}
If $\omega\in E_d^*$ and $|\omega|\geq2$, then
\[\partial X_d\cap\phi_\omega(X_d)=\emptyset\text{ or, equivalently, }\phi_\omega(X_d)\subseteq \Int(X_d).\]
\end{lemma}
\begin{proof}
Write $\omega=ab\tau$, where $a,b\in E_d$ and $\tau\in E_d^*$ is allowed to be empty. Since every map of the system sends $X_d$ into itself,
\[\phi_\omega(X_d)=\phi_{ab}(\phi_\tau(X_d))\subseteq\phi_{ab}(X_d).\]
It therefore suffices to prove that $\partial X_d\cap\phi_{ab}(X_d)=\emptyset$ for all $a,b\in E_d$.

Suppose for a contradiction that $x\in\partial X_d\cap\phi_{ab}(X_d)$. Then there exists $y\in X_d$ such that $x=\phi_a(\phi_b(y))$. Since $\phi_b(y)\in X_d$, we have $x\in\partial X_d\cap\phi_a(X_d)$. By \eqref{eq:6tls12}, this implies that $a_1=1$, and then \eqref{eq:1tls13} gives $x=\phi_a(\zero)$. Since $\phi_a$ is injective, comparison with $x=\phi_a(\phi_b(y))$ yields $\phi_b(y)=\zero$. This contradicts \eqref{eq:3tls12}, which states that $\zero\notin\phi_b(X_d)$. Hence $\partial X_d\cap\phi_\omega(X_d)=\emptyset$. Finally, $\phi_\omega(X_d)\subseteq X_d$; therefore, avoiding $\partial X_d$ is equivalent to being contained in the interior $\Int(X_d)$.
\end{proof}

This ``little'' fact has the following rather immediate consequences.
For separable metric spaces,
$\operatorname{TD}(X)=0$ is equivalent to the existence of a basis
of sets that are both open and closed.

\begin{proposition}\label{p2tls13}
For all $\omega\in E_d^\N$ the following statements hold.
\begin{enumerate}
\item[(1)] $\displaystyle\{\pi_d(\omega)\}=\bigcap_{n=0}^\infty\phi_{\omega|_n}(\Int(X_d))$
\item[(2)] $\pi_d(\omega)\in\phi_{\omega|_n}(\Int(X_d))$ for all $n\geq0$.
\item[(3)] $J_d\subseteq \Int(X_d)$.
\item[(4)] The collection $\{J_d\cap\phi_{\omega|_n}(\Int(X_d))\}_{n\geq0}$ forms a local base of topology of $J_d$ at the point $\pi_d(\omega)$.
\item[(5)] $J_d\cap\partial\phi_{\omega|_n}(\Int(X_d))=\emptyset$ for all $n\geq0$.
\item[(6)] $\operatorname{TD}(J_d)=0$.
\item[(7)] The map $\pi_d:E_d^\N\longrightarrow J_d$ is bijective.
\end{enumerate}
\end{proposition}
\begin{proof}
We shall use first the following separation observation. If $a,b\in E_d$, $a\ne b$, $u\in \Int(X_d)$, and $v\in X_d$, then $\phi_a(u)\ne\phi_b(v)$. Indeed, equality and the injectivity of $S$ would give $a+u=b+v$, and hence
\[1\leq|a-b|=|v-u|<1,\]
a contradiction. Here we use $E_d\subseteq\Z^d$, while $u\in \Int(X_d)$, $v\in X_d$, and $\operatorname{diam}(X_d)=1$.

We first prove (3). For every $\omega\in E_d^\N$, $\pi_d(\omega)\in\phi_{\omega|_2}(X_d)$. By Lemma~\ref{l1tls13}, $\phi_{\omega|_2}(X_d)\subseteq \Int(X_d)$. Hence $\pi_d(\omega)\in \Int(X_d)$, and therefore $J_d\subseteq \Int(X_d)$.

The coding identity and (3) now give, for every $n\geq0$,
\[\pi_d(\omega)=\phi_{\omega|_n}(\pi_d(\sigma^n(\omega)))
\in\phi_{\omega|_n}(\Int(X_d)),\]
which proves (2). Consequently, $\pi_d(\omega)$ belongs to the intersection in (1).

Conversely, if $x\in\bigcap_{n=0}^\infty\phi_{\omega|_n}(\Int(X_d))$, then $x\in\phi_{\omega|_n}(X_d)$ for every $n$. The sets $\phi_{\omega|_n}(X_d)$ are nested and their diameters tend to zero, and their intersection is $\{\pi_d(\omega)\}$. Thus $x=\pi_d(\omega)$, proving (1).

We next record that, for every finite word $\alpha\in E_d^*$,
\ee{*p2tls13}{J_d\cap\phi_\alpha(X_d)=\phi_\alpha(J_d).}
For the empty word this is immediate. Let $\alpha=a_1a_2\cdots a_m$ be nonempty. The inclusion from right to left follows from the invariance of $J_d$ and the inclusion $J_d\subseteq X_d$.

For the reverse inclusion, let $x\in J_d\cap\phi_\alpha(X_d)$. Write $x=\pi_d(\tau)$, where $\tau=t_1t_2\cdots\in E_d^\N$, and choose $z\in X_d$ such that $x=\phi_{a_1a_2\cdots a_m}(z)$. Putting $v_1=\phi_{a_2\cdots a_m}(z)\in X_d$, we have $x=\phi_{a_1}(v_1)$. On the other hand, the coding identity gives $x=\phi_{t_1}(\pi_d(\sigma(\tau)))$, where $\pi_d(\sigma(\tau))\in J_d\subseteq \Int(X_d)$. The separation observation therefore implies that $t_1=a_1$. Since $\phi_{a_1}$ is injective,
\[\pi_d(\sigma(\tau))=v_1=\phi_{a_2\cdots a_m}(z).\]

We now repeat the same argument. At the $k$-th step we have $\pi_d(\sigma^{k-1}(\tau)) =\phi_{a_k\cdots a_m}(z)$, and comparison of the two first-level representations gives $t_k=a_k$. Injectivity of $\phi_{a_k}$ then yields $\pi_d(\sigma^k(\tau)) =\phi_{a_{k+1}\cdots a_m}(z)$. Proceeding through $k=m$, we obtain $t_1=a_1$, $t_2=a_2$, $\ldots$, $t_m=a_m$. Thus $\tau=\alpha\rho$ for some $\rho\in E_d^\N$, and consequently $x=\pi_d(\alpha\rho)=\phi_\alpha(\pi_d(\rho))\in\phi_\alpha(J_d)$. This proves the reverse inclusion and hence \eqref{eq:*p2tls13}.

Since each $\phi_\alpha$ is a homeomorphism, $\partial\phi_\alpha(\Int(X_d))=\phi_\alpha(\partial X_d)$. If a point of $J_d$ belonged to this boundary, then it would belong to $J_d\cap\phi_\alpha(X_d)$ and hence, by \eqref{eq:*p2tls13}, to $\phi_\alpha(J_d)\subseteq\phi_\alpha(\Int(X_d))$. This is impossible because an open set is disjoint from its boundary. This proves (5).

For (4), put $U_n=J_d\cap\phi_{\omega|_n}(\Int(X_d))$. By (2), each $U_n$ contains $\pi_d(\omega)$, and it is open in $J_d$. If $U$ is any neighborhood of $\pi_d(\omega)$ in $J_d$, choose $\varepsilon>0$ such that $J_d\cap B(\pi_d(\omega),\varepsilon)\subseteq U$. Since $\operatorname{diam}(\phi_{\omega|_n}(\Int(X_d)))\to0$, we have $U_n\subseteq U$ for all sufficiently large $n$. Thus $(U_n)_{n\geq0}$ is a local base at $\pi_d(\omega)$.

To prove (6), set $O_n=\phi_{\omega|_n}(\Int(X_d))$, so that $U_n=J_d\cap O_n$. We claim that $\partial_{J_d}U_n\subseteq J_d\cap\partial O_n$. Indeed, if $x\in J_d\setminus\partial O_n$, then either $x\in O_n$, in which case $x$ is an interior point of $U_n$ relative to $J_d$, or $x\notin\overline{O_n}$, in which case a neighborhood of $x$ in $J_d$ is disjoint from $U_n$. In either case, $x\notin\partial_{J_d}U_n$. We have therefore shown that $J_d\setminus\partial O_n\subseteq J_d\setminus\partial_{J_d}U_n$. Taking complements relative to $J_d$ gives $\partial_{J_d}U_n\subseteq J_d\cap\partial O_n$. By (5),
\[J_d\cap\partial O_n
=J_d\cap\partial\phi_{\omega|_n}(\Int(X_d))=\emptyset.\]
Hence $\partial_{J_d}U_n=\emptyset$. Since $U_n$ is open in $J_d$, $\Int_{J_d}(U_n)=U_n$. Using $\partial_{J_d}U_n =\overline{U_n}^{\,J_d}\setminus\Int_{J_d}(U_n)$, we obtain $\overline{U_n}^{\,J_d}\setminus U_n=\emptyset$. Since $U_n\subseteq\overline{U_n}^{\,J_d}$ always holds, it follows that $\overline{U_n}^{\,J_d}=U_n$. Thus $U_n$ is also closed in $J_d$, and therefore every $U_n$ is clopen. Since these sets form a local base at every point, $J_d$ has a base of clopen sets, and consequently $\operatorname{TD}(J_d)=0$. This proves (6).

Finally, $\pi_d$ is surjective by the definition of $J_d$. To prove injectivity, suppose that $\pi_d(\omega)=\pi_d(\tau)$ and that $\omega\ne\tau$. Let $n$ be the first coordinate at which $\omega$ and $\tau$ differ. Then $\omega_j=\tau_j$ for $1\leq j<n, \quad\omega_n\ne\tau_n$. Let $\alpha=\omega|_{n-1}=\tau|_{n-1}$ be their common prefix; when $n=1$, $\alpha$ is the empty word and $\phi_\alpha$ is the identity. The coding identity gives
\[
\begin{aligned}
\pi_d(\omega)
&=\phi_\alpha\bigl(\phi_{\omega_n}(\pi_d(\sigma^n(\omega)))\bigr)\mbox{ and }
\pi_d(\tau)
=\phi_\alpha\bigl(\phi_{\tau_n}(\pi_d(\sigma^n(\tau)))\bigr).
\end{aligned}
\]
Since $\pi_d(\omega)=\pi_d(\tau)$ and $\phi_\alpha$ is injective, applying $\phi_\alpha^{-1}$ to both sides yields
\[\phi_{\omega_n}(\pi_d(\sigma^n(\omega)))
=\phi_{\tau_n}(\pi_d(\sigma^n(\tau))).\]
Both tail points belong to $J_d\subseteq \Int(X_d)$, while $\omega_n\ne\tau_n$, contradicting the separation observation. Hence $\omega=\tau$, and $\pi_d$ is bijective. This proves (7).
\end{proof}

We next describe the intersections of first-level images.

\begin{lemma}\label{l1tls14}
If $b,c\in E_d$ and $b\ne c$, then
\[\phi_b(\CJ)\cap\phi_c(\CJ)\ne\emptyset
\quad\Longleftrightarrow\quad
c-b\in\{\pm\e_1,\ldots,\pm\e_d\},\]
where $\e_1,\ldots,\e_d$ are the standard basis vectors of $\R^d$. More precisely, if $q=c-b=\pm\e_j$, then
\[\phi_b(\CJ)\cap\phi_c(\CJ)
=\left\{S\left(b+v_{1/2}+\frac q2\right)\right\}.\]
\end{lemma}

\begin{proof}
Since $S$ is injective,
\begin{align*}
\phi_b(\CJ)\cap\phi_c(\CJ)\ne\emptyset
&\Longleftrightarrow(b+\CJ)\cap(c+\CJ)\ne\emptyset\\
&\Longleftrightarrow x-y=c-b\text{ for some }x,y\in\CJ.
\end{align*}
Put $q=c-b$. Since $b\ne c$ and $b,c\in\Z^d$, $1\leq|q|=|x-y|$. On the other hand, $x,y\in\CJ\subseteq X_d$ and $\operatorname{diam}(X_d)=1$, so $|x-y|\leq1$. Hence $|q|=1$, and the nonzero integer vector $q$ must be one of $\pm\e_1,\ldots,\pm\e_d$.

Equality in the diameter estimate for the ball $X_d=\overline B(v_{1/2},1/2)$ forces $x$ and $y$ to be antipodal. Since $x-y=q$, necessarily $x=v_{1/2}+\frac q2$ and $y=v_{1/2}-\frac q2$. These two points belong to $\CJ$. For $q=\pm\e_1$, they are $\zero$ and $\e_1$. For $q=\pm\e_j$ with $j\geq2$, they are
\[v_{1/2}\pm\frac{\e_j}{2}
=S(\e_1\pm\e_j)
=\phi_{\e_1\pm\e_j}(\zero),\]
and hence belong to $\CJ$ by \eqref{eq:2tls12a}. Thus every listed value of $q$ does yield an intersection. The antipodal pair is unique, so the intersection consists of the single point $S(b+x)=S\left(b+v_{1/2}+\frac q2\right)$. \end{proof}

\subsection{Symbolic convergence}\label{subsec:symbolic-convergence}

We characterize convergence in the limit set and at the additional
points of its closure in terms of the corresponding symbolic addresses.

\begin{lemma}\label{l1tls25}
If $(\omega^{(n)})_{n=1}^\infty$ is a sequence in $E_d^\N$ and $\omega\in E_d^\N$, then
\[\lim_{n\to\infty}\pi_d(\omega^{(n)})=\pi_d(\omega)\quad\Longleftrightarrow\quad\lim_{n\to\infty}\omega^{(n)}=\omega.\]
\end{lemma}
\begin{proof}
The implication ``$\Longleftarrow$'' follows from the continuity of $\pi_d$.

Conversely, suppose that $\pi_d(\omega^{(n)})\longrightarrow\pi_d(\omega)$. Fix $p\geq1$ and put $U_p:=J_d\cap\phi_{\omega|_p}(\Int(X_d))$. By Proposition~\ref{p2tls13}(4), the set $U_p$ is a neighborhood of $\pi_d(\omega)$ in $J_d$. Hence $\pi_d(\omega^{(n)})\in U_p$ for all sufficiently large $n$. In particular,
\[\pi_d(\omega^{(n)})
\in J_d\cap\phi_{\omega|_p}(X_d)
\overset{\eqref{eq:*p2tls13}}{=}\phi_{\omega|_p}(J_d).\]
Thus, for every sufficiently large $n$, there exists $\tau^{(n)}\in E_d^\N$ such that
\[\pi_d(\omega^{(n)})
=\phi_{\omega|_p}\bigl(\pi_d(\tau^{(n)})\bigr)
=\pi_d\bigl((\omega|_p)\tau^{(n)}\bigr).\]
Since $\pi_d$ is injective by Proposition~\ref{p2tls13}(7), we obtain $\omega^{(n)}=(\omega|_p)\tau^{(n)}$. Consequently, $\omega^{(n)}|_p=\omega|_p$ for all sufficiently large $n$. Since this holds for every $p\geq1$, the definition of the product topology on $E_d^\N$ gives $\omega^{(n)}\longrightarrow\omega$. This proves the implication ``$\Longrightarrow$'' and completes the proof.
\end{proof}

\begin{lemma}\label{l1tls27}
Let $(\omega^{(n)})_{n=1}^\infty$ be a sequence in $E_d^\N$ and let $\tau\in E_d^*$. Set $\mathcal A(\tau):=\{\eta\in E_d^*: \phi_\eta(\zero)=\phi_\tau(\zero)\}$. For $\omega\in E_d^\N$, define
\[R_\tau(\omega):=
\begin{cases}
|\omega_{|\eta|+1}|,
&\text{if there exists $\eta\in\mathcal A(\tau)$ such that $\omega|_{|\eta|}=\eta$,}\\
0,&\text{if no such $\eta$ exists.}
\end{cases}\]
Then $R_\tau$ is well defined and
\ee{1tls27}{\pi_d(\omega^{(n)})\longrightarrow\phi_\tau(\zero)
\quad\Longleftrightarrow\quad
R_\tau(\omega^{(n)})\longrightarrow+\infty.}
\end{lemma}
\begin{proof}
We first verify that $R_\tau$ is well defined. Suppose that $\eta,\xi\in\mathcal A(\tau)$ are both prefixes of the same infinite word. Then one is a prefix of the other; say $\xi=\eta\nu$. If $\nu$ were nonempty, then $\phi_\eta(\zero)=\phi_\xi(\zero)=\phi_\eta(\phi_\nu(\zero))$. The injectivity of $\phi_\eta$ would give $\phi_\nu(\zero)=\zero$, contradicting \eqref{eq:4tls12}. Hence $\nu$ is empty and $\eta=\xi$. Thus at most one member of $\mathcal A(\tau)$ can be a prefix of a given infinite word.

Put $x=\phi_\tau(\zero)$. Notice that $x\notin J_d$. Indeed, if $\tau$ is empty, then $x=\zero\notin J_d$ because $J_d\subseteq \Int(X_d)$. If $\tau$ is nonempty, then
\[x=\phi_\tau(\zero)\in\phi_\tau(\partial X_d)
=\partial\phi_\tau(\Int(X_d)),\]
whereas Proposition~\ref{p2tls13}(5) gives $J_d\cap\partial\phi_\tau(\Int(X_d))=\emptyset$.

We shall also use two elementary estimates. Since $|z+b|\geq1$ for $z\in X_d$ and $b\in E_d$, the norm of the differential of $z\mapsto S(z+b)$ is at most $1$ on $X_d$. Thus every $\phi_b$ is $1$-Lipschitz on $X_d$, and hence every finite composition $\phi_\eta$ is $1$-Lipschitz there. Moreover, for $|b|>1$ and $z\in X_d$,
\ee{*l1tls27}{|\phi_b(z)|=\frac1{|z+b|}
\leq\frac1{|b|-|z|}
\leq\frac1{|b|-1}.}

Suppose first that $R_\tau(\omega^{(n)})\longrightarrow+\infty$. For all sufficiently large $n$, there is a unique $\eta_n\in\mathcal A(\tau)$ which is a prefix of $\omega^{(n)}$. Write $\omega^{(n)}=\eta_n b_n\rho^{(n)}, \quad b_n\in E_d$, $\rho^{(n)}\in E_d^\N$. Then $|b_n|=R_\tau(\omega^{(n)})\to+\infty$. Since every $\phi_\eta$ is nonexpanding on $X_d$ and $\phi_{\eta_n}(\zero)=x$, we have
\begin{align*}
|\pi_d(\omega^{(n)})-x|
&=\left|\phi_{\eta_n}\bigl(\phi_{b_n}(\pi_d(\rho^{(n)}))\bigr)-\phi_{\eta_n}(\zero)\right|\\
&\leq\left|\phi_{b_n}(\pi_d(\rho^{(n)}))\right|
\leq\frac{1}{|b_n|-1}\longrightarrow0.
\end{align*}
This proves the implication ``$\Longleftarrow$''.

Conversely, suppose that $\pi_d(\omega^{(n)})\longrightarrow x$ but $R_\tau(\omega^{(n)})$ does not tend to $+\infty$. Passing to a subsequence, we may assume that $R_\tau(\omega^{(n)})\leq M$ for some $M<\infty$ and every $n$. Let
$\widehat E_d=E_d\cup\{\infty\}$ be the one-point compactification
of the discrete space $E_d$. Since $E_d$ is countable, $\widehat E_d$
is compact and metrizable. The countable product $\widehat E_d^\N$
is therefore compact and metrizable. Passing to a further subsequence,
we may assume that $\omega^{(n)}$ converges coordinatewise in
$\widehat E_d^\N$ to a point
$\widehat\alpha=(\alpha_j)_{j=1}^\infty$.

Suppose first that every coordinate of $\widehat\alpha$ belongs to $E_d$, so that $\alpha:=\widehat\alpha\in E_d^\N$. Since every point of $E_d$ is isolated, for each fixed $m\geq1$ we have $\omega^{(n)}|_m=\alpha|_m$ for all sufficiently large $n$. Hence both $\pi_d(\omega^{(n)})$ and $\pi_d(\alpha)$ eventually belong to $\phi_{\alpha|_m}(X_d)$, and therefore
\[|\pi_d(\omega^{(n)})-\pi_d(\alpha)|
\leq\operatorname{diam}(\phi_{\alpha|_m}(X_d))\]
for all sufficiently large $n$. Since these diameters tend to zero as $m\to\infty$, it follows that $\pi_d(\omega^{(n)})\longrightarrow\pi_d(\alpha)\in J_d$. This is impossible because, as observed above, $x=\phi_\tau(\zero)\notin J_d$.

Therefore, some coordinate of the limit is $\infty$. Let $k\geq1$ be the first such coordinate and let $\eta=\alpha_1\cdots\alpha_{k-1}\in E_d^*$, where $\eta$ is the empty word when $k=1$. Then, for all sufficiently large $n$, $\omega^{(n)}|_{k-1}=\eta, \quad |\omega_k^{(n)}|\longrightarrow+\infty$. Here convergence of the $k$-th coordinate to $\infty$ in $\widehat E_d$ is equivalent to convergence of its norm to $+\infty$, because every norm-bounded subset of $E_d$ is finite. Writing $\omega^{(n)}=\eta\,\omega_k^{(n)}\rho^{(n)}$, the nonexpansion of $\phi_\eta$ and \eqref{eq:*l1tls27} give
\[|\pi_d(\omega^{(n)})-\phi_\eta(\zero)|
\leq\frac1{|\omega_k^{(n)}|-1}\longrightarrow0.\]
Consequently, $\pi_d(\omega^{(n)})\longrightarrow\phi_\eta(\zero)$. Since the left-hand side also converges to $x$, we have $\phi_\eta(\zero)=x$, so $\eta\in\mathcal A(\tau)$. Consequently, $R_\tau(\omega^{(n)})=|\omega_k^{(n)}|\longrightarrow+\infty$, contradicting $R_\tau(\omega^{(n)})\leq M$. This proves the implication ``$\Longrightarrow$'' and completes the proof.
\end{proof}

\section{Connectivity, local connectivity and topological dimension}\label{sec:connectivity}

In this section we prove that $\overline J_d$ is connected and locally
connected, and hence is a Peano continuum. In particular, it is arcwise
connected and locally arcwise connected. We also show that it contains
a simple closed curve, so it is not a dendrite and some pairs of its
points are joined by more than one arc. We also construct
piecewise real-analytic Jordan curves with diameters tending to zero.
Finally, we show that $\operatorname{TD}(\overline J_d)=1$ and that
$\overline J_d$ is regular in the sense of Menger, and hence rational,
for every $d\geq1$.

\begin{theorem}\label{t1tls15}
The set $\CJ$ is connected.
\end{theorem}

\begin{proof}
Let
\[\Delta_d:=\{x\in\R^d:0\leq x_1\leq1\text{ and }x_j=0\text{ for all }j=2,3,\ldots,d\}.\]
For every integer $n\geq0$, set
\[Z_n:=\bigcup_{|\omega|\leq n}\phi_\omega(\Delta_d).\]
For all $n\geq0$, we have
\begin{align}
Z_0&=\Delta_d,\label{eq:1tls17}\\
Z_n&\subseteq Z_{n+1}.\label{eq:2tls17}
\end{align} Indeed, $\{\omega\in E_d^*:|\omega|\leq n\} \subseteq\{\omega\in E_d^*:|\omega|\leq n+1\}$, so every set $\phi_\omega(\Delta_d)$ occurring in the union defining $Z_n$ also occurs in the union defining $Z_{n+1}$. In particular
\ee{3tls17}{\zero,\e_1\in\Delta_d\subseteq Z_n}
for all $n\geq0$.

We shall prove by induction on $n\in\N_0$ the following.

\begin{claim}\label{cl:connected-Zn}
For every $n\in\N_0$, the set $Z_n$ is connected.
\end{claim}

\begin{proof}[Proof of the claim]
The base of induction immediately follows from \eqref{eq:1tls17}.

For the inductive step, suppose that $n\in\N_0$ and the set $Z_n$ is connected. By \eqref{eq:3tls17}, for every $m\in\N$ and every $b\in\Z^{d-1}$ that
\[\phi_{(m,b)}(\e_1)=\phi_{(m+1,b)}(\zero)\in\phi_{(m,b)}(Z_n)\cap\phi_{(m+1,b)}(Z_n).\]
By the inductive hypothesis, $Z_n$ is connected, and therefore every set $\phi_{(m,b)}(Z_n)$ is connected. Moreover, consecutive sets intersect by the preceding identity. For $N\geq1$, set $C_N:=\bigcup_{m=1}^N\phi_{(m,b)}(Z_n)$. The set $C_1$ is connected. If $C_N$ is connected, then $C_N\cap\phi_{(N+1,b)}(Z_n)\ne\emptyset$, so $C_{N+1}=C_N\cup\phi_{(N+1,b)}(Z_n)$ is connected. Thus every $C_N$ is connected. Since $C_1\subseteq C_2\subseteq\cdots$, their union is connected. Hence $\bigcup_{m=1}^\infty\phi_{(m,b)}(Z_n)$ is connected. Furthermore, $\zero\in Z_n$, so $\phi_{(m,b)}(\zero)\in\phi_{(m,b)}(Z_n)$ for every $m\geq1$. Also,
\[|\phi_{(m,b)}(\zero)|
=|S(m,b)|
=\frac{1}{\sqrt{m^2+|b|^2}}\longrightarrow0.\]
Thus $\phi_{(m,b)}(\zero)\to\zero$, and consequently $\zero\in\overline{\bigcup_{m=1}^\infty\phi_{(m,b)}(Z_n)}$. It therefore follows that the set $\{\zero\}\cup\bigcup_{m=1}^\infty\phi_{(m,b)}(Z_n)$ is connected. Hence, the set

\[\{\zero\}\cup\bigcup_{e\in E_d}\phi_e(Z_n)=\bigcup_{b\in\Z^{d-1}}\left(\{\zero\}\cup\bigcup_{m=1}^\infty\phi_{(m,b)}(Z_n)\right)\]
is connected. Thus, the set
\[Z_{n+1}=Z_n\cup\left(\{\zero\}\cup\bigcup_{e\in E_d}\phi_e(Z_n)\right)\]
is connected (both terms in this union are connected and both contain $\zero$). This completes the induction.
\end{proof}

Applying Claim~\ref{cl:connected-Zn} and \eqref{eq:2tls17}, we therefore get that the set
\[\bigcup_{\omega\in E_d^*}\phi_\omega(\Delta_d)=\bigcup_{n=0}^\infty Z_n\]
is connected. We now justify that
\ee{4tls17}{\CJ=\overline{\bigcup_{\omega\in E_d^*}\phi_\omega(\Delta_d)}.}
Restricting the system to the symbols $(m,0,\ldots,0)$ gives the one-dimensional continued-fraction system on the first coordinate. Since $\overline J_1=[0,1]$, embedded in the first coordinate axis, we obtain $\Delta_d\subseteq\CJ$. Since $\phi_\omega(\CJ)\subseteq\CJ$ for every $\omega\in E_d^*$, it follows that
\[\overline{\bigcup_{\omega\in E_d^*}\phi_\omega(\Delta_d)}\subseteq\CJ.\]

Conversely, $\zero\in\Delta_d$, so every point $\phi_\omega(\zero)$ belongs to the union in \eqref{eq:4tls17}. Moreover, if $\tau\in E_d^\N$, then $\phi_{\tau|_n}(\zero)\longrightarrow\pi_d(\tau)$, because both points belong to $\phi_{\tau|_n}(X_d)$ and the diameters of these sets tend to zero. Hence
\[J_d\subseteq\overline{\bigcup_{\omega\in E_d^*}\phi_\omega(\Delta_d)}.\]
By \eqref{eq:2tls12a}, $\CJ=J_d\cup\{\phi_\omega(\zero):\omega\in E_d^*\}$, and therefore the reverse inclusion in \eqref{eq:4tls17} also holds.

The closure of a connected set is connected, so \eqref{eq:4tls17} shows that $\CJ$ is connected.
\end{proof}

\begin{theorem}\label{t1tls18}
The set $\CJ$ is a locally connected continuum.
\end{theorem}

\begin{proof}
Put $K=\CJ$ and fix $\varepsilon>0$. Since, for $|b|>1$,
\[\sup_{z\in K}|\phi_b(z)|
\leq\frac{1}{|b|-1}\longrightarrow0
\qquad\text{as }|b|\to\infty,\]
we may choose $k\in\N$ such that, for the finite set
\[D:=\{b\in E_d:b_1\leq k\text{ and }|b_j|\leq k
\text{ for }2\leq j\leq d\},\]
we have
\ee{1tls18}{\phi_b(K)\subseteq B(\zero,\varepsilon/2)
\quad\text{for every }b\in E_d\setminus D.}

We claim that
\[T_\varepsilon:=\{\zero\}\cup
\bigcup_{b\in E_d\setminus D}\phi_b(K)\]
is connected. Write a symbol of $E_d$ as $(m,p)$ with $m\in\N$ and $p\in\Z^{d-1}$, and put
\[s(p)=\begin{cases}
k+1,& |p_j|\leq k\text{ for every transverse coordinate }j,\\
1,& |p_j|>k\text{ for at least one transverse coordinate }j.
\end{cases}\]
Indeed, fix $p\in\Z^{d-1}$. If $|p_j|\leq k$ for every transverse coordinate $j$, then $(m,p)\notin D$ if and only if $m>k$, or equivalently $m\geq k+1=s(p)$. If $|p_j|>k$ for at least one transverse coordinate $j$, then $(m,p)\notin D$ for every $m\geq1$, and in this case $s(p)=1$. Consequently,
\[E_d\setminus D
=\{(m,p):p\in\Z^{d-1}\text{ and }m\geq s(p)\}.\]
Substituting this description into the definition of $T_\varepsilon$ gives
\[T_\varepsilon
=\bigcup_{p\in\Z^{d-1}}
\left(\{\zero\}\cup\bigcup_{m=s(p)}^\infty\phi_{(m,p)}(K)\right).\]
Here the point $\zero$ may be inserted into every set indexed by $p$, since taking the union of repeated copies of the same singleton $\{\zero\}$ does not change the resulting set.
By Theorem~\ref{t1tls15}, every set $\phi_{(m,p)}(K)$ is connected. Consecutive symbols differ by $\e_1$, so Lemma~\ref{l1tls14} gives $\phi_{(m,p)}(K)\cap\phi_{(m+1,p)}(K)\ne\emptyset$. Thus the set $A_p:=\bigcup_{m=s(p)}^\infty\phi_{(m,p)}(K)$ is connected. Moreover, $\operatorname{dist}(\zero,\phi_{(m,p)}(K))\longrightarrow0 $ as $m\to\infty$. Since $\phi_{(m,p)}(K)\subseteq A_p$ for every $m\geq s(p)$, this implies that $\zero\in\overline{A_p}$. The closure $\overline{A_p}$ is connected, and $A_p\subseteq A_p\cup\{\zero\}\subseteq\overline{A_p}$; hence $A_p\cup\{\zero\}$ is connected. Finally, $T_\varepsilon =\bigcup_{p\in\Z^{d-1}}\bigl(A_p\cup\{\zero\}\bigr)$, and all the sets in this union contain the common point $\zero$. Therefore their union $T_\varepsilon$ is connected. By \eqref{eq:1tls18}, $T_\varepsilon\subseteq\overline B(\zero,\varepsilon/2)$. Therefore $C_\varepsilon:=\overline{T_\varepsilon}$ is a continuum of diameter at most $\varepsilon$. Since $T_\varepsilon\subseteq K$ and $K$ is closed, $C_\varepsilon\subseteq K$. Moreover,
\ee{2tls18}{K=C_\varepsilon\cup\bigcup_{b\in D}\phi_b(K).}

We now prove by induction that, for every $n\geq0$, there exist a finite set $F_n\subseteq E_d^n$ and a finite union $A_n$ of continua of diameter at most $\varepsilon$ such that
\ee{3tls18}{K=A_n\cup\bigcup_{\omega\in F_n}\phi_\omega(K).}
For $n=0$, take $A_0=\emptyset$ and $F_0=\{\emptyset\}$. Suppose \eqref{eq:3tls18} holds for $n$. Substituting \eqref{eq:2tls18} into every remaining copy of $K$ gives
\begin{align*}
K&=A_n\cup\bigcup_{\omega\in F_n}\phi_\omega(C_\varepsilon)
\cup\bigcup_{\omega\in F_n}\bigcup_{b\in D}\phi_{\omega b}(K).
\end{align*}
Set
\[A_{n+1}:=A_n\cup\bigcup_{\omega\in F_n}\phi_\omega(C_\varepsilon),
\qquad
F_{n+1}:=\{\omega b:\omega\in F_n,\ b\in D\}.\]
The set $F_{n+1}$ is finite. Since every $\phi_\omega$ is nonexpanding on $X_d$, each $\phi_\omega(C_\varepsilon)$ is a continuum of diameter at most $\varepsilon$. This completes the induction.

Finally,
\[\sup_{\omega\in E_d^n}\operatorname{diam}(\phi_\omega(K))
\longrightarrow0\qquad\text{as }n\to\infty.\]

We use the following characterization due to Sierpi\'nski: a metric continuum $X$ is locally connected if and only if, for every $\delta>0$, there exist finitely many subcontinua $C_1,\ldots,C_N$ of $X$ such that
\[X=C_1\cup\cdots\cup C_N
\qquad\text{and}\qquad
\operatorname{diam}(C_i)<\delta
\quad\text{for }1\leq i\leq N.\]
An exact reference is \cite{Si}; see also \cite[Chapter~VI, \S 50, II, pp.~254--260]{Ku}.

Now let $\delta>0$ and carry out the preceding construction with $\varepsilon=\delta/2$. Choose $n$ so large that every continuum $\phi_\omega(K)$ with $\omega\in F_n$ has diameter at most $\delta/2$. Equation \eqref{eq:3tls18} then represents $K$ as a finite union of continua of diameter at most $\delta/2<\delta$. The Sierpi\'nski characterization therefore implies that $K=\CJ$ is locally connected. It is a continuum by Theorem~\ref{t1tls15}.
\end{proof}

We shall use two classical theorems.  The Mazurkiewicz--Moore--Menger
theorem states that every complete locally connected metric space is
locally arcwise connected; see
\cite[Chapter~VI, \S~50, I, Theorem~1, p.~254]{Ku}.  The
Hahn--Mazurkiewicz--Sierpi\'nski theorem states that a metric continuum is
locally connected if and only if it is a continuous image of the interval
$[0,1]$; see
\cite[Chapter~VI, \S~50, II, Theorem~2, p.~256]{Ku}.

\begin{theorem}\label{t1tls20}
$\CJ$ is a Peano continuum.
Equivalently, it is a metrizable continuous image of the interval $[0,1]$.
In particular, it is locally arcwise connected and arcwise connected.
\end{theorem}

\begin{proof}
By Theorem~\ref{t1tls18}, $\CJ$ is a locally connected metric continuum.
In particular, it is compact and hence complete.  The
Mazurkiewicz--Moore--Menger theorem therefore implies that $\CJ$ is
locally arcwise connected. Note also that since $\CJ$ is connected, it is also arcwise connected. 

The Hahn--Mazurkiewicz--Sierpi\'nski theorem, applied once more to the
locally connected metric continuum $\CJ$, gives a continuous surjection $f\colon[0,1]\longrightarrow\CJ$. Thus $\CJ$ is a Peano continuum, and all the assertions of the theorem
follow.
\end{proof}

We recall that a locally connected continuum is a dendrite if and only if it contains no simple closed (Jordan) curve. Lemma~\ref{l1tls14} leads to the following theorem.

\begin{theorem}\label{t2tls20}
The set $\CJ$ contains a simple closed curve and therefore is not a dendrite.
\end{theorem}

\begin{proof}
Let $\e_1,\e_2$ be the first two standard basis vectors and set
\[b_0=\e_1,\qquad b_1=2\e_1,\qquad
b_2=2\e_1+\e_2,\qquad
b_3=\e_1+\e_2.\]
All four vectors belong to $E_d$. Put $K_i=\phi_{b_i}(\CJ)$, $i=0,1,2,3$, with indices understood modulo $4$. Consecutive symbols differ by a signed standard basis vector:
\[b_1-b_0=\e_1,\quad
b_2-b_1=\e_2,\quad
b_3-b_2=-\e_1,\quad
b_0-b_3=-\e_2.\]
Therefore, by Lemma~\ref{l1tls14}, each consecutive intersection is a singleton: $K_i\cap K_{i+1}=\{p_i\}$, $i=0,1,2,3$. The two nonconsecutive pairs are disjoint, since $|b_2-b_0|=|b_3-b_1|=\sqrt2$. The four points $p_0,p_1,p_2,p_3$ are distinct; otherwise a point would belong to two nonconsecutive sets.

By Theorem~\ref{t1tls18}, $\CJ$ is a locally connected continuum and hence is arcwise connected. Each $K_i$, being homeomorphic to $\CJ$, is also arcwise connected. Choose an arc $A_i\subseteq K_i$ whose endpoints are $p_{i-1}$ and $p_i$. For every $i$ modulo $4$, $A_i\cap A_{i+1}\subseteq K_i\cap K_{i+1}=\{p_i\}$, where the last equality follows from Lemma~\ref{l1tls14}. On the other hand, $p_i$ is an endpoint of both $A_i$ and $A_{i+1}$, so $p_i\in A_i\cap A_{i+1}$. Therefore, $A_i\cap A_{i+1}=\{p_i\}$. Nonconsecutive arcs are disjoint because they are contained in the corresponding nonconsecutive sets $K_i$. Thus the four arcs meet cyclically, only at their endpoints. Consequently, $A_0\cup A_1\cup A_2\cup A_3$ is homeomorphic to the unit circle. Hence $\CJ$ contains a Jordan curve and is not a dendrite.
\end{proof}

We now give an explicit construction of Jordan curves in $\CJ$ with
additional regularity. Recall also that a \emph{regular real-analytic
arc} is the image of an injective map $\gamma:[0,1]\to\R^d$ that
extends to a real-analytic map on an open interval containing
$[0,1]$ and satisfies $\gamma'(t)\ne\zero$ for every $t\in[0,1]$.

\begin{theorem}
\label{t:piecewise-analytic-jordan-curves}
For every $d\geq2$, the set $\CJ$ contains a Jordan curve consisting
of four regular real-analytic arcs. Moreover, there is a sequence
of pairwise distinct such curves whose diameters tend to zero.
In particular, these curves are piecewise smooth and rectifiable.
\end{theorem}

\begin{proof}
Put $K:=\CJ$. As shown in the proof of Theorem~\ref{t1tls15},
the interval $I:=[\zero,\e_1]=\Delta_d$ is contained in $K$.
Also, $\phi_a(K)\subseteq K$ for every $a\in E_d$, by
\eqref{eq:*tls12a}. All curves below lie in the plane spanned by
$\e_1$ and $\e_2$.

Define
\[
A_\pm:=\{\zero\}\cup
\{S(t\e_1\pm\e_2):t\geq1\}.
\]
The sets $A_+, A_-$ are contained in $K$. Indeed, let $t \geq 1$ and write $t=n+s$ with
$n\in\N$ and $s\in[0,1]$. Then
$S(t\e_1\pm\e_2)=\phi_{n\e_1\pm\e_2}(s\e_1)\in K$,
since $s\e_1\in I$ and $n\e_1\pm\e_2\in E_d$.

To show that $A_+$ and $A_-$ are arcs, define
$a_\pm:[0,1]\to\R^d$ by
\begin{equation}\label{eq:piecewise-arc-parametrization}
 a_\pm(u):=\frac{u}{1+u^2}\e_1
 \pm\frac{u^2}{1+u^2}\e_2,
 \qquad 0\le u\le1.
\end{equation}
For $u>0$, direct substitution gives
\[
a_\pm(u)=S(u^{-1}\e_1\pm\e_2),
\]
while $a_\pm(0)=\zero$. Since $u\mapsto u^{-1}$ maps $(0,1]$
onto $[1,\infty)$, it follows that
\[
 a_\pm([0,1])=A_\pm.
\]
Each map $a_\pm$ is continuous and is injective on $(0,1]$ since both the map $u\mapsto u^{-1}$ and the inversion $S$ are injective. Moreover, $a_\pm(u)\ne\zero$
for $u>0$, so $a_\pm$ is injective on all of $[0,1]$.
Consequently, $a_\pm$ is a homeomorphism from $[0,1]$ onto
$A_\pm$, proving that $A_+$ and $A_-$ are arcs.

The endpoints of each of these arcs are the images of $0$
and $1$ under its parametrization. Explicitly,
\[
 a_\pm(0)=\zero,\qquad
 a_\pm(1)=\frac{\e_1\pm\e_2}{2}=:p_\pm.
\]
In the original parameter $t$, the endpoint $p_\pm$ corresponds
to $t=1$, since $|\e_1\pm\e_2|^2=2$. The endpoint $\zero$
corresponds to the limit
\[
 S(t\e_1\pm\e_2)
 =\frac{t}{t^2+1}\e_1
 \pm\frac{1}{t^2+1}\e_2
 \longrightarrow\zero
 \qquad(t\to\infty),
\]
which is included explicitly in the definition of $A_\pm$.
For $u>0$, this equals $S(u^{-1}\e_1\pm\e_2)$.
The maps $a_\pm$ are injective on $[0,1]$, are real-analytic
on a neighborhood of this interval, and satisfy
$|a_\pm'(u)|=(1+u^2)^{-1}>0$, including at the endpoints.
Thus $A_\pm$ are regular real-analytic arcs.

Put $b:=\e_1$, $c:=\e_1+\e_2$, and define
\begin{equation}\label{eq:piecewise-jordan-curve}
\Gamma:=I\cup\phi_b(A_+)\cup\phi_c(A_-)\cup A_+.
\end{equation}
Every arc in this union is contained in $K$. Their endpoints,
in cyclic order, are
\[
\zero,\qquad \e_1,\qquad
q:=\frac35\e_1+\frac15\e_2,\qquad
p_+=\frac12\e_1+\frac12\e_2.
\]
Indeed, $\phi_b(\zero)=\e_1$, $\phi_c(\zero)=p_+$, and
$b+p_+=c+p_-=\frac32\e_1+\frac12\e_2$, whose image under $S$
is $q$. In particular, $\phi_b(A_+)$ and $\phi_c(A_-)$ have
the common endpoint $q$.

To verify that there are no other intersections, apply inversion
on the one-point compactification, with $S(\zero)=\infty$ and
$S(\infty)=\zero$. The four arcs in
\eqref{eq:piecewise-jordan-curve} become, respectively,
\[
\begin{gathered}
\{t\e_1:t\geq1\}\cup\{\infty\},\qquad b+A_+,\\
c+A_-,\qquad
\{t\e_1+\e_2:t\geq1\}\cup\{\infty\}.
\end{gathered}
\]
The first and last sets are parallel rays with only the point
$\infty$ in common. By \eqref{eq:piecewise-arc-parametrization},
$b+A_+$ lies in $0\leq x_2\leq1/2$, meeting the line $x_2=0$
only at $b$ and the line $x_2=1/2$ only at $b+p_+$.
Similarly, $c+A_-$ lies in $1/2\leq x_2\leq1$, meeting the
line $x_2=1$ only at $c$ and the line $x_2=1/2$ only at
$c+p_-$. Thus the two finite arcs meet precisely at
$b+p_+=c+p_-$, and they meet the two rays only at $b$ and $c$,
respectively.

Inverting back, the four arcs of $\Gamma$ meet cyclically only
at the four distinct endpoints displayed above. Concatenating
their injective parametrizations and identifying the initial
and final endpoints gives a continuous bijection from a circle
onto $\Gamma$. It is a homeomorphism, since the circle is compact
and $\R^d$ is Hausdorff. Hence $\Gamma$ is a Jordan curve.

The interval $I$ is regular real-analytic, as is $A_+$ by
\eqref{eq:piecewise-arc-parametrization}. Each map $\phi_a$ is a
real-analytic diffeomorphism on a neighborhood of $X_d$: its pole
$-a$ is outside $X_d$, and inversion has nonsingular derivative
away from $\zero$. Therefore $\phi_b(A_+)$ and $\phi_c(A_-)$
are also regular real-analytic arcs. This proves the asserted
finite-piece regularity. Each of these compact arcs has finite
length, so $\Gamma$ is rectifiable.

Finally, for $m\geq1$, put $\Gamma_m:=\phi_{m\e_1}(\Gamma)$.
Every $\Gamma_m\subseteq K$ is again a Jordan curve consisting
of four regular real-analytic arcs. For $x\in X_d$, the inequality
$x_1\geq0$ gives $|m\e_1+x|\geq m$. Consequently,
$\|D\phi_{m\e_1}(x)\|\leq m^{-2}$, and convexity of $X_d$
implies
\begin{equation}\label{eq:piecewise-jordan-diameters}
0<\operatorname{diam}\Gamma_m
\leq m^{-2}\operatorname{diam}\Gamma\longrightarrow0.
\end{equation}
Thus infinitely many of the curves $\Gamma_m$ are distinct;
passing to a subsequence gives the required sequence.
\end{proof}

\begin{definition}\label{def:menger-regular-rational}
Let $Y$ be a continuum, and let $\partial_Y U$ denote the boundary of
$U\subseteq Y$ relative to $Y$. We call $Y$ \emph{regular in the sense
of Menger} if, for every $x\in Y$ and every relatively open
neighborhood $V$ of $x$, there is a relatively open set $U$ such that
$x\in U\subseteq V$ and $\partial_Y U$ is finite. We call $Y$
\emph{rational} if the same condition holds with $\partial_Y U$ at
most countable. Equivalently, these conditions require a basis of
relatively open sets with finite or at most countable boundaries,
respectively. Every regular continuum is rational; see
\cite[Section~2]{DM2021}.
\end{definition}

\begin{theorem}\label{thm:menger-regular}
For every $d\geq1$, the continuum $\CJ$ is regular in the
sense of Menger and hence rational.
\end{theorem}

\begin{proof}
For $d=1$, Theorem~\ref{t1tls12} gives $\overline J_1=[0,1]$, whose relatively
open intervals form a basis with finite boundaries. Thus assume
$d\geq2$ and write $K=\CJ$ and $K_b:=\phi_b(K)$ for $b\in E_d$.
By Lemma~\ref{l1tls14}, distinct sets $K_b$ and $K_c$ meet only when
$c-b\in\{\pm\e_1,\ldots,\pm\e_d\}$, and every nonempty intersection
is a singleton. In particular, each $K_b$ meets at most $2d$ other
first-level images.

Fix $\varepsilon>0$, choose $R>1+2/\varepsilon$, and put
\[
F:=\{b\in E_d:|b|\leq R\},
\qquad
T:=\{\zero\}\cup\bigcup_{b\in E_d\setminus F}K_b.
\]
The set $F$ is finite and nonempty. By \eqref{eq:fbzbound},
\[
\sup_{x\in K}|\phi_b(x)|\leq\frac1{|b|-1}
\qquad(|b|>1),
\]
so $T\subseteq\overline B(\zero,(R-1)^{-1})$ and
\[
\operatorname{diam}T\leq\frac2{R-1}<\varepsilon.
\]
The set $T$ is compact. Indeed, a sequence in $T$ either has a
subsequence constantly equal to $\zero$, has a subsequence in one
fixed compact set $K_b$ with $b\notin F$, or has a subsequence
$x_j\in K_{b_j}$ with $|b_j|\to\infty$. In the last case the
preceding estimate gives $x_j\to\zero\in T$.

Equation~\eqref{eq:*tls12a} now gives the finite compact cover
\begin{equation}\label{eq:regular-first-cover}
K=T\cup\bigcup_{b\in F}K_b.
\end{equation}
Its distinct members have finite intersections. This is already
known for $K_b\cap K_c$. Moreover, $\zero\notin K_b$ by
\eqref{eq:3tls12}, so, for $b\in F$,
\[
K_b\cap T
=\bigcup_{c\in E_d\setminus F}(K_b\cap K_c),
\qquad
\#(K_b\cap T)\leq2d.
\]

For $N\geq1$, define
\begin{equation}\label{eq:regular-small-cover}
\mathcal C_N:=
\{\phi_\omega(T):\omega\in F^j,\ 0\leq j<N\}
\cup
\{\phi_\omega(K):\omega\in F^N\},
\end{equation}
where $F^0=\{\emptyset\}$ and $\phi_\emptyset$ is the identity.
Repeatedly substituting \eqref{eq:regular-first-cover} into each
remaining set $\phi_\omega(K)$ shows that $\mathcal C_N$ is a finite
compact cover of $K$. Distinct members of this cover have finite
intersections. To verify this inductively, note that the new sets
inside a fixed $\phi_\omega(K)$ are the images under the injective
map $\phi_\omega$ of the members of \eqref{eq:regular-first-cover}.
Their intersections are therefore finite. Sets contained in two
distinct members of the preceding cover can intersect only within
the finite intersection of those two members.

By Lemma~\ref{l:uniform-shrinking}, every $\phi_\omega$ is
nonexpanding on $X_d$. Hence
\[
\operatorname{diam}\phi_\omega(T)
\leq\operatorname{diam}T<\varepsilon.
\]
The same lemma gives, for $\omega\in F^N$,
\[
\operatorname{diam}\phi_\omega(K)
\leq4^{-\lfloor N/2\rfloor}\operatorname{diam}K
\leq4^{-\lfloor N/2\rfloor}.
\]
Choose $N$ so large that $4^{-\lfloor N/2\rfloor}<\varepsilon$.
Then every member of $\mathcal C_N$ has diameter less than
$\varepsilon$ and finite boundary in $K$. For the latter assertion,
since $\mathcal C_N$ is a finite closed cover, we have
\[
\partial_K C
\subseteq\bigcup_{\substack{C'\in\mathcal C_N\\C'\ne C}}
(C\cap C')
\qquad(C\in\mathcal C_N).
\]
Indeed, every boundary point of the closed set $C$ is a limit of
points in $K\setminus C$, and these points lie in the finite union
of the other closed members of the cover. The displayed union is
finite because distinct members have finite intersections.

For $x\in K$, put
\[
U_x:=K\setminus
\bigcup_{\substack{C\in\mathcal C_N\\x\notin C}}C.
\]
This is a relatively open neighborhood of $x$. If $y\in U_x$,
choose $C\in\mathcal C_N$ containing $y$. By the definition of
$U_x$, this $C$ must also contain $x$. Since
$\operatorname{diam}C<\varepsilon$, we obtain
\[
x\in U_x\subseteq B(x,\varepsilon)\cap K.
\]
Furthermore,
\[
\partial_K U_x
\subseteq
\bigcup_{\substack{C\in\mathcal C_N\\x\notin C}}\partial_K C,
\]
so $\partial_K U_x$ is finite. Since $x$ and $\varepsilon$ were
arbitrary, these neighborhoods form a basis as required by
Definition~\ref{def:menger-regular-rational}. Thus $K$ is regular
and consequently rational.
\end{proof}

We summarize these conclusions and determine the topological dimension of $\CJ$.

\begin{theorem}\label{t1tls23}
For every $d\geq1$, the following statements hold, with $d\geq2$ required in (3)--(5).
\begin{enumerate}
\item[(1)] $\operatorname{TD}(J_d)=0$ and $\operatorname{TD}(\CJ)=1$.
\item[(2)] $\CJ$ is a Peano continuum; equivalently, it is a metrizable
continuous image of the interval $[0,1]$.
\item[(3)] $\CJ$ contains a simple closed curve and is not a dendrite.
\item[(4)] Some pairs of points of $\CJ$ are joined by more than one arc.
\item[(5)] $\CJ$ contains Jordan curves of arbitrarily small positive
diameter, each consisting of four regular real-analytic arcs.
\item[(6)] $\CJ$ is regular in the sense of Menger and hence rational.
\end{enumerate}
\end{theorem}

\begin{proof}
Statement~(6) is Theorem~\ref{thm:menger-regular}.

For $d=1$, Theorem~\ref{t1tls12} gives
$J_1=[0,1]\setminus\mathbb Q$ and $\overline J_1=[0,1]$.
The intersections of $J_1$ with intervals having rational endpoints
form a clopen basis, so $\operatorname{TD}(J_1)=0$.
Also, $\operatorname{TD}(\overline J_1)=1$ and $\overline J_1$ is a Peano continuum.
Thus (1)--(2) hold for $d=1$.

Now let $d\geq2$. Only the equality $\operatorname{TD}(\CJ)=1$
remains to be proved.
Put
\[
D_d:=\{\phi_\omega(\zero):\omega\in E_d^*\}.
\]
Equation~\eqref{eq:2tls12a} gives $\CJ=J_d\cup D_d$.
We have $\operatorname{TD}(J_d)=0$ by Proposition~\ref{p2tls13}(6).
The set $D_d$ is countable and metrizable, so $\operatorname{TD}(D_d)=0$.
The addition theorem for $\operatorname{TD}$ of
separable metrizable spaces therefore yields
\[
\operatorname{TD}(\CJ)
\leq\operatorname{TD}(J_d)+\operatorname{TD}(D_d)+1=1;
\]
see \cite{HW}. On the other hand, the interval
$\Delta_d=[\zero,\e_1]$ is contained in $\CJ$, as shown in the proof of
Theorem~\ref{t1tls15}. Monotonicity of $\operatorname{TD}$ gives
$\operatorname{TD}(\CJ)\geq\operatorname{TD}(\Delta_d)=1$.
Thus $\operatorname{TD}(\CJ)=1$.
\end{proof}

\section{A universal dendrite in \texorpdfstring{$\CJ$}{the limit-set closure}}\label{sec:dendrite}

The continuum $\CJ$ is not a dendrite, by
Theorem~\ref{t2tls20}. However, we construct a subsystem
of $\mathcal S_d$ whose limit set has closure homeomorphic
to the Wa\.{z}ewski universal dendrite and contained in $\CJ$.

Let $u=(1,0,\ldots,0)\in\Z^{d-1}$ (with the evident interpretation $u=1$ when $d=2$), and set
\[
P:=\{3ku:k\in\Z\},\qquad A:=\N\times P\subset E_d.
\]
Let $J_A:=\pi_d(A^\N)$, $K_A:=\overline{J_A}$ and note that $K_A\subseteq\CJ$. 

Since $0\in P$, the alphabet $A$ contains every $(m,0)$, $m\geq1$. The subsystem obtained by using only these symbols is the ordinary one-dimensional continued-fraction system. Consequently,
\ee{1tls33}{I:=[\zero,\e_1]\subseteq K_A.}
In particular, $\zero,\e_1\in K_A$.

\begin{lemma}\label{l1tls33}
The following statements hold.
\begin{enumerate}
\item[(1)] $K_A=\{\zero\}\cup\bigcup_{a\in A}\phi_a(K_A)$. \item[(2)] The set $K_A$ is connected.
\item[(3)] If $\delta_n:=\sup_{\tau\in A^n}\operatorname{diam}\phi_\tau(X_d)$, then $\delta_n\to0$ as $n\to\infty$.
\end{enumerate}
\end{lemma}

\begin{proof}
The first statement follows by the same argument as \eqref{eq:*tls12a}, applied to the restricted alphabet $A$: the only limit point produced when the first symbol tends to infinity is $\zero$.

For connectedness, set $T_0=I$ and define recursively
\[
T_{n+1}:=\{\zero\}\cup\bigcup_{a\in A}\phi_a(T_n).
\]
Since
\[
\phi_{(m,0)}(I)
=\left[\frac{1}{m+1}\e_1,\frac1m\e_1\right],
\]
these copies cover $I\setminus\{\zero\}$, and hence $T_0\subseteq T_1$.
Monotonicity gives $T_n\subseteq T_{n+1}$
for every $n$. We prove by induction that each $T_n$ is compact and connected. The set $T_0=I$ is compact.
Suppose that $T_n$ is compact, and let $(x_j)$ be a sequence
in $T_{n+1}$. If infinitely many $x_j$ equal $\zero$, there is
a subsequence converging to $\zero\in T_{n+1}$. Otherwise,
discarding finitely many terms, write $x_j=\phi_{a_j}(y_j)$, $a_j\in A$, $y_j\in T_n$. If some letter $a$ occurs infinitely often, the corresponding
subsequence lies in the compact set $\phi_a(T_n)\subseteq T_{n+1}$
and therefore has a convergent subsequence with limit in $T_{n+1}$.
Otherwise,
$|a_j|\to\infty$. As $T_n\subseteq X_d$ and $|y_j|\leq1$,
\[
|x_j|=\frac1{|a_j+y_j|}
\leq\frac1{|a_j|-1}\longrightarrow0.
\]
Thus every sequence in $T_{n+1}$ has a subsequence converging
to a point of $T_{n+1}$, proving compactness.

Suppose that $T_n$ is connected and contains $\zero$ and $\e_1$. For a fixed $p\in P$, consecutive sets $\phi_{(m,p)}(T_n)$ meet because
\[
\phi_{(m,p)}(\e_1)=S(m+1,p)=\phi_{(m+1,p)}(\zero).
\]
For each fixed $p\in P$, the sets $\phi_{(m,p)}(T_n)$ are
connected, and consecutive sets intersect. Hence their union
is connected. Moreover, $\phi_{(m,p)}(\zero)\longrightarrow\zero \quad(m\to\infty)$, so $\zero$ belongs to the closure of this union. Adjoining
this limit point preserves connectedness; therefore $\{\zero\}\cup\bigcup_{m=1}^{\infty}\phi_{(m,p)}(T_n)$ is connected. For each $p\in P$, put $L_{p,n}:=\{\zero\}\cup\bigcup_{m=1}^{\infty} \phi_{(m,p)}(T_n)$. Each $L_{p,n}$ is connected by the preceding argument. Since
$A=\N\times P$, the definition of $T_{n+1}$ gives $T_{n+1}=\bigcup_{p\in P}L_{p,n}$. Every set in this union contains $\zero$. In addition, since $\zero\in T_n$ and $(1,0)\in A$, we have $\e_1=\phi_{(1,0)}(\zero)\in\phi_{(1,0)}(T_n)\subseteq T_{n+1}$. Thus both $\zero$ and $\e_1$ belong to $T_{n+1}$. It follows inductively that every $T_n$ is connected. 

We claim that
\[
K_A=\overline{\bigcup_{n=0}^\infty T_n}.
\]
To see this, first note that  $T_0=I\subseteq K_A$,
and the invariance identity $K_A=\{\zero\}\cup\bigcup_{a\in A}\phi_a(K_A)$ implies inductively that $T_n\subseteq K_A$ for every $n$.
Since $K_A$ is closed,
\[
\overline{\bigcup_{n=0}^{\infty}T_n}\subseteq K_A.
\]
Conversely, let $x\in J_A$, and choose $\omega\in A^\N$
such that $x=\pi_d(\omega)$. Since $\zero\in T_0$, the
recursive definition of $T_n$ gives $\phi_{\omega|_n}(\zero)\in T_n \quad(n\geq1)$. By the definition of the coding map, $\phi_{\omega|_n}(\zero)\longrightarrow\pi_d(\omega)=x$. Thus $J_A\subseteq\overline{\bigcup_{n=0}^{\infty}T_n}$.
Taking closures and using $K_A=\overline{J_A}$ yields
the reverse inclusion.  Hence $K_A$ is connected.

It remains to prove uniform shrinking. Suppose that (3) fails. Then there are $\varepsilon>0$ and words $\tau^{(n)}=a_1^{(n)}\cdots a_n^{(n)}\in A^n$ such that $\operatorname{diam}\phi_{\tau^{(n)}}(X_d)\geq\varepsilon$. Every $\phi_\eta$ is nonexpanding on $X_d$, while $\operatorname{diam}\phi_a(X_d)\longrightarrow0 $ as $|a|\longrightarrow\infty$. Therefore the symbols $a_1^{(n)}$ range over a finite set. Pass to a subsequence on which they are constant. Removing this common first symbol and using nonexpansion shows that the remaining compositions still have diameter at least $\varepsilon$. Repeating this argument and taking a diagonal subsequence produces $\omega\in A^\N$ such that
\[
\operatorname{diam}\phi_{\omega|_k}(X_d)\geq\varepsilon
\qquad\text{for every }k.
\]
This contradicts the shrinking property along the infinite word $\omega$.
\end{proof}

For $\tau\in A^*$, put
\[
C_\tau:=\phi_\tau(K_A),\qquad
r_\tau:=\phi_\tau(\zero),\qquad
s_\tau:=\phi_\tau(\e_1).
\]
We also write $C_a=C_{(a)}$ for $a\in A$.

Let $(m,p),(n,q)\in A$ be distinct. If $p\ne q$, then
$|p-q|\geq3$, and hence $|(m,p)-(n,q)|\geq3$. The balls $(m,p)+X_d$ and $(n,q)+X_d$, each of radius $1/2$,
are therefore disjoint. Applying the injective inversion $S$
shows that $\phi_{(m,p)}(X_d)$ and $\phi_{(n,q)}(X_d)$ are
disjoint, so their subsets $C_{(m,p)}$ and $C_{(n,q)}$
are disjoint as well.

If $p=q$, distinctness implies $m\ne n$. When $|m-n|\geq2$,
the same argument gives disjointness. When $n=m+1$, the two
translated balls are tangent at $(m,p)+\e_1=(m+1,p)+\zero$. Consequently, their images under $S$ intersect only at $\phi_{(m,p)}(\e_1)=\phi_{(m+1,p)}(\zero)$. Since $\zero,\e_1\in K_A$, this point belongs to both
$C_{(m,p)}$ and $C_{(m+1,p)}$. Thus
\ee{2tls33}{
C_{(m,p)}\cap C_{(n,q)}\ne\emptyset
\quad\Longleftrightarrow\quad
p=q\text{ and }|m-n|=1.}
More precisely,
\ee{3tls33}{
C_{(m,p)}\cap C_{(m+1,p)}
=\{\phi_{(m,p)}(\e_1)\}
=\{\phi_{(m+1,p)}(\zero)\}.}

\begin{lemma}\label{l2tls33}
For every $\tau\in A^*$,
\ee{4tls33}{
\partial_{K_A}C_\tau
\subseteq\{r_\tau,s_\tau\}.}
\end{lemma}

\begin{proof}
Since $C_\tau$ is compact and hence closed in $K_A$,
\[
\partial_{K_A}C_\tau
=C_\tau\cap\overline{K_A\setminus C_\tau}
\subseteq C_\tau.
\]
For the empty word, $C_\emptyset=K_A$, whose boundary relative
to $K_A$ is empty. We next consider a one-letter word
$\tau=a=(m,p)$. By \eqref{eq:2tls33}--\eqref{eq:3tls33},
$C_a$ meets other first-level copies only at $r_a$ and $s_a$.
Let $x\in C_a\cap\overline{K_A\setminus C_a}$. Choose $x_j\in K_A\setminus C_a$ with $x_j\to x$.
Since $C_a\subseteq\phi_a(X_d)$ and $\zero\notin\phi_a(X_d)$,
we have $x\ne\zero$, and hence eventually $x_j\ne\zero$.
By the decomposition $K_A=\{\zero\}\cup\bigcup_{b\in A}C_b$, we may therefore choose $b_j\in A\setminus\{a\}$ such that
$x_j\in C_{b_j}$. The sequence $(b_j)$ is bounded. Otherwise,
a subsequence would satisfy $|b_j|\to\infty$. Writing
$x_j=\phi_{b_j}(y_j)$ with $y_j\in K_A\subseteq X_d$,
we would obtain
\[
|x_j|=\frac1{|b_j+y_j|}
\leq\frac1{|b_j|-1}\longrightarrow0,
\]
contradicting $x_j\to x\ne\zero$.
Since every bounded subset of $A$ is finite, we can pass
to a subsequence on which $b_j=b\ne a$ is constant.
The set $C_b$ is compact and hence closed, so $x\in C_b$.
Thus $x\in C_a\cap C_b$, and
\eqref{eq:2tls33}--\eqref{eq:3tls33} imply
$x\in\{r_a,s_a\}$. Consequently,
\begin{equation}
\label{eq:flbdry}
C_a\cap\overline{K_A\setminus C_a}
\subseteq\{r_a,s_a\}.
\end{equation}

Suppose now that the assertion holds for $C_\tau$, and let $a\in A$.
The map $\phi_\tau:K_A\to C_\tau$ is a homeomorphism, and
$C_{\tau a}=\phi_\tau(C_a)$. By injectivity, $C_\tau\setminus C_{\tau a} =\phi_\tau(K_A\setminus C_a)$. Since homeomorphisms preserve relative closures and both $K_A$
and $C_\tau$ are closed in the ambient space,
\[
\overline{C_\tau\setminus C_{\tau a}}
=\phi_\tau\!\left(\overline{K_A\setminus C_a}\right).
\]
Using injectivity and \eqref{eq:flbdry}, we obtain
\begin{equation}\label{eq:rtau}
\begin{aligned}
C_{\tau a}\cap\overline{C_\tau\setminus C_{\tau a}}
&=\phi_\tau\!\left(
C_a\cap\overline{K_A\setminus C_a}
\right)\\
&\subseteq\phi_\tau(\{r_a,s_a\})\\
&=\{r_{\tau a},s_{\tau a}\},
\end{aligned}
\end{equation}
where the last equality follows from $\phi_\tau(r_a)=\phi_\tau(\phi_a(\zero))=r_{\tau a}$, $\phi_\tau(s_a)=\phi_\tau(\phi_a(\e_1))=s_{\tau a}$. Since $C_{\tau a}\subseteq C_\tau$, the induction hypothesis gives
\[
C_{\tau a}\cap\overline{K_A\setminus C_\tau}
\subseteq C_\tau\cap\overline{K_A\setminus C_\tau}
=\partial_{K_A}C_\tau
\subseteq\{r_\tau,s_\tau\}.
\]
Note that the decomposition
\[
K_A\setminus C_{\tau a}
=(C_\tau\setminus C_{\tau a})\cup(K_A\setminus C_\tau)
\]
implies
\[
\begin{aligned}
\partial_{K_A}C_{\tau a}
&=C_{\tau a}\cap\overline{K_A\setminus C_{\tau a}}\\
&=\left(C_{\tau a}\cap
\overline{C_\tau\setminus C_{\tau a}}\right)
\cup\left(C_{\tau a}\cap
\overline{K_A\setminus C_\tau}\right)\\
&\subseteq
\{r_{\tau a},s_{\tau a}\}\cup\{r_\tau,s_\tau\}.
\end{aligned}
\]
The first term is contained in $\{r_{\tau a},s_{\tau a}\}$
by \eqref{eq:rtau}, while the second is contained
in $\{r_\tau,s_\tau\}$ by the induction hypothesis.
 
The point $r_\tau$ belongs to
no child of $C_\tau$, because $\zero\notin\phi_a(K_A)$.
Moreover, $s_\tau$ belongs only to $C_{\tau\e_1}$.
By injectivity of $\phi_\tau$, $s_\tau\in C_{\tau a} \quad\Longleftrightarrow\quad \e_1\in\phi_a(K_A)$. Suppose that $\phi_a(y)=S(a+y)=\e_1$ for some $y\in K_A$.
Applying $S$  gives $a+y=\e_1$. Write $a=(m,p)$. Since $m\geq1$ and $y_1\geq0$,
the first-coordinate equation $m+y_1=1$ forces
$m=1$ and $y_1=0$. The ball
$X_d=\overline B(\e_1/2,1/2)$ meets the hyperplane
$\{y_1=0\}$ only at $\zero$. Hence $y=\zero$, and
consequently $p=0$, so $a=\e_1$. Thus, if $s_\tau\in C_{\tau a}$, then $a=\e_1$, and $s_\tau=\phi_\tau(\e_1) =\phi_\tau(\phi_{\e_1}(\zero)) =r_{\tau a}$. Thus $\partial_{K_A}C_{\tau a}\subseteq\{r_{\tau a},s_{\tau a}\}$.
Induction completes the proof.
\end{proof}

For $p\in P$, let
\begin{equation}
\label{eq:lp}
L_p:=\{\zero\}\cup\bigcup_{m=1}^\infty C_{(m,p)}.
\end{equation}
Each $L_p$ is connected, and
\ee{5tls33}{L_p\cap L_q=\{\zero\}\qquad(p\ne q).}
Observe also that the sets $C_{(m,p)}$ form a one-sided chain inside $L_p$, with consecutive members meeting at the singleton in \eqref{eq:3tls33}.

\begin{lemma}\label{l3tls33}
The continuum $K_A$ contains no simple closed curve.
\end{lemma}

\begin{proof}
For fixed $p$, each $C_{(m,p)}$ is compact, and
\[
\sup_{x\in C_{(m,p)}}|x|\leq\frac1m\longrightarrow0.
\] To see that $L_p$ is compact, let $(x_j)$ be a sequence in $L_p$.
If infinitely many terms lie in
$\{\zero\}\cup\bigcup_{m=1}^{M}C_{(m,p)}$ for some $M$,
compactness of this finite union gives a convergent subsequence
with limit in $L_p$. Otherwise, $x_j=\zero$ only for finitely many $j$ and after excluding them we can write
$x_j\in C_{(m_j,p)}$ with $m_j\to\infty$. Then $|x_j|\leq1/m_j\to0$, so
$x_j\to\zero\in L_p$. Thus $L_p$ is compact. Moreover,
\[
\sup_{x\in L_p}|x|\longrightarrow0
\qquad\text{as }|p|\to\infty,
\]
because, for $z\in K_A$ and $|p|>1$,
\[
|\phi_{(m,p)}(z)|
\leq\frac1{|(m,p)|-1}\leq\frac1{|p|-1}.
\]
Put $X:=K_A\setminus\{\zero\}$. Since $L_p$ is compact and $L_p\setminus\{\zero\}=L_p\cap X$, $L_p \setminus \{\zero\}$ is closed relative to $X$.

We will now show that $L_p \setminus\{\zero\}$ is also open relative to $X$. Fix $x\in L_p\setminus\{\zero\}$. Every nonzero $y\in L_q$ has the form
$y=\phi_{(m,q)}(z)$ with $m\geq1$ and $z\in K_A\subseteq X_d$.
Since $|z|\leq1$, for $|q|>1$ we have
\[
|y|=\frac1{|(m,q)+z|}
\leq\frac1{|q|-1}.
\]
Thus
\[
\sup_{y\in L_q}|y|\leq\frac1{|q|-1}\longrightarrow0
\qquad\text{as }|q|\to\infty.
\]
So we can choose $R>|p|$ such that $L_q\subseteq B(\zero,|x|/2) \quad(|q|>R)$. Then $B(x,|x|/4)$ avoids all such $L_q$.
There are only finitely many $q\in P\setminus\{p\}$
with $|q|\leq R$. Each corresponding $L_q$ is closed
and does not contain $x$, because
$L_p\cap L_q=\{\zero\}$. Thus we can choose
$0<r<|x|/4$ such that $B(x,r)$ avoids these
finitely many sets as well. Since $K_A=\bigcup_{q\in P}L_q$, it follows that $B(x,r)\cap X\subseteq L_p\setminus\{\zero\}$. Therefore $L_p\setminus\{\zero\}$ is also open relative to $X$.

Now suppose that $\Gamma\subseteq K_A$ is a simple closed curve.
The nonempty set $\Gamma\setminus\{\zero\}$ is connected, whether or not
$\zero\in\Gamma$. Put $Y:=\Gamma\setminus\{\zero\}$ and choose $x\in Y$. Since $K_A=\bigcup_{p\in P}L_p$, there
exists $p\in P$ such that $x\in L_p\setminus\{\zero\}$.
The set $L_p\setminus\{\zero\}$ is both open and closed
relative to $K_A\setminus\{\zero\}$. Consequently, $U:=Y\cap(L_p\setminus\{\zero\})$ is both open and closed relative to $Y$, and is nonempty
because it contains $x$. If $Y\setminus U$ were nonempty,
then $U$ and $Y\setminus U$ would separate $Y$, contradicting
its connectedness. Hence $\Gamma\setminus\{\zero\}\subseteq L_p\setminus\{\zero\}$. Since $\zero\in L_p$, it follows that $\Gamma\subseteq L_p$.

For this fixed $p$, abbreviate $C_m=C_{(m,p)}$ and put
\[
A_m:=\bigcup_{j=1}^{m}C_j,\qquad
B_m:=\{\zero\}\cup\bigcup_{j=m+1}^{\infty}C_j.
\]
These are compact, cover $L_p$, and, by
\eqref{eq:2tls33}--\eqref{eq:3tls33}, satisfy $A_m\cap B_m=\{q_m\}$ where $q_m:=\phi_{(m,p)}(\e_1)$. Since $A_m$ and $B_m$ are compact and satisfy $A_m\cup B_m=L_p, \quad A_m\cap B_m=\{q_m\}$, the sets $A_m\setminus\{q_m\}$ and $B_m\setminus\{q_m\}$
are disjoint and closed relative to $L_p\setminus\{q_m\}$,
and their union is $L_p\setminus\{q_m\}$. Each is therefore
also relatively open, being the complement of the other.
Both are nonempty: $A_m$ contains the nondegenerate set
$C_1$, while $\zero\in B_m$ and $\zero\ne q_m$.
Thus they form a separation of $L_p\setminus\{q_m\}$.
Consequently, every connected subset of
$L_p\setminus\{q_m\}$ lies entirely in one of these two sets.
Since $\Gamma\setminus\{q_m\}$ is connected, it follows that
$\Gamma\subseteq A_m$ or $\Gamma\subseteq B_m$.
Also $\operatorname{diam}B_m\to0$, so there is a least $m\geq1$
such that $\Gamma\subseteq A_m$. If $m>1$, minimality gives
$\Gamma\not\subseteq A_{m-1}$. The preceding separation
argument, applied at index $m-1$, shows that $\Gamma\subseteq A_{m-1} \quad\text{or}\quad \Gamma\subseteq B_{m-1}$. Indeed, the connected set $\Gamma\setminus\{q_{m-1}\}$
lies on one side of the separation, and $q_{m-1}$ belongs
to both $A_{m-1}$ and $B_{m-1}$. The first alternative
is excluded by minimality, so $\Gamma\subseteq B_{m-1}$.
Consequently, $\Gamma\subseteq A_m\cap B_{m-1}$. Since $A_m=A_{m-1}\cup C_m$ and $C_m\subseteq B_{m-1}$,
\[
\begin{aligned}
A_m\cap B_{m-1}
&=(A_{m-1}\cap B_{m-1})\cup C_m\\
&=\{q_{m-1}\}\cup C_m\\
&=C_m.
\end{aligned}
\]
Here $q_{m-1}=\phi_{(m-1,p)}(\e_1)=\phi_{(m,p)}(\zero)\in C_m$,
since $\zero\in K_A$.
Thus $\Gamma\subseteq C_m=C_{(m,p)}$. If $m=1$, the same
conclusion follows directly from $A_1=C_1$. Setting
$a_1=(m,p)$, we obtain $\Gamma\subseteq C_{a_1}$.

Set $\Gamma_0:=\Gamma$. We have shown that every simple
closed curve contained in $K_A$ lies in a first-level
cylinder. Recursively, choose $a_n\in A$ such that
$\Gamma_{n-1}\subseteq C_{a_n}$, and put $\Gamma_n:=\phi_{a_n}^{-1}(\Gamma_{n-1})$. Since $\phi_{a_n}:K_A\to C_{a_n}$ is a homeomorphism,
$\Gamma_n$ is again a simple closed curve contained in $K_A$,
so the construction continues for every $n\geq1$.

Let $\omega=a_1a_2\cdots\in A^\N$. Successive substitution gives
\[
\Gamma
=\phi_{a_1}\circ\cdots\circ\phi_{a_n}(\Gamma_n)
\subseteq\phi_{\omega|_n}(K_A)
=C_{\omega|_n}
\qquad(n\geq1).
\]
Since $K_A\subseteq X_d$, Lemma~\ref{l1tls33}(3) yields
\[
0\leq\operatorname{diam}\Gamma
\leq\operatorname{diam}\phi_{\omega|_n}(X_d)
\leq\sup_{\tau\in A^n}\operatorname{diam}\phi_\tau(X_d)
\longrightarrow0.
\]
Thus $\operatorname{diam}\Gamma=0$, contradicting the fact
that a simple closed curve contains distinct points.
\end{proof}

Recall that a \textit{dendrite} is a compact, connected, locally connected metric space containing no simple closed curve (that is, no subset homeomorphic to a circle).

\begin{lemma}\label{l4tls33}
The continuum $K_A$ is locally connected and hence, by
Lemma~\ref{l3tls33}, is a dendrite.
\end{lemma}

\begin{proof}
Fix $\varepsilon>0$. Choose a finite set $D\subset A$ of the form $\{(m,p)\in A:m\leq k,\ |p|\leq k\}$ such that $\phi_a(K_A)\subseteq B(\zero,\varepsilon/2) \quad(a\in A\setminus D)$. 
Set
\[
T_\varepsilon:=\{\zero\}\cup
\bigcup_{a\in A\setminus D}\phi_a(K_A).
\]
For $p\in P$, put
\[
s(p)=
\begin{cases}
k+1,&|p|\leq k,\\
1,&|p|>k.
\end{cases}
\]
Since $
A\setminus D=\{(m,p):p\in P,\ m\geq s(p)\}
$ we have
\[
T_\varepsilon
=\bigcup_{p\in P}
\left(\{\zero\}\cup
\bigcup_{m=s(p)}^\infty C_{(m,p)}\right).
\]
For each fixed $p$, the cylinders in the inner union are connected and
consecutive cylinders intersect by \eqref{eq:3tls33}. Their union is therefore
connected. Moreover, their distance from $\zero$ tends to zero as
$m\to\infty$, so adjoining $\zero$ preserves connectedness. All the resulting
sets contain $\zero$; hence $T_\varepsilon$ is connected.

Consequently, $C_\varepsilon:=\overline{T_\varepsilon}$ is a subcontinuum of $K_A$ with diameter at most $\varepsilon$. By Lemma~\ref{l1tls33}(1), splitting $A$ into $D$ and
$A\setminus D$ gives
\[
\begin{aligned}
K_A
&=\{\zero\}\cup\bigcup_{a\in A}\phi_a(K_A)\\
&=\left(\{\zero\}\cup
\bigcup_{a\in A\setminus D}\phi_a(K_A)\right)
\cup\bigcup_{a\in D}\phi_a(K_A)\\
&=T_\varepsilon\cup\bigcup_{a\in D}\phi_a(K_A).
\end{aligned}
\]
Since $T_\varepsilon\subseteq K_A$ and $K_A$ is closed, $T_\varepsilon\subseteq C_\varepsilon =\overline{T_\varepsilon}\subseteq K_A$. Therefore
\[
K_A
=T_\varepsilon\cup\bigcup_{a\in D}\phi_a(K_A)
\subseteq C_\varepsilon\cup\bigcup_{a\in D}\phi_a(K_A)
\subseteq K_A,
\]
which proves
\begin{equation}\label{eq:*tls33}
K_A=C_\varepsilon\cup\bigcup_{a\in D}\phi_a(K_A).
\end{equation}
Iterating this decomposition, exactly as in the proof of
Theorem~\ref{t1tls18}, shows that for every $n\geq0$ one can write
\[
K_A=A_n\cup\bigcup_{\tau\in F_n}\phi_\tau(K_A),
\]
where $F_n\subset A^n$ is finite and $A_n$ is a finite union of
subcontinua of diameter at most $\varepsilon$. By
Lemma~\ref{l1tls33}(3), the diameters of all remaining cylinders
$\phi_\tau(K_A)$ tend uniformly to zero as $n\to\infty$.

Given $\delta>0$, perform the construction with
$\varepsilon=\delta/2$ and then choose $n$ so large that every remaining
cylinder has diameter less than $\delta$. Thus $K_A$ is a finite union of
subcontinua of diameter less than $\delta$. The Sierpi\'nski
characterization quoted in the proof of Theorem~\ref{t1tls18} implies
that $K_A$ is locally connected. Since $K_A$ is a locally connected
continuum containing no simple closed curve, Lemma~\ref{l3tls33}
implies that it is a dendrite.
\end{proof}

\begin{definition}
A dendrite is called \emph{universal} if every dendrite is
homeomorphic to one of its subcontinua.
\end{definition}

\begin{definition}
Let $D$ be a dendrite. A point $x\in D$ is called a
\emph{branch point} if $D\setminus\{x\}$ has at least three
connected components.
\end{definition}

The following theorem characterizes a particular universal
dendrite by its branch points.

\begin{theorem}[Wa\.{z}ewski characterization,
{\cite[Theorem~6.1]{HLP}}]\label{t:wazewski-characterization}
There exists, up to homeomorphism, a unique nondegenerate
dendrite $D_\omega$ satisfying the following properties:
\begin{enumerate}
\item Every branch point has countably infinite order;
that is, removing it leaves countably infinitely many
connected components.
\item The branch points are dense in $D_\omega$.
\end{enumerate}
A nondegenerate dendrite is homeomorphic to $D_\omega$
if and only if it satisfies these two properties.
\end{theorem}

\begin{definition}
The dendrite $D_\omega$ is called the
\emph{Wa\.{z}ewski universal dendrite}.
\end{definition}

It is universal in the sense defined above; see
\cite[Theorem~6.2]{HLP}.

\begin{theorem}\label{t1tls33}
For every $d\geq2$, the continuum $\CJ$ contains a homeomorphic copy of
the Wa\.{z}ewski universal dendrite. Consequently, $\CJ$ contains a
homeomorphic copy of every dendrite.
\end{theorem}

\begin{proof}
We will show that $K_A$ is homeomorphic to $D_\omega$.
For $x\in K_A$, let $\operatorname{ord}_x(K_A)$ denote the number
of connected components of $K_A\setminus\{x\}$. We use $\aleph_0$
for countably infinite cardinality. A point $x$ is a branch point
precisely when $\operatorname{ord}_x(K_A)\geq3$.

Note that
\ee{6tls33}{K_A=J_A\cup D_A}
where $D_A:=\{\phi_\tau(\zero):\tau\in A^*\}$.
Indeed, the proof of \eqref{eq:2tls12a} applies verbatim to the restricted alphabet $A$.

Fix $x=\pi_d(\omega)\in J_A$, with $\omega\in A^\N$. For each
$n\geq1$, the set $C_{\omega|_n}=\phi_{\omega|_n}(K_A)$ is connected, being the continuous image of the connected
set $K_A$. Moreover, it contains $x$, since
\[
x=\phi_{\omega|_n}\bigl(
\pi_d(\omega_{n+1}\omega_{n+2}\cdots)\bigr)
\]
and $\pi_d(\omega_{n+1}\omega_{n+2}\cdots)\in J_A\subseteq K_A$.

By Lemma~\ref{l2tls33}, $\partial_{K_A}C_{\omega|_n} \subseteq\{r_{\omega|_n},s_{\omega|_n}\}$, so this relative boundary contains at most two points.
Both possible boundary points belong to $D_A$. Indeed,
for every $\tau\in A^*$,
\[
r_\tau=\phi_\tau(\zero)\in D_A,
\qquad
s_\tau=\phi_\tau(\e_1)
=\phi_{\tau\e_1}(\zero)\in D_A,
\]
because $\e_1\in A$ and $\phi_{\e_1}(\zero)=\e_1$.
Since $x\in J_A$ and $J_A\cap D_A=\emptyset$ by
Proposition~\ref{p2tls13}, while $\partial_{K_A}C_{\omega|_n}\subseteq D_A$, we have $x\notin\partial_{K_A}C_{\omega|_n}$.
The set $C_{\omega|_n}$ is compact and hence closed in $K_A$,
so it is the disjoint union of its relative interior and
its relative boundary:
\[
C_{\omega|_n}
=\Int_{K_A}C_{\omega|_n}
\;\dot\cup\;
\partial_{K_A}C_{\omega|_n}.
\]
Since $x\in C_{\omega|_n}$ but does not belong to its boundary,
it lies in its relative interior. Thus there exists $r_n>0$
such that $B(x,r_n)\cap K_A\subseteq C_{\omega|_n}$. Consequently, each $C_{\omega|_n}$ is a neighborhood of $x$
relative to $K_A$, although the cylinder itself need not
be relatively open. If $K_A\setminus\{x\}$ had three distinct components, choose
one point from each. Let $y_1,y_2,y_3$ be the chosen points. Since each $y_i\ne x$, $r:=\min_{1\leq i\leq3}|y_i-x|>0$. By Lemma~\ref{l1tls33}(3), for all sufficiently large $n$,
$\operatorname{diam}C_{\omega|_n}<r$. Since $x\in C_{\omega|_n}$,
membership of any $y_i$ in $C_{\omega|_n}$ would imply $r\leq|y_i-x|\leq\operatorname{diam}C_{\omega|_n}<r$, a contradiction. Thus all three points lie outside $C_{\omega|_n}$.
For each $i$, let $\alpha_i:[0,1]\to K_A$ parametrize the unique
arc from $x$ to $y_i$, with $\alpha_i(0)=x$ and
$\alpha_i(1)=y_i$. Since $C_{\omega|_n}$ is a closed neighborhood
of $x$ and $y_i\notin C_{\omega|_n}$, the arc meets
$\partial_{K_A}C_{\omega|_n}$ at a point $z_i\ne x$.
Moreover, $\alpha_i((0,1])$ is connected and lies in
$K_A\setminus\{x\}$, so $z_i$ belongs to the component containing
$y_i$. These three components are distinct; hence $z_1,z_2,z_3$
are distinct boundary points, contradicting Lemma~\ref{l2tls33}.
We conclude that
\begin{equation}
\label{eq:ordJA}
\operatorname{ord}_x(K_A)\leq2 \mbox{ for all }x\in J_A.
\end{equation}

Now let $x=\phi_\tau(\zero)\in D_A$. Since each $L_p$ is a
continuum contained in $K_A$, its image $\phi_\tau(L_p)$
is a continuum contained in $C_\tau$, recall \eqref{eq:lp} for the definition of the sets $L_p$. For distinct $p,q\in P$,
injectivity of $\phi_\tau$ gives
\[
\phi_\tau(L_p)\cap\phi_\tau(L_q)
=\phi_\tau(L_p\cap L_q)
=\{\phi_\tau(\zero)\}
=\{x\}.
\]
There are countably infinitely many such continua because
$P=\{3ku:k\in\Z\}$ is countably infinite. Moreover, since $\zero \notin C_{(m,p)}$ for all $m \in \N$,
\[
L_p\setminus\{\zero\}
=\bigcup_{m=1}^{\infty}C_{(m,p)}.
\]
Each set $C_{(m,p)}$ is connected, and consecutive
cylinders intersect at $\phi_{(m,p)}(\e_1)=\phi_{(m+1,p)}(\zero)$. Thus $L_p\setminus\{\zero\}$ is connected. By injectivity, $\phi_\tau(L_p)\setminus\{x\} =\phi_\tau\bigl(L_p\setminus\{\zero\}\bigr)$, which is connected as the continuous image of a connected set.  Note that two sets of the form $\phi_\tau(L_p)\setminus\{x\} $ and $\phi_\tau(L_q)\setminus\{x\}, \quad p,q\in P$, $p\ne q$.cannot
lie in the same component of $K_A\setminus\{x\}$.  Fix distinct $p,q\in P$, and put $M_p:=\phi_\tau(L_p)$, $M_q:=\phi_\tau(L_q)$. These are subcontinua of the dendrite $K_A$, hence are
themselves dendrites, and $M_p\cap M_q=\{x\}$.
Suppose that $M_p\setminus\{x\}$ and $M_q\setminus\{x\}$
lie in the same connected component $V$ of $K_A\setminus\{x\}$.
Choose $y\in M_p\setminus\{x\}, \quad z\in M_q\setminus\{x\}$. The unique arcs from $y$ to $x$ in $M_p$ and from $x$ to $z$
in $M_q$ intersect only at $x$. Their union is therefore
an arc from $y$ to $z$ containing $x$.
On the other hand, components of an open subset of a dendrite
are arcwise connected, so $V$ contains an arc from $y$ to $z$
avoiding $x$. This contradicts uniqueness of arcs in $K_A$.
Thus the punctured sets $M_p\setminus\{x\}$, $p\in P$,
lie in pairwise distinct components of $K_A\setminus\{x\}$.
Since $P$ is countably infinite,
$\operatorname{ord}_x(K_A)\geq\aleph_0$.
On the other hand, local connectedness of $K_A$ implies that the
components of the open set $K_A\setminus\{x\}$ are open in $K_A$.
They form a pairwise disjoint family of nonempty open sets, which
is countable because $K_A$ is second countable. Hence
\begin{equation}
\label{eq:ordda}
\operatorname{ord}_x(K_A)=\aleph_0
\qquad\text{for all }x\in D_A.
\end{equation}
It follows by \eqref{eq:ordJA} and \eqref{eq:ordda} that the branch points of $K_A$ are precisely the points of $D_A$.

Finally, $D_A$ is dense in $K_A$. Indeed, for every
$\omega\in A^\N$, $\phi_{\omega|_n}(\zero)\in D_A$, $\phi_{\omega|_n}(\zero)\longrightarrow\pi_d(\omega)$. Thus $J_A\subseteq\overline{D_A}$. Since $D_A\subseteq K_A$
and $K_A=\overline{J_A}$, we obtain $K_A=\overline{D_A}$.

In fact, every nondegenerate subcontinuum of $K_A$ meets $D_A$.
To see this, the restriction $\pi_d:A^\N\to J_A$ is a
homeomorphism: it is continuous, surjective by definition, and
injective by Proposition~\ref{p2tls13}(7), while
Lemma~\ref{l1tls25} gives continuity of its inverse.
The symbolic space $A^\N$ has a basis of clopen cylinders, so
$J_A$ is zero-dimensional and hence totally disconnected.
If a nondegenerate subcontinuum of $K_A$ were disjoint from $D_A$,
then \eqref{eq:6tls33} would place it inside $J_A$, a contradiction.
In particular, every nondegenerate arc in $K_A$ contains a branch point.

The branch points of $K_A$ are therefore dense, and every branch
point has countably infinite order. The Wa\.{z}ewski characterization,
Theorem~\ref{t:wazewski-characterization}, now yields that $K_A$
is homeomorphic to $D_\omega$. Since $K_A\subseteq\CJ$, the first
assertion follows. The second follows from the universality of the
Wa\.{z}ewski dendrite \cite[Theorem~6.2]{HLP}.
\end{proof}

We finish by recording that the copies constructed above do not depend,
even metrically, on the ambient dimension.  To make the dimension explicit,
for every $q\geq2$ let
\[
u_q=(1,0,\ldots,0)\in\Z^{q-1},\qquad
P_q=\{3ku_q:k\in\Z\},\qquad
A_q=\N\times P_q,
\]
where $u_2=1$.  Write $J_{A_q}^{(q)}:=\pi_q(A_q^\N), \quad K_{A_q}^{(q)}:=\overline{J_{A_q}^{(q)}}^{\,\R^q}$.

\begin{theorem}[Strong conjugacy across dimensions]\label{t2tls33}
For $q\geq2$, let $H_q:=\{(x_1,x_2,0,\ldots,0):x_1,x_2\in\R\}\subset\R^q$ and let
\[
\iota_q:\R^2\longrightarrow H_q,
\qquad
\iota_q(x_1,x_2)=(x_1,x_2,0,\ldots,0).
\]
There is a bijection
\[
\Theta_q:A_2\longrightarrow A_q,
\qquad
\Theta_q(m,3k)=(m,3k,0,\ldots,0),
\]
such that
\begin{equation}\label{eq:7tls33}
\iota_q\circ\phi_a^{(2)}
=\phi_{\Theta_q(a)}^{(q)}\circ\iota_q
\qquad(a\in A_2),\quad\text{on }X_2.
\end{equation}
Thus the planar subsystem is strongly conjugate, generator by generator, to
the restriction of the $q$-dimensional subsystem to the invariant disk
$H_q\cap X_q$.  More precisely, if $\Theta_q$ is applied coordinatewise to finite
and infinite words, then
\begin{align}
\iota_q\circ\phi_\tau^{(2)}
&=\phi_{\Theta_q(\tau)}^{(q)}\circ\iota_q
&& (\tau\in A_2^*), \label{eq:8tls33}\\
\iota_q\circ\pi_2
&=\pi_q\circ\Theta_q
&& \text{on }A_2^\N. \label{eq:9tls33}
\end{align}
Consequently,
\begin{equation}\label{eq:10tls33}
\iota_q\bigl(J_{A_2}^{(2)}\bigr)=J_{A_q}^{(q)},
\qquad
\iota_q\bigl(K_{A_2}^{(2)}\bigr)=K_{A_q}^{(q)}.
\end{equation}
In particular, the continua $K_{A_q}^{(q)}$, $q\geq2$, are pairwise
isometric and hence pairwise homeomorphic.
\end{theorem}

\begin{proof}
The map $\iota_q$ is a linear isometry, and $\iota_q(X_2)=H_q\cap X_q$. Moreover, for every $x\in\R^2\setminus\{\zero\}$,
\[
S_q(\iota_q(x))
=\frac{\iota_q(x)}{|\iota_q(x)|^2}
=\iota_q\left(\frac{x}{|x|^2}\right)
=\iota_q(S_2(x)).
\]
The same identity holds at $\zero$ and at $\infty$ in the corresponding
one-point compactifications.  If $a=(m,3k)\in A_2$, then $\iota_q(x+a)=\iota_q(x)+\Theta_q(a)$. Using the definition $\phi_a^{(r)}(x)=S_r(x+a)$, we therefore obtain
\[
\begin{aligned}
\phi_{\Theta_q(a)}^{(q)}(\iota_q(x))
&=S_q\bigl(\iota_q(x)+\Theta_q(a)\bigr)\\
&=S_q\bigl(\iota_q(x+a)\bigr)\\
&=\iota_q\bigl(S_2(x+a)\bigr)
=\iota_q\bigl(\phi_a^{(2)}(x)\bigr).
\end{aligned}
\]
This proves \eqref{eq:7tls33} on $X_2$; in particular,
$H_q\cap X_q$ is invariant under all the generators with
symbols in $A_q$. On the full planes the identities hold wherever the
compositions are finite, and extend to their one-point compactifications.  Induction on the length of a word
gives \eqref{eq:8tls33}.

Let $\omega\in A_2^\N$.  Applying \eqref{eq:8tls33} to its prefixes and
evaluating at $\zero$ gives
\[
\iota_q\bigl(\phi_{\omega|_n}^{(2)}(\zero)\bigr)
=\phi_{\Theta_q(\omega|_n)}^{(q)}(\zero).
\]
Both sides converge as $n\to\infty$.  Since $\iota_q$ is continuous, their
limits give $\iota_q\bigl(\pi_2(\omega)\bigr) =\pi_q\bigl(\Theta_q(\omega)\bigr)$, which is \eqref{eq:9tls33}.  The map $\Theta_q:A_2^\N\to A_q^\N$ is
bijective, so \eqref{eq:9tls33} yields the first equality in
\eqref{eq:10tls33}.

Finally, $H_q$ is closed in $\R^q$, and $\iota_q$ is a homeomorphism from
$\R^2$ onto $H_q$.  Hence
\[
\begin{aligned}
K_{A_q}^{(q)}
&=\overline{J_{A_q}^{(q)}}^{\,\R^q}
=\overline{\iota_q(J_{A_2}^{(2)})}^{\,\R^q}\\
&=\iota_q\left(
\overline{J_{A_2}^{(2)}}^{\,\R^2}
\right)
=\iota_q(K_{A_2}^{(2)}).
\end{aligned}
\]
This proves the second equality in \eqref{eq:10tls33}.  Because $\iota_q$
is an isometry, the final assertion follows.
\end{proof}

\section{H\texorpdfstring{\"{o}}{o}lder parametrization}\label{sec:holder}

In this section we show that $K=\CJ$ admits H\"older
parametrizations with exponents arbitrarily close to the
optimal upper bound $1/h_d$ where $h_d=\dimh K$.

By \eqref{eq:2tls12a}, \eqref{eq:*tls12a}, and
\eqref{eq:4tls17} we see that
\begin{equation}\label{eq:holder-basic}
[0,\e_1]\subseteq K,\qquad
K=\{0\}\cup\bigcup_{b\in E_d}\phi_b(K),\qquad
K\setminus J_d\subseteq\{\phi_\tau(0):\tau\in E_d^*\}.
\end{equation}
For $\tau\in E_d^*$, put $r_\tau:=\phi_\tau(\zero)$ and
recall that $L_\tau=\operatorname{Lip}(\phi_\tau|_{X_d})$,
with $L_\emptyset=1$.
By Lemma~\ref{l:uniform-shrinking}, there is a fixed
$q\in(0,1)$ (one may take $q=1/4$) such that
\begin{equation}\label{eq:holder-lipschitz-shrinking}
L_\tau\leq q^{\lfloor |\tau|/2\rfloor}.
\end{equation}

\begin{theorem}\label{t1tls34}
For every $d\geq2$ and every $0<\alpha<1/h_d$, there is a surjective
$\alpha$-H\"older map $[0,1]\to\CJ$.
Conversely, the existence of such a map implies $\alpha\leq1/h_d$.
Consequently,
\[
\sup\big\{\alpha>0:\text{there is a surjective $\alpha$-H\"older map
$[0,1]\to\CJ$}\big\}=\frac1{h_d}.
\]
\end{theorem}

\begin{remark}
The assertion identifies the supremum of the admissible exponents. The
argument below does not decide whether a surjective $1/h_d$-H\"older
parametrization exists.
\end{remark}

We first record a finite-grid consequence of the Hilbert construction.

\begin{lemma}\label{lem:holder-grid-ordering}
For every $d\geq2$, there is a constant $A_d$ with the following
property. Let $R=2^k$, $k\geq0$, and let
\[
Q=\prod_{j=1}^d\{a_j,\ldots,a_j+R-1\},
\qquad a_j\in\Z.
\]
The $N=R^d$ points of $Q$ admit an ordering $b_0,\ldots,b_{N-1}$
such that $|b_{i+1}-b_i|=1\quad(0\leq i<N-1)$ and
\begin{equation}\label{eq:holder-hilbert-order}
|b_i-b_j|\leq A_d|i-j|^{1/d}
\qquad(0\leq i,j<N).
\end{equation}
\end{lemma}
\begin{proof}
If $R=1$, the set $Q$ consists of one point and the assertions are
immediate. Suppose therefore that $R\geq2$. We explain the finite
ordering supplied by the Hilbert construction in
He and Owen~\cite[Section~2]{HO}.

Consider the geometric cube $U=\prod_{j=1}^d[a_j-1/2,a_j+R-1/2]$. Dividing each coordinate interval into two equal parts, and repeating
this operation $k$ times, $U$ is divided into $R^d$ unit cubes.
Their centers are precisely the points of $Q$.
At each subdivision level, the construction in \cite[Section~2]{HO}
orders all the subcubes at that level so that consecutive subcubes
share a $(d-1)$-dimensional face. These orderings are compatible
across levels: the $2^d$ children of each subcube occur consecutively
in the next ordering, and the resulting groups of children follow
the order of their parents. Repeating this compatibility property
shows that all unit cubes contained in any one larger dyadic
subcube occur consecutively in the final ordering.
Here we use only these finite orderings; no limiting
space-filling map is needed.

Write $U_0,\ldots,U_{N-1}$ for the resulting ordering of the unit
cubes, and let $b_i$ be the center of $U_i$. This lists every point
of $Q$ exactly once. Since $U_i$ and $U_{i+1}$ share a face, their
centers differ by one in a single coordinate and agree in all
other coordinates. Hence $|b_{i+1}-b_i|=1$.

We next estimate the distance between two points in this ordering.
For $m\in\{0,\ldots,k\}$, every dyadic subcube of $U$ with side
length $2^m$ contains exactly $2^{dm}$ unit cubes. By compatibility,
its unit cubes occupy one of the consecutive index blocks
\[
\{r2^{dm},\ldots,(r+1)2^{dm}-1\},
\qquad 0\leq r<2^{d(k-m)}.
\]
Moreover, the larger subcubes corresponding to consecutive blocks
share a face, because the ordering at that subdivision level also
has the face-sharing property.

Fix $i<j$, put $h=j-i$, and choose the smallest integer $m\geq0$
such that $h\leq2^{dm}$. Such an $m$ exists with $m\leq k$, since
$h<N=2^{dk}$. Set $M=2^{dm}$. The indices $i$ and $j$ belong to
the blocks numbered $\lfloor i/M\rfloor$ and $\lfloor j/M\rfloor$.
Since $j-i\leq M$, these block numbers differ by at most one.
Thus $b_i$ and $b_j$ lie either in the same subcube of side $2^m$
or in two such subcubes sharing a face. In the latter case, their
union is a rectangular region with one side of length $2^{m+1}$
and the remaining $d-1$ sides of length $2^m$. Its diameter is
\[
\sqrt{(2^{m+1})^2+(d-1)(2^m)^2}
=\sqrt{d+3}\,2^m,
\]
which also bounds the diameter in the former case.

If $m\geq1$, minimality gives $2^{d(m-1)}<h$, and hence
$2^m<2h^{1/d}$. If $m=0$, then $h=1$ and the same bound with
$\leq$ is immediate. Consequently,
\[
|b_i-b_j|
\leq\sqrt{d+3}\,2^m
\leq2\sqrt{d+3}\,|i-j|^{1/d}.
\]
The case $i=j$ is immediate, and symmetry covers $i>j$.
Thus \eqref{eq:holder-hilbert-order} holds with
$A_d=2\sqrt{d+3}$.
\end{proof}

We now construct a curve that meets every first-level cylinder.

\begin{lemma}\label{lem:holder-skeleton}
For every $u$ with $d/2<u<d$, there is a $1/u$-H\"older loop
$\gamma:[0,1]\to K$, based at $0$, whose image contains $r_b$ for every
$b\in E_d$.
\end{lemma}
\begin{proof}
We first construct curves of finite Euclidean length, contained in $K$,
joining certain specified points. For $b=(m,p)\in E_d$,
the arc
\[
A_b=\{0\}\cup\{S(t\e_1+(0,p)):t\geq m\}
\]
joins $0$ to $r_b$. For every integer $k\geq m$, writing $t=k+s$ with $s\in[0,1]$ gives
\[
S(t\e_1+(0,p))
=S(s\e_1+(k,p))
=\phi_{(k,p)}(s\e_1).
\]
Consequently,
\[
A_b=\{0\}\cup\bigcup_{k=m}^{\infty}
\phi_{(k,p)}([0,\e_1])\subseteq K,
\]
because $0\in K$ and $[0,\e_1]\subseteq K$. Its length satisfies
\begin{equation}\label{eq:holder-radial-arc}
\mathcal H^1(A_b)
=\int_m^\infty\frac{dt}{t^2+|p|^2}
\leq\frac3{|b|}.
\end{equation}
For $t\geq m$, we have
\[
|S(t\e_1+(0,p))|
=\frac{1}{\sqrt{t^2+|p|^2}}
\leq\frac{1}{\sqrt{m^2+|p|^2}}
=\frac{1}{|b|}.
\]
Thus
\begin{equation}\label{eq:holder-radial-location}
A_b\subseteq\overline B(0,|b|^{-1}).
\end{equation}

For every $b\in E_d$ and $1\leq j\leq d$, we construct a rectifiable
curve in $K$ joining $r_b=S(b)$ to $r_{b+\e_j}=S(b+\e_j)$.
For $j=1$, the arc $\phi_b([0,\e_1])$ has endpoints $\phi_b(0)=r_b, \quad \phi_b(\e_1)=r_{b+\e_1}$. It lies in $K$ because $[0,\e_1]\subseteq K$ and
$\phi_b(K)\subseteq K$, and is rectifiable because $\phi_b$ is Lipschitz
on $X_d$.

For $2\leq j\leq d$, the definition gives
\[
A_{\e_1\pm\e_j}
=\{0\}\cup\{S(t\e_1\pm\e_j):t\geq1\}.
\]
At $t=1$ we obtain $S(\e_1\pm\e_j)$, while
$S(t\e_1\pm\e_j)\to0$ as $t\to\infty$.
Thus these arcs join $0$ to $t_j^\pm:=S(\e_1\pm\e_j) =\frac{\e_1\pm\e_j}{2}$, where the last equality follows from
$|\e_1\pm\e_j|^2=2$.
Consequently,
$\phi_b(A_{\e_1+\e_j})$ joins $r_b$ to $\phi_b(t_j^+)$,
and $\phi_{b+\e_j}(A_{\e_1-\e_j})$ joins
$r_{b+\e_j}$ to $\phi_{b+\e_j}(t_j^-)$.
These terminal points coincide, since
\[
b+t_j^+
=b+\frac{\e_1+\e_j}{2}
=(b+\e_j)+\frac{\e_1-\e_j}{2}
=(b+\e_j)+t_j^-,
\]
and hence $\phi_b(t_j^+)=\phi_{b+\e_j}(t_j^-)$. Following the first image arc and then the second in reverse we obtain a rectifiable curve in $K$ which joins  $r_b$ to $r_{b+\e_j}$. 
Furthermore, \eqref{eq:libbound} implies
\begin{equation}\label{eq:holder-generator-bound}
L_b\leq 4|b|^{-2}.
\end{equation}
Here $|b+\e_1/2|\geq|b|$ and $|b|\geq1$.

Let $\gamma_{b,j}$ denote the curve constructed above joining $r_b$
to $r_c$, where $c=b+\e_j$, and suppose that
$|b|,|c|\geq R>0$.
For $j=1$, this curve is a parametrization of
$\phi_b([0,\e_1])$, so
\[
\operatorname{length}(\gamma_{b,1})
\leq L_b\operatorname{length}([0,\e_1])
=L_b\leq4R^{-2}.
\]
For $j\geq2$, equation~\eqref{eq:holder-radial-arc} gives
\[
\mathcal H^1(A_{\e_1\pm\e_j})
=\int_1^\infty\frac{dt}{t^2+1}
=\frac{\pi}{4}.
\]
Since the length of a Lipschitz image is at most the Lipschitz
constant times the original length, the concatenated curve satisfies
\[
\begin{aligned}
\operatorname{length}(\gamma_{b,j})
&\leq L_b\mathcal H^1(A_{\e_1+\e_j})
   +L_c\mathcal H^1(A_{\e_1-\e_j})\\
&=\frac{\pi}{4}(L_b+L_c)
\leq2\pi R^{-2}.
\end{aligned}
\]
Thus, in every case,
$\operatorname{length}(\gamma_{b,j})\leq2\pi R^{-2}$.

We also verify the location of these curves. Put $h=\e_1/2$.
For $a\in E_d$ and $x\in K\subseteq X_d$, we have
\[
|x+a|
\geq|a+h|-|x-h|
\geq|a|-\frac12
\geq\frac{|a|}{2},
\]
where we used $|a+h|\geq|a|$ and $|a|\geq1$.
Consequently,
\[
|\phi_a(x)|=\frac1{|x+a|}
\leq\frac2{|a|}.
\]
In particular, both $\phi_b(K)$ and $\phi_c(K)$ are contained in
$\overline B(0,2/R)$. For $j=1$, the curve lies in $\phi_b(K)$;
for $j\geq2$, its two constituent arcs lie in $\phi_b(K)$ and
$\phi_c(K)$, respectively. Hence
\begin{equation}\label{eq:holder-edge-location}
\gamma_{b,j}([0,1])\subseteq\overline B(0,2/R).
\end{equation}

Fix a dyadic integer $R=2^k$, with $k\geq0$, and put $I_0:=\{1,\ldots,R\}, \quad I_1:=\{R+1,\ldots,2R\}$, and $J_s:=\{sR,\ldots,(s+1)R-1\}, \quad s\in\{-2,-1,0,1\}$ and 
\[
Q_R:=\{1,\ldots,R\}
\times\{-R,\ldots,R-1\}^{d-1}\subseteq E_d.
\]

The sets $I_0,I_1$ partition $\{1,\ldots,2R\}$; the four sets
$J_s$ partition $\{-2R,\ldots,2R-1\}$. Consequently, the sets
\[
\begin{gathered}
F_{R,i,\boldsymbol s}
:=I_i\times J_{s_1}\times\cdots\times J_{s_{d-1}},\\
i\in\{0,1\},\quad
\boldsymbol s\in\{-2,-1,0,1\}^{d-1},
\end{gathered}
\]
form a partition of $Q_{2R}$. Each is a Cartesian product of $d$
sets of $R$ consecutive integers and therefore contains exactly
$R^d$ points.

Among these sets, those with $i=0$ and
$\boldsymbol s\in\{-1,0\}^{d-1}$ form a partition of $Q_R$.
Thus, defining
\[
\mathscr I_d:=
\bigl(\{0,1\}\times\{-2,-1,0,1\}^{d-1}\bigr)
\setminus
\bigl(\{0\}\times\{-1,0\}^{d-1}\bigr),
\]
we obtain the disjoint decomposition
\[
Q_{2R}\setminus Q_R
=\bigsqcup_{(i,\boldsymbol s)\in\mathscr I_d}
F_{R,i,\boldsymbol s}.
\]
The number of sets in this decomposition is $|\mathscr I_d|=2\cdot4^{d-1}-2^{d-1}$, which depends only on $d$.

Every point $b=(m,p)\in Q_{2R}\setminus Q_R$ satisfies
$1\leq m\leq2R$ and $|p_j|\leq2R$, so
$|b|\leq2\sqrt d\,R$.
Moreover, since $b\notin Q_R$, either $m>R$ or some transverse
coordinate satisfies $p_j<-R$ or $p_j\geq R$. Hence $|b|\geq R$.
Therefore
\[
R\leq|b|\leq2\sqrt d\,R
\qquad(b\in F_{R,i,\boldsymbol s},\
(i,\boldsymbol s)\in\mathscr I_d).
\]
Finally, the sets $Q_{2^k}$ are increasing and their union is $E_d$.
It follows that
\[
E_d
=Q_1\;\dot\cup\;
\bigsqcup_{k=0}^{\infty}
\bigl(Q_{2^{k+1}}\setminus Q_{2^k}\bigr).
\]
Thus the sets $F_{2^k,i,\boldsymbol s}$, over all $k\geq0$ and
$(i,\boldsymbol s)\in\mathscr I_d$, together with the singleton
sets $\{b\}$ for $b\in Q_1=\{1\}\times\{-1,0\}^{d-1}$, form a
partition of $E_d$.

Choose one of the finite sets $F_{R,i,\boldsymbol s}$ in the partition
of $Q_{2R}\setminus Q_R$, and call that set $Q$.
By Lemma~\ref{lem:holder-grid-ordering}, its $N=R^d$ points admit an
ordering $b_0,\ldots,b_{N-1}$ with consecutive points at distance one
and satisfying \eqref{eq:holder-hilbert-order}.

Since every $b_i$ lies in $Q_{2R}\setminus Q_R$, we have
$|b_i|\geq R$. For every $i=0,\ldots,N-2$, take the curve in $K$
constructed above joining $S(b_i)$ to $S(b_{i+1})$, reversing its
orientation when the lattice step is in a negative coordinate
direction. Each such curve has length at most $2\pi R^{-2}$.
Put $\delta_R:=R^{-2u}$, $t_Q:=(N-1)\delta_R$. For each $i=0,\ldots,N-2$, let $\sigma_i:[0,1]\to K$
parametrize the curve from $S(b_i)$ to $S(b_{i+1})$ at
constant speed. Define $\eta_Q:[0,t_Q]\to K$ by
\[
\eta_Q(t)
=\sigma_i\!\left(\frac{t-i\delta_R}{\delta_R}\right),
\qquad
t\in[i\delta_R,(i+1)\delta_R].
\]
Thus each curve is parametrized on an interval of length
$\delta_R$. At each common endpoint, the two definitions agree,
since $\sigma_i(1)=S(b_{i+1})=\sigma_{i+1}(0) \quad(0\leq i<N-2)$. Consequently, $\eta_Q$ is continuous and satisfies $\eta_Q(i\delta_R)=S(b_i) \quad(0\leq i<N)$. For $R=1$, interpret this as the constant map from the singleton
parameter interval $[0,0]$ to $S(b_0)$.

We claim that $\eta_Q$ is $1/u$-H\"older with a constant independent
of $R$ and $Q$. For $R\geq2$ and each $i=0,\ldots,N-2$, the restriction
of $\eta_Q$ to $[i\delta_R,(i+1)\delta_R]$ is Lipschitz
with constant at most $2\pi R^{-2}/\delta_R$, since it
parametrizes a curve of length at most $2\pi R^{-2}$
at constant speed on an interval of length $\delta_R$. The same Lipschitz bound holds on the whole interval $[0,t_Q]$:
for any $s<t$, subdivide $[s,t]$ at all parameter values
$i\delta_R$ lying strictly between $s$ and $t$, apply the
Lipschitz estimate on each resulting subinterval, and sum
using the triangle inequality. If
$\Delta:=|s-t|\leq\delta_R$, then
\[
\begin{aligned}
|\eta_Q(s)-\eta_Q(t)|
&\leq2\pi R^{-2}\frac{\Delta}{\delta_R}\\
&=2\pi\delta_R^{1/u}\frac{\Delta}{\delta_R}
\leq2\pi\Delta^{1/u},
\end{aligned}
\]
where we used $u>1$ and $\Delta/\delta_R\leq1$.

Now suppose $s<t$ and $\Delta=t-s\geq\delta_R$. Choose $i,j$ so that
\[
s\in[i\delta_R,(i+1)\delta_R],\qquad
t\in[j\delta_R,(j+1)\delta_R],
\qquad 0\leq i\leq j\leq N-2.
\]
Then $j-i\leq\Delta/\delta_R+1$. The distance from either curve
point to the starting endpoint of its piece is at most
$2\pi R^{-2}$. Also, the inversion identity gives
\[
|S(b_i)-S(b_j)|
=\frac{|b_i-b_j|}{|b_i||b_j|}
\leq R^{-2}|b_i-b_j|.
\]
Put $z:=\Delta/\delta_R\geq1$. Since $\eta_Q(s)$ lies on
the curve from $S(b_i)$ to $S(b_{i+1})$, whose length is
at most $2\pi R^{-2}$, we have $|\eta_Q(s)-S(b_i)|\leq2\pi R^{-2}$. Similarly, $|\eta_Q(t)-S(b_j)|\leq2\pi R^{-2}$.
Using the triangle inequality and the preceding estimate
for $|S(b_i)-S(b_j)|$, we obtain
\[
\begin{aligned}
|\eta_Q(s)-\eta_Q(t)|
&\leq |\eta_Q(s)-S(b_i)|
+|S(b_i)-S(b_j)|
+|S(b_j)-\eta_Q(t)|\\
&\leq R^{-2}\bigl(4\pi+A_d|i-j|^{1/d}\bigr).
\end{aligned}
\]
Moreover, $j-i\leq z+1\leq2z$ and $z^{1/d}\geq1$, so
\[
4\pi+A_d|i-j|^{1/d}
\leq \bigl(4\pi+2^{1/d}A_d\bigr)z^{1/d}
=B_dz^{1/d}.
\]
Since $u<d$ and $z\geq1$, we have $z^{1/d}\leq z^{1/u}$.
Consequently, using $\delta_R=R^{-2u}$, we conclude that
\[
|\eta_Q(s)-\eta_Q(t)|
\leq B_dR^{-2}z^{1/u}
=B_dR^{-2}\left(\frac{\Delta}{R^{-2u}}\right)^{1/u}
=B_d\Delta^{1/u}.
\]
Thus the claimed bound holds with constant $B_d$. It is trivially
valid for $R=1$ as well.

To obtain a loop based at $0$, first follow $A_{b_0}$ from $0$ to
$S(b_0)$, then follow $\eta_Q$, and finally follow $A_{b_{N-1}}$
backwards from $S(b_{N-1})$ to $0$. Parametrize each of the two added arcs at constant speed
on an interval $I$ of length $R^{-u}$, in the required
direction. If $\alpha:I\to K$ is either parametrization,
then \eqref{eq:holder-radial-arc} gives
\[
\operatorname{Lip}(\alpha)
\leq \frac{3/R}{R^{-u}}=3R^{u-1}.
\]
For any $s,t\in I$, we have $R^u|s-t|\leq1$. Since $u>1$,
\[
\begin{aligned}
|\alpha(s)-\alpha(t)|
&\leq3R^{u-1}|s-t|\\
&=3|s-t|^{1/u}
   \bigl(R^u|s-t|\bigr)^{1-1/u}\\
&\leq3|s-t|^{1/u}.
\end{aligned}
\]
Thus each added arc has a $1/u$-H\"older parametrization
with constant at most $3$.
The three pieces agree at their endpoints. Set $a:=R^{-u}$ and $T_Q:=2a+t_Q$. Let
$\alpha_-:[0,a]\to K$ parametrize the first added arc
from $0$ to $S(b_0)$, and let $\alpha_+:[0,a]\to K$
parametrize the second added arc from $S(b_{N-1})$ to $0$,
both at constant speed. Define
\[
g_Q(t):=
\begin{cases}
\alpha_-(t),&0\leq t\leq a,\\
\eta_Q(t-a),&a\leq t\leq a+t_Q,\\
\alpha_+(t-a-t_Q),&a+t_Q\leq t\leq T_Q.
\end{cases}
\]
These definitions agree at the common endpoints, so $g_Q$
is continuous and $g_Q(0)=g_Q(T_Q)=0$.

Put $C:=\max\{3,B_d\}$. Each of the three restrictions
in this definition is $1/u$-H\"older with constant at most $C$.
To obtain an estimate on the whole interval, fix
$0\leq s<t\leq T_Q$. Subdivide $[s,t]$ at whichever of the
two values $a$ and $a+t_Q$ lie strictly between $s$ and $t$.
Write the resulting subdivision as $s=\tau_0<\tau_1<\cdots<\tau_M=t, \quad 1\leq M\leq3$. Each subinterval lies in one of the three intervals defining
$g_Q$. Thus, by the triangle inequality,
\[
|g_Q(t)-g_Q(s)|
\leq C\sum_{j=1}^{M}(\tau_j-\tau_{j-1})^{1/u}.
\]
Set $x_j:=\tau_j-\tau_{j-1}$ for $1\leq j\leq M$,
and set the remaining $x_j$ equal to zero if $M<3$.
Then $x_1+x_2+x_3=t-s$, and
\[
\sum_{j=1}^{3}x_j^{1/u}
\leq3^{1-1/u}(x_1+x_2+x_3)^{1/u}.
\]
Consequently,
\[
|g_Q(t)-g_Q(s)|
\leq H_{d,u}|t-s|^{1/u},
\qquad
H_{d,u}:=3^{1-1/u}\max\{3,B_d\},
\]
independently of $R$ and $Q$. Note that
\[
T_Q=(R^d-1)R^{-2u}+2R^{-u}\leq3R^{d-2u},
\]
where we used $u<d$ and $R\geq1$. The curve $g_Q$ visits $S(b)$ for every
$b\in Q$. By \eqref{eq:holder-edge-location}, every curve used to define
$\eta_Q$ lies in $\overline B(0,2/R)$; reversing its orientation
does not change its image. Moreover, $|b_0|,|b_{N-1}|\geq R$,
so \eqref{eq:holder-radial-location} gives $A_{b_0}\cup A_{b_{N-1}} \subseteq\overline B(0,1/R)$. Since $g_Q$ is formed by concatenating these two arcs and $\eta_Q$,
we obtain $g_Q([0,T_Q])\subseteq\overline B(0,2/R)$. When $R=1$, the
interval on which $\eta_Q$ is defined is the singleton $[0,0]$,
so $g_Q$ follows $A_{b_0}$ from $0$ to $S(b_0)$ and then returns along the same arc.

We now combine these loops into a single curve that visits $S(b)$
for every $b\in E_d$. Recall that the partition of $E_d$ consists
of the individual points in $Q_1=\{1\}\times\{-1,0\}^{d-1}$ and the sets $Q=F_{R,i,\boldsymbol s}$ partitioning
$Q_{2R}\setminus Q_R$, for $R=1,2,4,\ldots$.
The loops $g_Q$ account for all points in these shells, so it
remains to include the $2^{d-1}$ points of $Q_1$.

For each $b\in Q_1$, let $\beta_b:[0,1]\to K$ parametrize $A_b$
at constant speed from $0$ to $S(b)$, and define
\[
g_b^{(0)}(t):=
\begin{cases}
\beta_b(t),&0\leq t\leq1,\\
\beta_b(2-t),&1\leq t\leq2.
\end{cases}
\]
Thus $g_b^{(0)}$ starts at $0$, reaches $S(b)$ at parameter $1$,
and returns to $0$ at parameter $2$. Since $|b|\geq1$,
\eqref{eq:holder-radial-arc} gives
$\operatorname{Lip}(\beta_b)\leq3$. On each of $[0,1]$ and $[1,2]$,
the restriction of $g_b^{(0)}$ is therefore $1/u$-H\"older with
constant at most $3$, because $|s-t|\leq|s-t|^{1/u}$ when
$|s-t|\leq1$. For $s\leq1\leq t$, the triangle inequality gives
\[
\begin{aligned}
|g_b^{(0)}(s)-g_b^{(0)}(t)|
&\leq3\bigl((1-s)^{1/u}+(t-1)^{1/u}\bigr)\\
&\leq3\cdot2^{1-1/u}|t-s|^{1/u}.
\end{aligned}
\]
Hence every $g_b^{(0)}$ has H\"older constant at most
$3\cdot2^{1-1/u}\leq H_{d,u}$.

List first the finitely many loops $g_b^{(0)}$, $b\in Q_1$, in
any fixed order. Follow these by all loops $g_Q$ with $R=1$,
then those with $R=2$, then those with $R=4$, and so on, choosing
any fixed order within each scale. Place their parameter intervals
consecutively. Since all loops begin and end at $0$, their
parametrizations agree at every common endpoint. Let $T$ be the sum of the lengths of the intervals on which
the individual loops are defined. Each
$g_b^{(0)}$ contributes $2$, and at scale $R=2^k$ there are
$M_d:=|\mathscr I_d|$ loops $g_Q$, each defined on an interval
of length $T_Q\leq3R^{d-2u}$. Consequently,
\[
T\leq2|Q_1|+3M_d\sum_{k=0}^{\infty}2^{k(d-2u)}<\infty,
\]
since $u>d/2$ makes this a convergent geometric series.

Let $g:[0,T)\to K$ be this concatenation. Its H\"older constant is
uniform across different loops as well. Indeed, if $s<t$ belong to
different loops, let $e$ be the right endpoint of the interval
for the first loop and $a$ the left endpoint of the interval for the second. Then $s\leq e\leq a\leq t$ and
$g(e)=g(a)=0$, so
\[
\begin{aligned}
|g(s)-g(t)|
&\leq H_{d,u}\bigl((e-s)^{1/u}+(t-a)^{1/u}\bigr)\\
&\leq2^{1-1/u}H_{d,u}|s-t|^{1/u}.
\end{aligned}
\]
If $s$ belongs to an interval ending at $e$ on which one loop is defined,
then $g(e)=0$, and its H\"older estimate gives
\[
|g(s)|\leq H_{d,u}(e-s)^{1/u}
\leq H_{d,u}(T-s)^{1/u}.
\]
Consequently, $g(s)\to0$ as $s\to T$, so defining $g(T):=0$
extends $g$ continuously to $[0,T]$. The same estimate gives $|g(s)-g(T)|\leq H_{d,u}|T-s|^{1/u}$, which, together with the preceding estimates on $[0,T)$,
shows that $g$ is $1/u$-H\"older on $[0,T]$.

Every $b\in E_d$ belongs either to $Q_1$ or to one of the
sets $Q$ in the shell partitions. The corresponding loop
visits $r_b=S(b)$, so $g([0,T])$ contains every such point.
Finally, define $\gamma(t):=g(Tt)$, $0\leq t\leq1$. Then $\gamma([0,1])=g([0,T])$ and
$\gamma(0)=\gamma(1)=0$. The preceding estimates show that $g$ is $1/u$-H\"older
with constant at most $2^{1-1/u}H_{d,u}$. Hence, for
$s,t\in[0,1]$,
\[
\begin{aligned}
|\gamma(s)-\gamma(t)|
&=|g(Ts)-g(Tt)|\\
&\leq 2^{1-1/u}H_{d,u}T^{1/u}|s-t|^{1/u}.
\end{aligned}
\]
Moreover, $T\leq 2^d+\frac{3M_d}{1-2^{d-2u}}$, so a H\"older constant for $\gamma$ is
\[
C_{d,u}:=
2^{1-1/u}H_{d,u}
\left(2^d+\frac{3M_d}{1-2^{d-2u}}\right)^{1/u}.
\]
This constant is finite for every fixed $d/2<u<d$ and
depends only on $d$ and $u$. Thus $\gamma$ is the required
$1/u$-H\"older loop.
\end{proof}

The preceding lemma gives a loop visiting every 
$r_b=\phi_b(0), b\in E_d$. We now extend this to the points  $r_\tau=\phi_\tau(0)$
for $\tau \in E_d^\ast$. In particular, the resulting loop
meets every cylinder $\phi_\tau(K)$ with $|\tau|\leq n$; this will
provide the curve needed for the proof of
Theorem~\ref{t1tls34}.

\begin{lemma}\label{lem:holder-finite-levels}
For $d/2<u<d$ and every integer $n\geq1$, there is a $1/u$-H\"older
loop $\gamma_n:[0,1]\to K$, based at $0$, whose image contains
$r_\tau$ for all words $\tau$ of length at most $n$, and its H\"older constant may depend on $d$, $u$, and $n$.
\end{lemma}
\begin{proof}
Fix $u$ and let $\gamma$ be the loop from
Lemma~\ref{lem:holder-skeleton}, with H\"older constant $H_\gamma$.
Take $\gamma_1=\gamma$. Suppose that $\gamma_n$ has been constructed,
with H\"older constant $H_n$. For each $b\in E_d$, choose
$t_b\in(0,1)$ with $\gamma(t_b)=r_b$. The values $t_b$ are distinct,
since the points $r_b$ are distinct. Our aim is to follow $\gamma$
and, at the chosen visit to $r_b$, follow the loop
$\phi_b\circ\gamma_n$ from $r_b$ back to $r_b$ before continuing
along $\gamma$. Indeed, by the induction hypothesis, $\gamma_n$ visits every
$r_\tau$ with $|\tau|\leq n$. Hence $\phi_b\circ\gamma_n$
visits $\phi_b(r_\tau)=\phi_b(\phi_\tau(0))=r_{b\tau}$.
Every word of length between $2$ and $n+1$ can be written
as $b\tau$ with $1\leq|\tau|\leq n$.

We define this curve explicitly, specifying the changes in its domain. Recall that $L_b=\operatorname{Lip}(\phi_b|_{X_d})$, and put
\[
w_b:=L_b^u,\qquad T:=1+\sum_{b\in E_d}w_b<\infty.
\]
The sum is finite by \eqref{eq:holder-generator-bound}, since $2u>d$.
Define
\[
F(t):=t+\sum_{t_c\leq t}w_c,\qquad
F(t-):=t+\sum_{t_c<t}w_c,\qquad 0\leq t\leq1,
\]
where $F(0-)=0$. Summability of the weights shows that $F$ is
right-continuous and that the displayed expression for $F(t-)$
is its left limit for $t>0$: these facts follow by taking
one-sided limits term by term in the summable series.
Also $F(0)=0$ and $F(1)=T$. Set
\[
\rho(s):=\inf\{t\in[0,1]:F(t)\geq s\},\qquad 0\leq s\leq T.
\]

The set $\{t\in[0,1]:F(t)\geq s\}$ is nonempty because
$F(1)=T\geq s$. Put $t_0:=\rho(s)$. If $t_0>0$ for every $r<t_0$,
the definition of the infimum gives $F(r)<s$. Taking the
left limit yields $F(t_0-)\leq s$. If $t_0=0$, this follows
from the convention $F(0-)=0$. If $t_0<1$,  by the definition of the infimum we can find points
$r_k\in[t_0,1]$ with $r_k\to t_0$ and $F(r_k)\geq s$.
Right-continuity then gives $F(t_0)\geq s$. If $t_0=1$,
the same inequality follows from $F(1)=T$. Thus
\[
F(\rho(s)-)\leq s\leq F(\rho(s)).
\]

For $t_1<t_2$, we have
\[
F(t_2-)-F(t_1)
=t_2-t_1+\sum_{t_1<t_c<t_2}w_c\geq t_2-t_1>0.
\]
Thus the intervals $[F(t-),F(t)]$ are disjoint for distinct $t$,
and $\rho(s)$ is the unique $t$ with $F(t-)\leq s\leq F(t)$.
This ordering also shows that $\rho$ is nondecreasing. If $s<t$
and $\rho(s)<\rho(t)$, then
\[
0\leq\rho(t)-\rho(s)
\leq F(\rho(t)-)-F(\rho(s))\leq t-s.
\]
The same bound is immediate if $\rho(s)=\rho(t)$. Hence $\rho$
is $1$-Lipschitz, and in particular continuous.

Put
\[
a_b:=F(t_b-),\qquad I_b:=[a_b,a_b+w_b]=[F(t_b-),F(t_b)].
\]
These intervals are pairwise disjoint, and
$\rho(s)=t_b$ on $I_b$, because if $s\in I_b=[F(t_b-),F(t_b)]$, then $F(t_b-)\leq s\leq F(t_b)$. Since $\rho(s)$ is the unique $t$ satisfying
$F(t-)\leq s\leq F(t)$, it follows that $\rho(s)=t_b$.

Define $G:[0,T]\to K$ by
\[
G(s):=
\begin{cases}
\displaystyle
\phi_b\!\left(\gamma_n\!\left(\frac{s-a_b}{w_b}\right)\right),
& s\in I_b,\quad b\in E_d,\\[6pt]
\gamma(\rho(s)),&s\notin\displaystyle\bigcup_b I_b.
\end{cases}
\]
At both endpoints of $I_b$, the first formula gives $r_b$,
which agrees with $\gamma(\rho(s))$. The choice $w_b=L_b^u$
ensures that, for $s,t\in I_b$,
\[
|G(s)-G(t)|
\leq L_bH_n\left|\frac{s-t}{w_b}\right|^{1/u}
=H_n|s-t|^{1/u}.
\]

We verify a global estimate, which also proves continuity at
accumulation points of the intervals $I_b$.
Fix $s<t$ not belonging to the same $I_b$. If $s$ is in the
interior of some $I_b$, let $p$ be its right endpoint; otherwise
put $p=s$. If $t$ is in the interior of some $I_c$, let $q$
be its left endpoint; otherwise put $q=t$. Then
$s\leq p\leq q\leq t$, and
$G(p)=\gamma(\rho(p))$, $G(q)=\gamma(\rho(q))$.
Using the estimates on $I_b$, the H\"older bound for $\gamma$,
and the $1$-Lipschitz property of $\rho$, we obtain
\[
\begin{aligned}
|G(s)-G(t)|
&\leq H_n(p-s)^{1/u}
 +H_\gamma(q-p)^{1/u}+H_n(t-q)^{1/u}\\
&\leq 3^{1-1/u}\max\{H_\gamma,H_n\}|t-s|^{1/u}.
\end{aligned}
\]
Here terms with zero interval length vanish, and the last inequality
uses $x^{1/u}+y^{1/u}+z^{1/u}
\leq3^{1-1/u}(x+y+z)^{1/u}$ for $x,y,z\geq0$.
Together with the estimate within each $I_b$, this proves that
$G$ is $1/u$-H\"older on $[0,T]$.

The image of $G$ contains $\gamma([0,1])$: each value
$\gamma(t)$ is retained at $F(t)$, including $t=t_b$, where it
is the endpoint value $r_b$. It also contains every
$\phi_b(\gamma_n([0,1]))$. Thus it contains all $r_\tau$ with
$|\tau|\leq n+1$. Finally, set $\gamma_{n+1}(t):=G(Tt)$, $0\leq t\leq1$. This is a loop based at $0$ with the required image and H\"older
constant at most
$3^{1-1/u}\max\{H_\gamma,H_n\}T^{1/u}$, completing the induction.
\end{proof}

We recall the standard pressure consequence used below. Set
\[
Z_k(v):=\sum_{\omega\in E_d^k}L_\omega^v,\qquad Z_0(v):=1.
\]
For $v>d/2$, the generator estimate
\eqref{eq:holder-generator-bound} and
$L_\omega\leq\prod_{j=1}^kL_{\omega_j}$ give
\[
Z_k(v)\leq\left(\sum_{b\in E_d}L_b^v\right)^k<\infty.
\]
Passing to the two-step conformal system
$\{\phi_a\circ\phi_b:a,b\in E_d\}$, which is uniformly
contracting and has the same limit set $J_d$, the Bowen
formula for countable conformal systems
\cite[Theorem~3.15]{MU96} gives
\[
P(v):=\lim_{k\to\infty}\frac{1}{2k}\log Z_{2k}(v),
\qquad
h_d=\inf\{v:P(v)<0\}.
\]
Here the use of $L_\omega$ in the pressure sums agrees with
the usual supremum derivative norm on the convex ball $X_d$;
bounded distortion makes the choice of the common conformal
neighborhood immaterial. We use also the standard bound
$d/2\leq h_d\leq d$. Since $P$ is decreasing, the Bowen formula
implies $P(v)<0$ whenever $v>h_d$. Consequently, for every such
$v$ there is an even integer $n\geq2$ such that
\begin{equation}\label{eq:holder-pressure-small}
Z_n(v)<1.
\end{equation}
This estimate will give the required bound on the sum of powers of
the Lipschitz constants for the augmented system below.

We state the parametrization theorem in the notation used here.
For a countable family $\mathcal G=\{g_i:i\in\N\}$ of maps
$X\to X$ on a nonempty compact metric space, with
$\sup_i\operatorname{Lip}(g_i)<1$, define its limit set by
\[
J_{\mathcal G}:=\pi_{\mathcal G}(\N^{\N}),\qquad
\{\pi_{\mathcal G}(\omega)\}
:=\bigcap_{m=1}^{\infty}
g_{\omega_1}\circ\cdots\circ g_{\omega_m}(X).
\]
The intersection consists of one point, since the sets are nonempty,
compact, nested, and have diameters tending to zero. This is the
usual infinite-address definition of the limit set, as in
\cite{MU96}; no closure is taken. For an infinite family,
$J_{\mathcal G}$ need not be compact.

\begin{theorem}[Shaw--Vellis {\cite[Theorem~1.2(2)]{SV}}]
\label{thm:holder-shaw-vellis}
Let $\mathcal G=\{g_i:i\in\N\}$ be maps of a nonempty compact
metric space $X$ into itself such that $0<\operatorname{Lip}(g_i)<1$, $\operatorname{Lip}(g_i)\longrightarrow0$. Suppose that its limit set $J_{\mathcal G}$ is compact and that
there is a $1/s$-H\"older map $\eta:[0,1]\to J_{\mathcal G}$,
for some $s\geq1$, whose image meets every $g_i(J_{\mathcal G})$.
Put
\[
\kappa(\mathcal G):=
\inf\left\{v>0:\sum_{i=1}^{\infty}
\operatorname{Lip}(g_i)^v\leq1\right\},
\qquad \inf\emptyset:=+\infty.
\]
Then, for every $t>\max\{s,\kappa(\mathcal G)\}$, there is a
surjective $1/t$-H\"older map $[0,1]\to J_{\mathcal G}$.
\end{theorem}

The assumptions on the Lipschitz constants imply
$\sup_i\operatorname{Lip}(g_i)<1$, so the preceding definition
of $J_{\mathcal G}$ applies. The quantity $\kappa(\mathcal G)$
is defined solely by the displayed sum; the theorem requires
neither similarities nor conformality nor injectivity.
In particular, if $\sum_i\operatorname{Lip}(g_i)^v\leq1$ for some $v>0$, then the conclusion holds for every
$t>\max\{s,v\}$. We use this last formulation below.

\begin{proof}[Proof of Theorem~\ref{t1tls34}]
Fix $t>h_d$. Choose
\[
h_d<v<t,\qquad \frac d2<u<\min\{t,d\},
\]
and take an even $n\geq2$ for which $Z_n(v)<1$, as supplied by
\eqref{eq:holder-pressure-small}.

We will apply Theorem~\ref{thm:holder-shaw-vellis} to a countable
family $\mathcal F_n$ of contractions on $K$ whose limit set is $K$. Since
\[
K=J_d\cup\bigcup_{m=0}^{\infty}
\{\phi_\tau(0):\tau\in E_d^m\}
\]
by \eqref{eq:holder-basic}, we must also account for the points
$\phi_\tau(0)$.
For $0<\varepsilon<1$, define $\chi_\varepsilon(x)=\varepsilon x_1\e_1\quad(x\in K)$. Then $\chi_\varepsilon(K)=[0,\varepsilon \e_1]\subseteq K$,
$\chi_\varepsilon(0)=0$, and $\operatorname{Lip}(\chi_\varepsilon)\leq\varepsilon$.
Consider the countable family of maps on $K$
\[
\mathcal F_n=
\{\phi_\omega:|\omega|=n\}
\cup\{\phi_\tau\circ\chi_\varepsilon:0\leq|\tau|<n\}.
\]
All these maps are nonconstant contractions. By
\eqref{eq:1tls12a} and \eqref{eq:2tls12a},
\[
K=\{r_\tau:|\tau|<n\}\cup
\bigcup_{|\omega|=n}\phi_\omega(K).
\]
Indeed, \eqref{eq:1tls12a} covers $J_d$ by the level-$n$ cylinders,
and every word of length at least $n$ has a prefix of length $n$,
so its image of $0$ belongs to one of these cylinders. All the
sets on the right are contained in $K$.

Every map $\phi_\omega$ with $|\omega|=n$ belongs to
$\mathcal F_n$ and for $|\tau|<n$, we have
$\phi_\tau\circ\chi_\varepsilon\in\mathcal F_n$ and
\[
r_\tau=\phi_\tau(0)
=(\phi_\tau\circ\chi_\varepsilon)(0)
\in(\phi_\tau\circ\chi_\varepsilon)(K),
\]
since $0\in K$ and $\chi_\varepsilon(0)=0$.
Thus the preceding decomposition of $K$ gives $K\subseteq\bigcup_{f\in\mathcal F_n}f(K)$. The reverse inclusion follows from $f(K)\subseteq K$
for every $f\in\mathcal F_n$. Consequently,
\[
K=\bigcup_{f\in\mathcal F_n}f(K).
\]

Since $n$ is even, \eqref{eq:holder-lipschitz-shrinking}
gives
\[
\operatorname{Lip}(\phi_\omega|_K)
\leq L_\omega\leq q^{n/2}
\qquad(\omega\in E_d^n).
\]
For $|\tau|<n$, nonexpansion of $\phi_\tau$ and
$\operatorname{Lip}(\chi_\varepsilon|_K)\leq\varepsilon$
give
\[
\operatorname{Lip}
\bigl((\phi_\tau\circ\chi_\varepsilon)|_K\bigr)
\leq L_\tau\varepsilon\leq\varepsilon.
\]
Consequently, putting $\rho_0:=\max\{q^{n/2},\varepsilon\}<1$, we have $\operatorname{Lip} (f) \leq \rho_0$
for all $f \in \mathcal F_n$.

To identify the limit set, take $x\in K$. The equality
$K=\bigcup_{f\in\mathcal F_n}f(K)$ allows us to choose
$f_1,f_2,\ldots\in\mathcal F_n$ recursively so that $x\in f_1\circ\cdots\circ f_j(K)\quad(j\geq1)$. These nested compact sets have diameters at most
$\rho_0^j\operatorname{diam}K\to0$, so their intersection is
$\{x\}$. Thus $x$ belongs to the limit set of $\mathcal F_n$.
Conversely, every infinite sequence of maps in $\mathcal F_n$
defines a point of $K$ by the same nested-intersection construction.
Hence $J_{\mathcal F_n}=K$, which is compact.

Since $\operatorname{Lip}(\phi_\omega|_K)\leq L_\omega$ and
$\operatorname{Lip}((\phi_\tau\circ\chi_\varepsilon)|_K)
\leq\varepsilon L_\tau$, we obtain
\begin{equation*}
\begin{aligned}
\sum_{f\in\mathcal F_n}\operatorname{Lip}(f)^v
&\leq \sum_{\omega\in E_d^n}L_\omega^v
+\varepsilon^v\sum_{|\tau|<n}L_\tau^v\\
&=Z_n(v)+\varepsilon^v
\sum_{k=0}^{n-1}\sum_{\tau\in E_d^k}L_\tau^v\\
&=Z_n(v)+\varepsilon^v\sum_{k=0}^{n-1}Z_k(v),
\end{aligned}
\end{equation*}
where $Z_0(v)=L_\emptyset^v=1$.
Thus, we can choose $\varepsilon$ small enough so that 
\begin{equation}\label{eq:holder-augmented-sum}
\sum_{f\in\mathcal F_n}\operatorname{Lip}(f)^v<1.
\end{equation} 
Consequently, $\kappa(\mathcal F_n)\leq v<t$.
Equation  \eqref{eq:holder-augmented-sum}
also implies that the Lipschitz constants
of the maps in $\mathcal F_n$ tend to zero.

By Lemma~\ref{lem:holder-finite-levels}, there is a $1/u$-H\"older loop 
$\gamma_n$ with  $u>d/2\geq1$, whose image contains every $r_\tau$ with $|\tau|\leq n$.
The image of $\gamma_n$ meets $f(K)$ for every $f\in\mathcal F_n$.
Indeed, if $f=\phi_\omega$ with $|\omega|=n$, then
\[
r_\omega=\phi_\omega(0)
\in\gamma_n([0,1])\cap\phi_\omega(K).
\]
If $f=\phi_\tau\circ\chi_\varepsilon$ with $|\tau|<n$, then
\[
r_\tau=(\phi_\tau\circ\chi_\varepsilon)(0)
\in\gamma_n([0,1])
\cap(\phi_\tau\circ\chi_\varepsilon)(K).
\]
Here we used $0\in K$, $\chi_\varepsilon(0)=0$, and
the fact that $\gamma_n$ visits every $r_\eta$ with
$|\eta|\leq n$, including $r_\emptyset=0$.
 Since $t>\max\{u,v\}$,
Theorem~\ref{thm:holder-shaw-vellis}, applied with $X=K$,
$\mathcal G=\mathcal F_n$, and $\eta=\gamma_n$, supplies a
surjective $1/t$-H\"older map $[0,1]\to K$.
As $t>h_d$ was arbitrary, this proves the asserted existence range.

Conversely, if $f:[0,1]\to K$ is a surjective $\alpha$-H\"older
map, the Hausdorff-dimension inequality for H\"older maps gives
\[
h_d=\dimh f([0,1])\leq\frac{\dimh[0,1]}{\alpha}
=\frac1\alpha.
\]
Thus $\alpha\leq1/h_d$, completing the proof.
\end{proof}

\section{Geometry and dimension of complementary-domain boundaries}\label{sec:complement-boundaries}

In this section we study the complementary domains of the planar
limit-set closure. We first prove that $\overline J_2$ has no cut points
and that every bounded complementary component is a Jordan domain.
There are countably infinitely many such components.
We then describe the complementary domains geometrically and prove
that all their boundaries have the same Hausdorff dimension, strictly
greater than one.

\subsection{Cut points and Jordan domains}\label{subsec:planar-jordan-domains}

We begin with the following classical planar-continuum theorem.  The
formulation below is commonly referred to as the Moore--Whyburn theorem.  It
combines Moore's boundary theorem \cite[Theorem~4, pp.~258--260]{Mo} with
Whyburn's cut-point theorem \cite[Theorem~19, pp.~389--390]{Wh}; the local
connectedness of complementary-domain boundaries is Torhorst's theorem
\cite[p.~64]{To}. Recall also that if $X$ is a connected topological space, then a point $p\in X$ is called a
\emph{cut point} of $X$ if
$X\setminus\{p\}$
is disconnected.

\begin{theorem}[Moore--Whyburn]\label{t:moore-whyburn}
Let $M\subseteq S^2$ be a nondegenerate locally connected continuum having
no cut point, and let $U$ be a component of $S^2\setminus M$.  Then
$\partial U$ is a simple closed curve.  In particular, if
$M\subseteq\R^2$ is a nondegenerate locally connected continuum with no cut points and $U$ is a bounded component of $\R^2\setminus M$, then
$U$ is a Jordan domain.
\end{theorem}

\begin{lemma}\label{l:nocut-J2}
The continuum $\overline J_2$ has no cut point.
\end{lemma}

\begin{proof}
Put
\[
K:=\overline J_2,\qquad E:=E_2=\N\times\Z,
\qquad K_b:=\phi_b(K)\quad(b\in E).
\]
By \eqref{eq:*tls12a},
\ee{K-first-level}{K=\{\zero\}\cup\bigcup_{b\in E}K_b.}
Let $G$ be the square-grid graph with vertex set $E$, in which $b$ and $c$
are adjacent when $c-b\in\{\pm\e_1,\pm\e_2\}$.  Thus $G$ is
the integer grid in the half-plane whose first coordinate is positive.
Recall that by Lemma~\ref{l1tls14}, for distinct $b,c\in E$,
$K_b\cap K_c\ne\emptyset$ if and only if $b$ and $c$ are adjacent in $G$,
and every such intersection is a singleton.

We use repeatedly the following elementary observation.  If $F$ is either
a single vertex of $G$ or two adjacent vertices, then the graph $G\setminus
F$ is connected. 
Consequently, if $F$ is 
a single vertex of $G$ or two adjacent vertices, then
\ee{RF}{R_F:=\{\zero\}\cup\bigcup_{b\in E\setminus F}K_b}
is connected. This follows because the union of the continua $K_b$, $b\notin F$, is connected
by the intersection pattern, and $\zero$ belongs to its closure because
$\phi_{(m,0)}(\zero)\to\zero$ as $m\to\infty$.  The same conclusion holds for
$F=\emptyset$.

Set $p_+=\left(\frac12,\frac12\right)$, $p_-=\left(\frac12,-\frac12\right)$. Recall that by Lemma \ref{l1tls14}, for a fixed $b\in E$, the points at which $K_b$ meets its possible
neighbors are the images under $\phi_b$ of points in $P:=\{\zero,\e_1,p_+,p_-\}$. These four points are distinct. Hence, no point belongs to three distinct $K_b$'s.  We shall also need that
\ee{special-punctures}{K\setminus\{u\}\text{ is connected for every }u\in P.}
For $u=\zero$, equation \eqref{eq:K-first-level} and the fact that
$\zero\notin K_b$ for every $b\in E$ give $K\setminus\{\zero\}=\bigcup_{b\in E}K_b$. The union on the right was proved above to be connected: this is the
case $F=\emptyset$ of the intersection-graph argument. Therefore
$K\setminus\{\zero\}$ is connected.  Each of the other three
points has the form
\[
\e_1=\phi_{(1,0)}(\zero),\qquad
p_+=\phi_{(1,1)}(\zero),\qquad
p_-=\phi_{(1,-1)}(\zero).
\]
We now explain why each of these three points belongs to exactly one $K_b$. Let $a\in\{(1,0),(1,1),(1,-1)\} $ and $u=\phi_a(\zero)$. Clearly, $u\in K_a=\phi_a(K)$. Suppose that $u\in K_c=\phi_c(K)$ for some $c\in E$ with $c\ne a$. Then $u\in\phi_a(K)\cap\phi_c(K)$. Put $q=c-a$. By Lemma~\ref{l1tls14}, $u=S\left(a+v_{1/2}+\frac q2\right)$. On the other hand,
\[
u=\phi_a(\zero)=S(a+\zero)
=S\left(a+v_{1/2}-\frac{\e_1}{2}\right),
\]
because $v_{1/2}-\frac{\e_1}{2}=\zero$. Since $S$ is injective, it follows that $a+v_{1/2}+\frac q2 =a+v_{1/2}-\frac{\e_1}{2}$. Thus $q=-\e_1 $ and hence $c=a-\e_1$. However, the first coordinate of $a$ is $1$, so the first coordinate of
$c$ would be $0$. This contradicts $c\in E=\N\times\Z$. Consequently, $\phi_a(\zero)$ belongs to no set $K_c$ other than
$K_a$. Applying this argument to $\e_1=\phi_{(1,0)}(\zero)$, $p_+=\phi_{(1,1)}(\zero)$, $p_-=\phi_{(1,-1)}(\zero)$, shows that each of $\e_1,p_+,p_-$ belongs to exactly one member of the
family $\{K_b:b\in E\}$. If $u=\phi_a(\zero)$ is one
of these points, then
\[
K\setminus\{u\}=R_{\{a\}}\cup\phi_a(K\setminus\{\zero\}).
\]
Both sets on the right are connected. Moreover, they meet at
$\phi_a(\e_1)=\phi_{a+\e_1}(\zero)$. This follows because $\e_1\in K\setminus\{\zero\}$, and hence $\phi_a(\e_1)\in\phi_a\bigl(K\setminus\{\zero\}\bigr)$. Moreover, $a+\e_1\in E\setminus\{a\}$ and $\zero\in K$, so $\phi_{a+\e_1}(\zero) \in K_{a+\e_1} \subseteq R_{\{a\}}$. Finally, 
\[
\phi_a(\e_1)
=S(a+\e_1)
=S\bigl((a+\e_1)+\zero\bigr)
=\phi_{a+\e_1}(\zero).
\]
Therefore, $\phi_a(\e_1) \in R_{\{a\}}\cap \phi_a\bigl(K\setminus\{\zero\}\bigr)$, so the two sets have nonempty intersection.  Therefore \eqref{eq:special-punctures} has been proven.

Let $D:=\{\phi_\tau(\zero):\tau\in E^*\}$. Note that by \eqref{eq:2tls12a},
$
K=J_2\cup D.
$
and moreover, Proposition~\ref{p2tls13}(5) gives
$
J_2\cap D=\emptyset.
$
Consequently, $J_2=K\setminus D$. We first consider a point $x\in J_2=K\setminus D$. We know by Proposition \ref{p2tls13}(7) that $x$ has a unique address that we write as $\omega=a_1a_2\cdots$, $x=\pi_2(\omega)$ and put $\tau_n=a_1\cdots a_n$, with $\tau_0$ the empty word.  For $n\geq1$
define the connected set
\[
S_n:=\phi_{\tau_{n-1}}(R_{\{a_n\}}).
\]

We now verify that $x\notin S_n$. Write $x=\phi_{\tau_{n-1}}(y_n)$ for $y_n:=\pi_2\bigl(\sigma^{n-1}(\omega)\bigr)$. Since $S_n=\phi_{\tau_{n-1}}\bigl(R_{\{a_n\}}\bigr)$ and $\phi_{\tau_{n-1}}$ is injective, we have $x\in S_n \quad\Longleftrightarrow\quad y_n\in R_{\{a_n\}}$.

Suppose that $y_n\in R_{\{a_n\}}$. Since $y_n\in J_2$ and
$J_2\cap D=\emptyset$, while $\zero\in D$, we have $y_n\ne\zero$. Therefore,
by the definition of $R_{\{a_n\}}$, there exist
$b\in E\setminus\{a_n\}$ and $v\in K$ such that $y_n=\phi_b(v)$. On the other hand, $y_n=\phi_{a_n}(z)$. for $z:=\pi_2(\sigma^n(\omega))\in J_2\subseteq \Int(X_2)$. Thus, $\phi_{a_n}(z)=\phi_b(v)$, where $a_n\ne b$, $z\in \Int(X_2)$, and $v\in K\subseteq X_2$. This contradicts
the separation observation in the proof of
Proposition~\ref{p2tls13}. Hence $y_n\notin R_{\{a_n\}}$, and consequently
$
x\notin S_n.
$

We will now prove that consecutive sets $S_n$ intersect.  If $a_{n+1}\ne \e_1$, then $\e_1\in R_{\{a_{n+1}\}}$. Moreover, $\phi_{a_n}(\e_1) =S(a_n+\e_1) =\phi_{a_n+\e_1}(\zero)$. Since $a_n+\e_1\in E\setminus\{a_n\}$, we have
\[
\phi_{a_n}(\e_1)=\phi_{a_n+\e_1}(\zero)\in K_{a_n+\e_1}\subseteq R_{\{a_n\}}.
\] Since $\e_1\in R_{\{a_{n+1}\}}$, applying $\phi_{\tau_n}$ gives
\[
\phi_{\tau_n}(\e_1)
\in
\phi_{\tau_n}\bigl(R_{\{a_{n+1}\}}\bigr)
=S_{n+1}.
\]
On the other hand, $\phi_{a_n}(\e_1)\in R_{\{a_n\}}$. Applying $\phi_{\tau_{n-1}}$ and using
$\tau_n=\tau_{n-1}a_n$, we obtain
\begin{align*}
\phi_{\tau_n}(\e_1)
&=\phi_{\tau_{n-1}}\bigl(\phi_{a_n}(\e_1)\bigr)\\
&\in
\phi_{\tau_{n-1}}\bigl(R_{\{a_n\}}\bigr)
=S_n.
\end{align*}
Therefore, $\phi_{\tau_n}(\e_1)\in S_n\cap S_{n+1}$.

Suppose now that $a_{n+1}=\e_1$. Since
$
p_+\in K_{(1,1)}
$ and 
$
(1,1)\ne \e_1,
$
we have $p_+\in R_{\{\e_1\}}=R_{\{a_{n+1}\}}$. By Lemma~\ref{l1tls14}, $\phi_{a_n}(p_+)$ is the intersection point of
$K_{a_n}$ and $K_{a_n+\e_2}$. Hence $\phi_{a_n}(p_+) \in K_{a_n+\e_2} \subseteq R_{\{a_n\}}$. Consequently,
\[
\phi_{\tau_n}(p_+)
\in\phi_{\tau_n}\bigl(R_{\{a_{n+1}\}}\bigr)
=S_{n+1}
\]
and
\[
\phi_{\tau_n}(p_+)
=\phi_{\tau_{n-1}}\bigl(\phi_{a_n}(p_+)\bigr)
\in\phi_{\tau_{n-1}}\bigl(R_{\{a_n\}}\bigr)
=S_n.
\]
Therefore, $\phi_{\tau_n}(p_+)\in S_n\cap S_{n+1}$. Thus $\bigcup_{n\geq1}S_n$ is connected.

Iterating \eqref{eq:K-first-level} gives
\[
K=S_1\cup\cdots\cup S_n\cup\phi_{\tau_n}(K)
\qquad(n\geq1).
\] Indeed, for every $a\in E$, equation \eqref{eq:K-first-level} and the
definition of $R_{\{a\}}$ give $K=R_{\{a\}}\cup\phi_a(K)$. For $a=a_1$, this yields $K=S_1\cup\phi_{\tau_1}(K)$. Suppose inductively that
\[
K=S_1\cup\cdots\cup S_n\cup\phi_{\tau_n}(K).
\]
Applying the preceding decomposition with $a=a_{n+1}$ and then applying
$\phi_{\tau_n}$, we obtain
\[
\phi_{\tau_n}(K)
=
\phi_{\tau_n}\bigl(R_{\{a_{n+1}\}}\bigr)
\cup\phi_{\tau_na_{n+1}}(K)
=
S_{n+1}\cup\phi_{\tau_{n+1}}(K).
\]
Substitution into the induction hypothesis proves
\[
K=S_1\cup\cdots\cup S_{n+1}\cup\phi_{\tau_{n+1}}(K),
\]
and the result follows by induction.

The nested continua $\phi_{\tau_n}(K)$ have diameters tending to zero and
their intersection is $\{x\}$.  Therefore every point of
$K\setminus\{x\}$ belongs to some $S_n$, and hence
\[
K\setminus\{x\}=\bigcup_{n=1}^\infty S_n
\]
is connected.

It remains to consider $x\in D$.  Define the depth of $x$ to be the least
length of a word $\tau$ for which $x=\phi_\tau(\zero)$.  We argue by induction
on the depth.  The depth-zero point is $\zero$, already handled in
\eqref{eq:special-punctures}.  Suppose that the assertion is known for all
points of depth less than $n$, and let $x$ have depth $n\geq1$.  Let $\tau=a_1a_2\cdots a_n$ be a word of minimal length such that
$x=\phi_\tau(\zero)$. Writing $\rho=a_2\cdots a_n$, where $\rho$ is empty
when $n=1$, we have $x=\phi_{a_1}\bigl(\phi_\rho(\zero)\bigr)$. Since, by \eqref{eq:2tls12a}, $\phi_\rho(\zero)\in K$, it follows that $x\in\phi_{a_1}(K)=K_{a_1}$. Thus $x$ belongs to at least one member of the family
$\{K_b:b\in E\}$. On the other hand, 
Lemma~\ref{l1tls14} implies that no point belongs to
three distinct sets $K_b$. Therefore $x$ belongs to either exactly one
or exactly two members of the family $\{K_b:b\in E\}$.

Suppose first that $x$ belongs only to $K_a$. Choose a word $\tau=b_1b_2\cdots b_n$ of minimal length such that $x=\phi_\tau(\zero)$. Since
\[
x
=\phi_{b_1}\bigl(\phi_{b_2\cdots b_n}(\zero)\bigr)
\in K_{b_1}
\]
and $x$ belongs only to $K_a$, we must have $b_1=a$. Put $\rho=b_2\cdots b_n $ and $y=\phi_\rho(\zero)$. Then $x=\phi_a(y)$. Moreover, $y$ has depth exactly $n-1$. Indeed, if
$y=\phi_\eta(\zero)$ for some word $\eta$ with $|\eta|<n-1$, then $x=\phi_{a\eta}(\zero)$, contradicting the minimality of $\tau$. By the inductive hypothesis,
$K\setminus\{y\}$ is connected. Since $\phi_a$ is a homeomorphism, $K_a\setminus\{x\} = \phi_a\bigl(K\setminus\{y\}\bigr)$ is connected.

Note that $R_{\{a\}} \cap K_a\setminus\{x\} \neq \emptyset$. To see this first note that since $a+\e_1\in E\setminus\{a\}$,
Lemma~\ref{l1tls14} gives
\[
K_a\cap K_{a+\e_1}
=
\{\phi_a(\e_1)\}
=
\{\phi_{a+\e_1}(\zero)\}.
\]
Because $K_{a+\e_1}\subseteq R_{\{a\}}$, it follows that $\phi_a(\e_1)\in R_{\{a\}}\cap K_a$. Furthermore, $\phi_a(\e_1)\ne x$. Indeed, equality would imply $x\in K_a\cap K_{a+\e_1}$, contradicting the assumption that $x$ belongs only to $K_a$. Therefore $\phi_a(\e_1) \in R_{\{a\}}\cap\bigl(K_a\setminus\{x\}\bigr)$, so the two connected sets $R_{\{a\}}$ and $K_a\setminus\{x\}$ have
nonempty intersection. Hence, 
\[
K\setminus\{x\}=R_{\{a\}}\cup(K_a\setminus\{x\})
\]
is connected.

Now assume that $x\in K_a\cap K_c$ with $a\ne c$. Let $u_a:=\phi_a^{-1}(x) $ and $u_c:=\phi_c^{-1}(x)$. Since $x\in K_a\cap K_c$ and $a\ne c$, Lemma~\ref{l1tls14} implies
that $q:=c-a\in\{\pm \e_1,\pm\e_2\}$. The more precise conclusion of that lemma gives
\[
x
=\phi_a\left(v_{1/2}+\frac q2\right)
=\phi_c\left(v_{1/2}-\frac q2\right).
\]
Consequently, $u_a=v_{1/2}+\frac q2, \quad u_c=v_{1/2}-\frac q2$. Thus $u_a,u_c\in P=\{\zero,\e_1,p_+,p_-\}$.

It follows from \eqref{eq:special-punctures} that both $K\setminus\{u_a\} $ and $K\setminus\{u_c\}$ are connected. Since $\phi_a$ and $\phi_c$ are homeomorphisms and $x=\phi_a(u_a)=\phi_c(u_c)$, we have
\begin{align*}
K_a\setminus\{x\}
&=\phi_a(K)\setminus\{\phi_a(u_a)\}
 =\phi_a\bigl(K\setminus\{u_a\}\bigr),\\
K_c\setminus\{x\}
&=\phi_c(K)\setminus\{\phi_c(u_c)\}
 =\phi_c\bigl(K\setminus\{u_c\}\bigr).
\end{align*}
Therefore $K_a\setminus\{x\}$ and $K_c\setminus\{x\}$ are  both connected.

Also
$R_{\{a,c\}}$ is connected because $a$ and $c$ are adjacent vertices of $G$. We next show that $K_a\setminus\{x\}$ meets $R_{\{a,c\}}$. Every vertex
of the half-plane grid $G$ has at least three neighbors. Since $c$ is
only one neighbor of $a$, we may choose a neighbor $a'\in E\setminus\{a,c\}$ of $a$. By Lemma~\ref{l1tls14}, the intersection $K_a\cap K_{a'}$
consists of exactly one point; denote it by $z_a$. Since
$a'\notin\{a,c\}$, we have $K_{a'}\subseteq R_{\{a,c\}}$, and therefore $z_a\in K_a\cap R_{\{a,c\}}$. Moreover, $z_a\ne x$. Indeed, if $z_a=x$, then $x\in K_a\cap K_c\cap K_{a'}$, so $x$ would belong to three distinct sets $K_b$, which was proved
impossible above. Hence $z_a\in \bigl(K_a\setminus\{x\}\bigr)\cap R_{\{a,c\}}$, and consequently $\bigl(K_a\setminus\{x\}\bigr)\cap R_{\{a,c\}} \ne\emptyset$.

Similarly, choose a neighbor $c'\in E\setminus\{a,c\}$ of $c$, and let $z_c$ be the unique point of $K_c\cap K_{c'}$. Since
$K_{c'}\subseteq R_{\{a,c\}}$, we have $z_c\in K_c\cap R_{\{a,c\}}$. Furthermore, $z_c\ne x$, because otherwise $x$ would belong to the three
distinct sets $K_a$, $K_c$, and $K_{c'}$. Thus $\bigl(K_c\setminus\{x\}\bigr)\cap R_{\{a,c\}} \ne\emptyset$.

Therefore the three connected sets $R_{\{a,c\}}$, $K_a\setminus\{x\}$, $K_c\setminus\{x\}$ have a connected union, since each of the latter two sets meets
$R_{\{a,c\}}$. Therefore
\[
K\setminus\{x\}
=R_{\{a,c\}}\cup(K_a\setminus\{x\})\cup(K_c\setminus\{x\})
\]
is connected.  This completes the induction and proves that $K$ has no
cut point.
\end{proof}

\begin{theorem}\label{t:jordan-complement-J2}
Every bounded connected component of
$\R^2\setminus\overline J_2$ is a Jordan domain.
\end{theorem}

\begin{proof}
By Theorem~\ref{t1tls18}, $\overline J_2$ is a nondegenerate locally
connected continuum, and Lemma~\ref{l:nocut-J2} shows that it has no cut
point.  The conclusion therefore follows by the planar conclusion of the
Moore--Whyburn theorem, Theorem~\ref{t:moore-whyburn}.
\end{proof}

\begin{corollary}\label{cor:planar}
The components of $S^2\setminus \overline J_2$ are countably infinite in number.
In particular, $\R^2\setminus \overline J_2$ has countably infinitely many
bounded components, in addition to its unique unbounded component.
\end{corollary}
\begin{proof}
Put $K:=\overline J_2$. By Theorem~\ref{t1tls23}(1),
$\operatorname{TD}(K)=1$, so $K$ has empty interior in $\R^2$.
Indeed, otherwise $K$ would contain an open Euclidean disk, whose
TD is two, contradicting monotonicity of $\operatorname{TD}$.

By Theorem~\ref{t:piecewise-analytic-jordan-curves}, there are
Jordan curves $\Gamma_m\subseteq K$ with
$r_m:=\operatorname{diam}\Gamma_m\to0$.
For each $m$, choose $p_m\in\Gamma_m$, and let $V_m$ be the bounded
component of $\R^2\setminus\Gamma_m$. Since
$\Gamma_m\subseteq\overline B(p_m,r_m)$, we have
$V_m\subseteq\overline B(p_m,r_m)$. Indeed, the exterior of this
disk is connected and unbounded, so it belongs to the unbounded
component of $\R^2\setminus\Gamma_m$. Consequently,
$\operatorname{diam}V_m\leq2r_m$.

The set $V_m$ is nonempty and open, and $K$ has empty interior,
so choose $z_m\in V_m\setminus K$. Let $U_m$ be the component of
$\R^2\setminus K$ containing $z_m$. Because $\Gamma_m\subseteq K$,
the Jordan curve theorem gives $U_m\subseteq V_m$. Each $U_m$ is
nonempty and open, and therefore
\[
0<\operatorname{diam}U_m\leq2r_m\longrightarrow0.
\]
If there were only finitely many bounded components, their diameters
would have a positive minimum, contradicting this estimate.
Thus there are infinitely many bounded components.

Every component of the open set $\R^2\setminus K$ is open and
contains a point of $\mathbb Q^2$. Distinct components are disjoint,
so there are at most countably many components.
Since $K$ is compact, the exterior of a sufficiently large disk is
connected and disjoint from $K$. Every unbounded component meets
this exterior, so there is exactly one unbounded component.
Adding $\infty$ to that component gives the corresponding component
of $S^2\setminus K$, while the bounded components remain unchanged.
This proves both assertions.
\end{proof}

\subsection{Geometry of the complementary domains}\label{subsec:complementary-domain-geometry}

Throughout the remainder of this section, write
\[
K:=\overline J_2,\qquad B:=X_2,\qquad E:=\N\times\Z,\qquad
p_\pm:=\left(\frac12,\pm\frac12\right).
\]
Let $U_\infty$ be the unbounded component of $\R^2\setminus K$,
and put
\[
\Gamma:=\partial U_\infty,\qquad
D:=\R^2\setminus U_\infty,\qquad
D_b:=\phi_b(D),\qquad
\mathcal P:=\{0\}\cup\bigcup_{b\in E}D_b.
\]
Thus $D$ is obtained from $K$ by filling in its bounded complementary
components. In particular,
\begin{equation}\label{eq:ksubsetd}
K\subseteq D.
\end{equation}

\begin{figure}[htbp]
\centering
\begin{minipage}[t]{0.48\linewidth}
\centering
\begin{tikzpicture}[x=2.25cm,y=2.25cm,font=\scriptsize,
  line join=round,line cap=round]
\foreach \x in {0,1,2}
  \draw[gray!40,dashed,thin] (\x,-.5) -- (\x,1.5);
\foreach \y in {-.5,.5,1.5}
  \draw[gray!40,dashed,thin] (0,\y) -- (2,\y);
\foreach \u/\v in {0/0,1/0,1/1,0/1}{
  \filldraw[fill=TSblue!7,draw=gray!65,line width=.45pt]
  ({.5+\u},\v) circle[radius=.5];
}
\filldraw[fill=TSgold!50,draw=TSblue,line width=1pt]
(.5,.5) arc[start angle=90,end angle=0,radius=.5]
arc[start angle=180,end angle=90,radius=.5]
arc[start angle=270,end angle=180,radius=.5]
arc[start angle=0,end angle=-90,radius=.5] -- cycle;
\foreach \p in {(.5,.5),(1,0),(1.5,.5),(1,1)}
  \fill \p circle[radius=.018];
\node at (.5,-.12) {$B+b$};
\node at (1.5,-.12) {$B+b+\e_1$};
\node at (.5,1.12) {$B+b+\e_2$};
\node[align=center] at (1.5,1.12) {$B+b$\\$+\e_1+\e_2$};
\node at (1,.5) {$V_B$};
\node[font=\small] at (1,-.76) {(a) Tangent disks};
\end{tikzpicture}
\end{minipage}\hfill
\begin{minipage}[t]{0.48\linewidth}
\centering
\begin{tikzpicture}[x=2.25cm,y=2.25cm,font=\scriptsize,
  line join=round,line cap=round]
\foreach \x in {0,1,2}
  \draw[gray!40,dashed,thin] (\x,-.5) -- (\x,1.5);
\foreach \y in {-.5,.5,1.5}
  \draw[gray!40,dashed,thin] (0,\y) -- (2,\y);
\foreach \u/\v in {0/0,1/0,1/1,0/1}{
  \begin{scope}[shift={(\u,\v)}]
  \filldraw[fill=TSblue!7,draw=gray!65,line width=.45pt]
  \TSdomainpath;
  \end{scope}
}
\begin{scope}[shift={(-1,0)}]
\filldraw[fill=TSgold!50,draw=TSblue,line width=1pt]
(1.50000,0.50000) -- (1.56410,0.48718) -- (1.56660,0.48405) -- (1.56604,0.48113) -- (1.57046,0.48369) --
(1.57482,0.48175) -- (1.57606,0.47880) -- (1.57450,0.47785) -- (1.57500,0.47500) -- (1.57801,0.47548) --
(1.57825,0.47745) -- (1.58011,0.47790) -- (1.58462,0.47692) -- (1.58824,0.47059) -- (1.58595,0.46950) --
(1.58621,0.46552) -- (1.59044,0.46570) -- (1.59108,0.46840) -- (1.59293,0.46750) -- (1.59527,0.46864) --
(1.60000,0.46667) -- (1.60294,0.46324) -- (1.60396,0.46040) -- (1.60258,0.45911) -- (1.60406,0.45685) --
(1.60054,0.45576) -- (1.60000,0.45000) -- (1.60615,0.44923) -- (1.60773,0.45304) -- (1.61026,0.45128) --
(1.61176,0.45294) -- (1.61746,0.45087) -- (1.62325,0.44469) -- (1.62472,0.44045) -- (1.62353,0.43922) --
(1.62500,0.43750) -- (1.62247,0.43596) -- (1.62400,0.43200) -- (1.61826,0.43154) -- (1.61538,0.42308) --
(1.62439,0.41951) -- (1.62832,0.42478) -- (1.63158,0.42105) -- (1.63462,0.42308) -- (1.63590,0.42051) --
(1.63798,0.42136) -- (1.64706,0.41176) -- (1.64956,0.40465) -- (1.65000,0.40000) -- (1.64849,0.39885) --
(1.64981,0.39689) -- (1.64719,0.39551) -- (1.64865,0.39189) -- (1.64368,0.39080) -- (1.64384,0.38356) --
(1.63448,0.38621) -- (1.62500,0.37500) -- (1.63636,0.36364) -- (1.64615,0.36923) -- (1.64878,0.36098) --
(1.65517,0.36207) -- (1.65538,0.35692) -- (1.65946,0.35676) -- (1.65904,0.35343) -- (1.66176,0.35294) --
(1.66122,0.35067) -- (1.66313,0.35013) -- (1.66260,0.34850) -- (1.66459,0.34633) -- (1.66667,0.33333) --
(1.66422,0.31927) -- (1.66174,0.31678) -- (1.66230,0.31475) -- (1.65989,0.31423) -- (1.66038,0.31132) --
(1.65684,0.31099) -- (1.65693,0.30657) -- (1.65145,0.30705) -- (1.65000,0.30000) -- (1.64138,0.30345) --
(1.63415,0.29268) -- (1.62353,0.30588) -- (1.60000,0.30000) -- (1.60274,0.27397) -- (1.62162,0.27027) --
(1.61538,0.25641) -- (1.62500,0.25000) -- (1.61878,0.24309) -- (1.62376,0.23762) -- (1.61887,0.23396) --
(1.62162,0.22973) -- (1.61789,0.22764) -- (1.61951,0.22439) -- (1.61663,0.22312) -- (1.61765,0.22059) --
(1.61538,0.21978) -- (1.61605,0.21777) -- (1.60000,0.20000) -- (1.62139,0.21098) -- (1.62321,0.20986) --
(1.62454,0.21190) -- (1.62680,0.21031) -- (1.62871,0.21287) -- (1.63158,0.21053) -- (1.63448,0.21379) --
(1.63813,0.21012) -- (1.64286,0.21429) -- (1.64740,0.20809) -- (1.65574,0.21311) -- (1.66055,0.20183) --
(1.67647,0.20588) -- (1.67692,0.18462) -- (1.70588,0.17647) -- (1.71622,0.20270) -- (1.70270,0.21622) --
(1.71538,0.22308) -- (1.71233,0.23288) -- (1.72018,0.23394) -- (1.72000,0.24000) -- (1.72485,0.23964) --
(1.72539,0.24352) -- (1.72857,0.24286) -- (1.72924,0.24549) -- (1.73145,0.24481) -- (1.73210,0.24668) --
(1.75000,0.25000) -- (1.76481,0.24776) -- (1.76735,0.24550) -- (1.76923,0.24615) -- (1.76990,0.24394) --
(1.77253,0.24464) -- (1.77317,0.24146) -- (1.77707,0.24204) -- (1.77737,0.23723) -- (1.78351,0.23711) --
(1.78235,0.22941) -- (1.79245,0.22642) -- (1.78571,0.21429) -- (1.80000,0.20000) -- (1.81416,0.21239) --
(1.81034,0.22414) -- (1.81951,0.22439) -- (1.82051,0.23077) -- (1.82521,0.22923) -- (1.82673,0.23267) --
(1.82936,0.23119) -- (1.83067,0.23323) -- (1.83228,0.23203) -- (1.83666,0.23317) -- (1.84615,0.23077) --
(1.85632,0.22414) -- (1.85758,0.22052) -- (1.86000,0.22000) -- (1.85912,0.21709) -- (1.86275,0.21569) --
(1.86038,0.21132) -- (1.86585,0.20732) -- (1.85906,0.20134) -- (1.86486,0.18919) -- (1.87647,0.19412) --
(1.87640,0.20225) -- (1.88217,0.20064) -- (1.88398,0.20442) -- (1.88662,0.20260) -- (1.88818,0.20447) --
(1.90000,0.20000) -- (1.90542,0.19420) -- (1.90716,0.19098) -- (1.90615,0.18923) -- (1.90830,0.18777) --
(1.90609,0.18528) -- (1.90909,0.18182) -- (1.90367,0.17890) -- (1.90566,0.16981) -- (1.91429,0.17143) --
(1.91538,0.17692) -- (1.91904,0.17505) -- (1.92075,0.17736) -- (1.92229,0.17580) -- (1.92358,0.17686) --
(1.92762,0.17514) -- (1.93350,0.16904) -- (1.93538,0.16308) -- (1.93357,0.16158) -- (1.93529,0.15882) --
(1.93115,0.15738) -- (1.93151,0.15068) -- (1.93787,0.15089) -- (1.93923,0.15470) -- (1.94164,0.15300) --
(1.94309,0.15447) -- (1.94692,0.15287) -- (1.95000,0.15000) -- (1.95225,0.14461) -- (1.95093,0.14191) --
(1.95197,0.13974) -- (1.94878,0.13902) -- (1.94845,0.13402) -- (1.95323,0.13363) -- (1.95455,0.13636) --
(1.95621,0.13491) -- (1.95882,0.13529) -- (1.96226,0.13208) -- (1.96360,0.12652) -- (1.96244,0.12589) --
(1.96309,0.12416) -- (1.96060,0.12383) -- (1.96000,0.12000) -- (1.96367,0.11938) -- (1.96486,0.12141) --
(1.97059,0.11765) -- (2.00000,0.00000) -- (2.01538,0.12308) -- (2.02027,0.12838) -- (2.02202,0.12661) --
(2.02564,0.12821) -- (2.02400,0.13200) -- (2.02135,0.13167) -- (2.01980,0.13531) -- (2.02190,0.14355) --
(2.02667,0.14667) -- (2.02885,0.14423) -- (2.03371,0.14607) -- (2.03183,0.15119) -- (2.02830,0.15094) --
(2.02869,0.15352) -- (2.02689,0.15403) -- (2.02703,0.16216) -- (2.03082,0.16781) -- (2.03264,0.16914) --
(2.03466,0.16811) -- (2.03659,0.17073) -- (2.03934,0.16721) -- (2.04615,0.16923) -- (2.04412,0.17647) --
(2.03922,0.17647) -- (2.04000,0.18000) -- (2.03754,0.18089) -- (2.03846,0.18269) -- (2.03711,0.18351) --
(2.03846,0.19231) -- (2.04293,0.19873) -- (2.04624,0.19942) -- (2.04721,0.20172) -- (2.05000,0.20000) --
(2.05310,0.20354) -- (2.05660,0.19811) -- (2.06667,0.20000) -- (2.06486,0.21081) -- (2.05769,0.21154) --
(2.05935,0.21662) -- (2.05584,0.21827) -- (2.05745,0.22083) -- (2.05556,0.22222) -- (2.05680,0.22367) --
(2.05588,0.22647) -- (2.05882,0.23529) -- (2.06322,0.24138) -- (2.06667,0.24444) -- (2.06847,0.24394) --
(2.06923,0.24615) -- (2.07191,0.24494) -- (2.07383,0.24832) -- (2.07782,0.24514) -- (2.08333,0.25000) --
(2.08759,0.24088) -- (2.10345,0.24138) -- (2.10345,0.25862) -- (2.09231,0.26154) -- (2.09615,0.26923) --
(2.09091,0.27273) -- (2.09412,0.27647) -- (2.09137,0.27919) -- (2.09375,0.28125) -- (2.09215,0.28328) --
(2.09392,0.28453) -- (2.09291,0.28606) -- (2.09426,0.28689) -- (2.09415,0.28959) -- (2.10000,0.30000) --
(2.10909,0.30909) -- (2.11220,0.30976) -- (2.11276,0.31157) -- (2.11486,0.31081) -- (2.11588,0.31330) --
(2.11881,0.31188) -- (2.12081,0.31544) -- (2.12500,0.31250) -- (2.12941,0.31765) -- (2.13514,0.31081) --
(2.14634,0.31707) -- (2.15000,0.30000) -- (2.17647,0.29412) -- (2.18462,0.32308) -- (2.16667,0.33333) --
(2.17699,0.34513) -- (2.16923,0.35385) -- (2.17680,0.35912) -- (2.17308,0.36538) -- (2.17844,0.36803) --
(2.17647,0.37255) -- (2.18037,0.37401) -- (2.17925,0.37736) -- (2.18218,0.37822) -- (2.18149,0.38078) --
(2.18377,0.38132) -- (2.18333,0.38333) -- (2.20000,0.40000) -- (2.22297,0.41216) -- (2.22514,0.41088) --
(2.22667,0.41333) -- (2.22943,0.41147) -- (2.23171,0.41463) -- (2.23529,0.41176) -- (2.23894,0.41593) --
(2.24365,0.41117) -- (2.25000,0.41667) -- (2.25600,0.40800) -- (2.26829,0.41463) -- (2.27397,0.39726) --
(2.30000,0.40000) -- (2.29268,0.36585) -- (2.33333,0.33333) -- (2.37500,0.37500) -- (2.35294,0.41176) --
(2.38462,0.42308) -- (2.37931,0.44828) -- (2.40000,0.45000) -- (2.40000,0.46667) -- (2.41379,0.46552) --
(2.41538,0.47692) -- (2.42500,0.47500) -- (2.42697,0.48315) -- (2.43396,0.48113) -- (2.43590,0.48718) --
(2.44118,0.48529) -- (2.44295,0.48993) -- (2.50000,0.50000) -- (2.44295,0.51007) -- (2.44118,0.51471) --
(2.43590,0.51282) -- (2.43396,0.51887) -- (2.42697,0.51685) -- (2.42500,0.52500) -- (2.41538,0.52308) --
(2.41379,0.53448) -- (2.40000,0.53333) -- (2.40000,0.55000) -- (2.37931,0.55172) -- (2.38462,0.57692) --
(2.35294,0.58824) -- (2.37500,0.62500) -- (2.33333,0.66667) -- (2.29268,0.63415) -- (2.30000,0.60000) --
(2.27397,0.60274) -- (2.26829,0.58537) -- (2.25600,0.59200) -- (2.25000,0.58333) -- (2.24365,0.58883) --
(2.23894,0.58407) -- (2.23529,0.58824) -- (2.23171,0.58537) -- (2.22943,0.58853) -- (2.22667,0.58667) --
(2.22514,0.58912) -- (2.22297,0.58784) -- (2.20000,0.60000) -- (2.18333,0.61667) -- (2.18377,0.61868) --
(2.18149,0.61922) -- (2.18218,0.62178) -- (2.17925,0.62264) -- (2.18037,0.62599) -- (2.17647,0.62745) --
(2.17844,0.63197) -- (2.17308,0.63462) -- (2.17680,0.64088) -- (2.16923,0.64615) -- (2.17699,0.65487) --
(2.16667,0.66667) -- (2.18462,0.67692) -- (2.17647,0.70588) -- (2.15000,0.70000) -- (2.14634,0.68293) --
(2.13514,0.68919) -- (2.12941,0.68235) -- (2.12500,0.68750) -- (2.12081,0.68456) -- (2.11881,0.68812) --
(2.11588,0.68670) -- (2.11486,0.68919) -- (2.11276,0.68843) -- (2.11220,0.69024) -- (2.10909,0.69091) --
(2.10000,0.70000) -- (2.09415,0.71041) -- (2.09426,0.71311) -- (2.09291,0.71394) -- (2.09392,0.71547) --
(2.09215,0.71672) -- (2.09375,0.71875) -- (2.09137,0.72081) -- (2.09412,0.72353) -- (2.09091,0.72727) --
(2.09615,0.73077) -- (2.09231,0.73846) -- (2.10345,0.74138) -- (2.10345,0.75862) -- (2.08759,0.75912) --
(2.08333,0.75000) -- (2.07782,0.75486) -- (2.07383,0.75168) -- (2.07191,0.75506) -- (2.06923,0.75385) --
(2.06847,0.75606) -- (2.06667,0.75556) -- (2.06322,0.75862) -- (2.05882,0.76471) -- (2.05588,0.77353) --
(2.05680,0.77633) -- (2.05556,0.77778) -- (2.05745,0.77917) -- (2.05584,0.78173) -- (2.05935,0.78338) --
(2.05769,0.78846) -- (2.06486,0.78919) -- (2.06667,0.80000) -- (2.05660,0.80189) -- (2.05310,0.79646) --
(2.05000,0.80000) -- (2.04721,0.79828) -- (2.04624,0.80058) -- (2.04293,0.80127) -- (2.03846,0.80769) --
(2.03711,0.81649) -- (2.03846,0.81731) -- (2.03754,0.81911) -- (2.04000,0.82000) -- (2.03922,0.82353) --
(2.04412,0.82353) -- (2.04615,0.83077) -- (2.03934,0.83279) -- (2.03659,0.82927) -- (2.03466,0.83189) --
(2.03264,0.83086) -- (2.03082,0.83219) -- (2.02703,0.83784) -- (2.02689,0.84597) -- (2.02869,0.84648) --
(2.02830,0.84906) -- (2.03183,0.84881) -- (2.03371,0.85393) -- (2.02885,0.85577) -- (2.02667,0.85333) --
(2.02190,0.85645) -- (2.01980,0.86469) -- (2.02135,0.86833) -- (2.02400,0.86800) -- (2.02564,0.87179) --
(2.02202,0.87339) -- (2.02027,0.87162) -- (2.01538,0.87692) -- (2.00000,1.00000) -- (1.97059,0.88235) --
(1.96486,0.87859) -- (1.96367,0.88062) -- (1.96000,0.88000) -- (1.96060,0.87617) -- (1.96309,0.87584) --
(1.96244,0.87411) -- (1.96360,0.87348) -- (1.96226,0.86792) -- (1.95882,0.86471) -- (1.95621,0.86509) --
(1.95455,0.86364) -- (1.95323,0.86637) -- (1.94845,0.86598) -- (1.94878,0.86098) -- (1.95197,0.86026) --
(1.95093,0.85809) -- (1.95225,0.85539) -- (1.95000,0.85000) -- (1.94692,0.84713) -- (1.94309,0.84553) --
(1.94164,0.84700) -- (1.93923,0.84530) -- (1.93787,0.84911) -- (1.93151,0.84932) -- (1.93115,0.84262) --
(1.93529,0.84118) -- (1.93357,0.83842) -- (1.93538,0.83692) -- (1.93350,0.83096) -- (1.92762,0.82486) --
(1.92358,0.82314) -- (1.92229,0.82420) -- (1.92075,0.82264) -- (1.91904,0.82495) -- (1.91538,0.82308) --
(1.91429,0.82857) -- (1.90566,0.83019) -- (1.90367,0.82110) -- (1.90909,0.81818) -- (1.90609,0.81472) --
(1.90830,0.81223) -- (1.90615,0.81077) -- (1.90716,0.80902) -- (1.90542,0.80580) -- (1.90000,0.80000) --
(1.88818,0.79553) -- (1.88662,0.79740) -- (1.88398,0.79558) -- (1.88217,0.79936) -- (1.87640,0.79775) --
(1.87647,0.80588) -- (1.86486,0.81081) -- (1.85906,0.79866) -- (1.86585,0.79268) -- (1.86038,0.78868) --
(1.86275,0.78431) -- (1.85912,0.78291) -- (1.86000,0.78000) -- (1.85758,0.77948) -- (1.85632,0.77586) --
(1.84615,0.76923) -- (1.83666,0.76683) -- (1.83228,0.76797) -- (1.83067,0.76677) -- (1.82936,0.76881) --
(1.82673,0.76733) -- (1.82521,0.77077) -- (1.82051,0.76923) -- (1.81951,0.77561) -- (1.81034,0.77586) --
(1.81416,0.78761) -- (1.80000,0.80000) -- (1.78571,0.78571) -- (1.79245,0.77358) -- (1.78235,0.77059) --
(1.78351,0.76289) -- (1.77737,0.76277) -- (1.77707,0.75796) -- (1.77317,0.75854) -- (1.77253,0.75536) --
(1.76990,0.75606) -- (1.76923,0.75385) -- (1.76735,0.75450) -- (1.76481,0.75224) -- (1.75000,0.75000) --
(1.73210,0.75332) -- (1.73145,0.75519) -- (1.72924,0.75451) -- (1.72857,0.75714) -- (1.72539,0.75648) --
(1.72485,0.76036) -- (1.72000,0.76000) -- (1.72018,0.76606) -- (1.71233,0.76712) -- (1.71538,0.77692) --
(1.70270,0.78378) -- (1.71622,0.79730) -- (1.70588,0.82353) -- (1.67692,0.81538) -- (1.67647,0.79412) --
(1.66055,0.79817) -- (1.65574,0.78689) -- (1.64740,0.79191) -- (1.64286,0.78571) -- (1.63813,0.78988) --
(1.63448,0.78621) -- (1.63158,0.78947) -- (1.62871,0.78713) -- (1.62680,0.78969) -- (1.62454,0.78810) --
(1.62321,0.79014) -- (1.62139,0.78902) -- (1.60000,0.80000) -- (1.61605,0.78223) -- (1.61538,0.78022) --
(1.61765,0.77941) -- (1.61663,0.77688) -- (1.61951,0.77561) -- (1.61789,0.77236) -- (1.62162,0.77027) --
(1.61887,0.76604) -- (1.62376,0.76238) -- (1.61878,0.75691) -- (1.62500,0.75000) -- (1.61538,0.74359) --
(1.62162,0.72973) -- (1.60274,0.72603) -- (1.60000,0.70000) -- (1.62353,0.69412) -- (1.63415,0.70732) --
(1.64138,0.69655) -- (1.65000,0.70000) -- (1.65145,0.69295) -- (1.65693,0.69343) -- (1.65684,0.68901) --
(1.66038,0.68868) -- (1.65989,0.68577) -- (1.66230,0.68525) -- (1.66174,0.68322) -- (1.66422,0.68073) --
(1.66667,0.66667) -- (1.66459,0.65367) -- (1.66260,0.65150) -- (1.66313,0.64987) -- (1.66122,0.64933) --
(1.66176,0.64706) -- (1.65904,0.64657) -- (1.65946,0.64324) -- (1.65538,0.64308) -- (1.65517,0.63793) --
(1.64878,0.63902) -- (1.64615,0.63077) -- (1.63636,0.63636) -- (1.62500,0.62500) -- (1.63448,0.61379) --
(1.64384,0.61644) -- (1.64368,0.60920) -- (1.64865,0.60811) -- (1.64719,0.60449) -- (1.64981,0.60311) --
(1.64849,0.60115) -- (1.65000,0.60000) -- (1.64956,0.59535) -- (1.64706,0.58824) -- (1.63798,0.57864) --
(1.63590,0.57949) -- (1.63462,0.57692) -- (1.63158,0.57895) -- (1.62832,0.57522) -- (1.62439,0.58049) --
(1.61538,0.57692) -- (1.61826,0.56846) -- (1.62400,0.56800) -- (1.62247,0.56404) -- (1.62500,0.56250) --
(1.62353,0.56078) -- (1.62472,0.55955) -- (1.62325,0.55531) -- (1.61746,0.54913) -- (1.61176,0.54706) --
(1.61026,0.54872) -- (1.60773,0.54696) -- (1.60615,0.55077) -- (1.60000,0.55000) -- (1.60054,0.54424) --
(1.60406,0.54315) -- (1.60258,0.54089) -- (1.60396,0.53960) -- (1.60294,0.53676) -- (1.60000,0.53333) --
(1.59527,0.53136) -- (1.59293,0.53250) -- (1.59108,0.53160) -- (1.59044,0.53430) -- (1.58621,0.53448) --
(1.58595,0.53050) -- (1.58824,0.52941) -- (1.58462,0.52308) -- (1.58011,0.52210) -- (1.57825,0.52255) --
(1.57801,0.52452) -- (1.57500,0.52500) -- (1.57450,0.52215) -- (1.57606,0.52120) -- (1.57482,0.51825) --
(1.57046,0.51631) -- (1.56604,0.51887) -- (1.56660,0.51595) -- (1.56410,0.51282) -- (1.50000,0.50000) -- cycle;
\end{scope}
\foreach \p in {(.5,.5),(1,0),(1.5,.5),(1,1)}
  \fill \p circle[radius=.018];
\node at (.5,-.12) {$Q+b$};
\node at (1.5,-.12) {$Q+b+\e_1$};
\node at (.5,1.12) {$Q+b+\e_2$};
\node[align=center] at (1.5,1.12) {$Q+b$\\$+\e_1+\e_2$};
\node at (1,.5) {$V_Q$};
\node[font=\small] at (1,-.76) {(b) Deformed Jordan domains};
\end{tikzpicture}
\end{minipage}
\caption{The packing in Lemma~\ref{l:grid-packing}. Each bounded gap
is surrounded by four translates, and its boundary consists of one arc
from each. The dashed lines are tile boundaries. The homeomorphism
$\widetilde H$ fixes these boundaries and maps the round packing in
(a) to the packing in (b), preserving the four marked contacts.
The outline of $Q$ is illustrative.}
\label{fig:packing-comparison}
\end{figure}
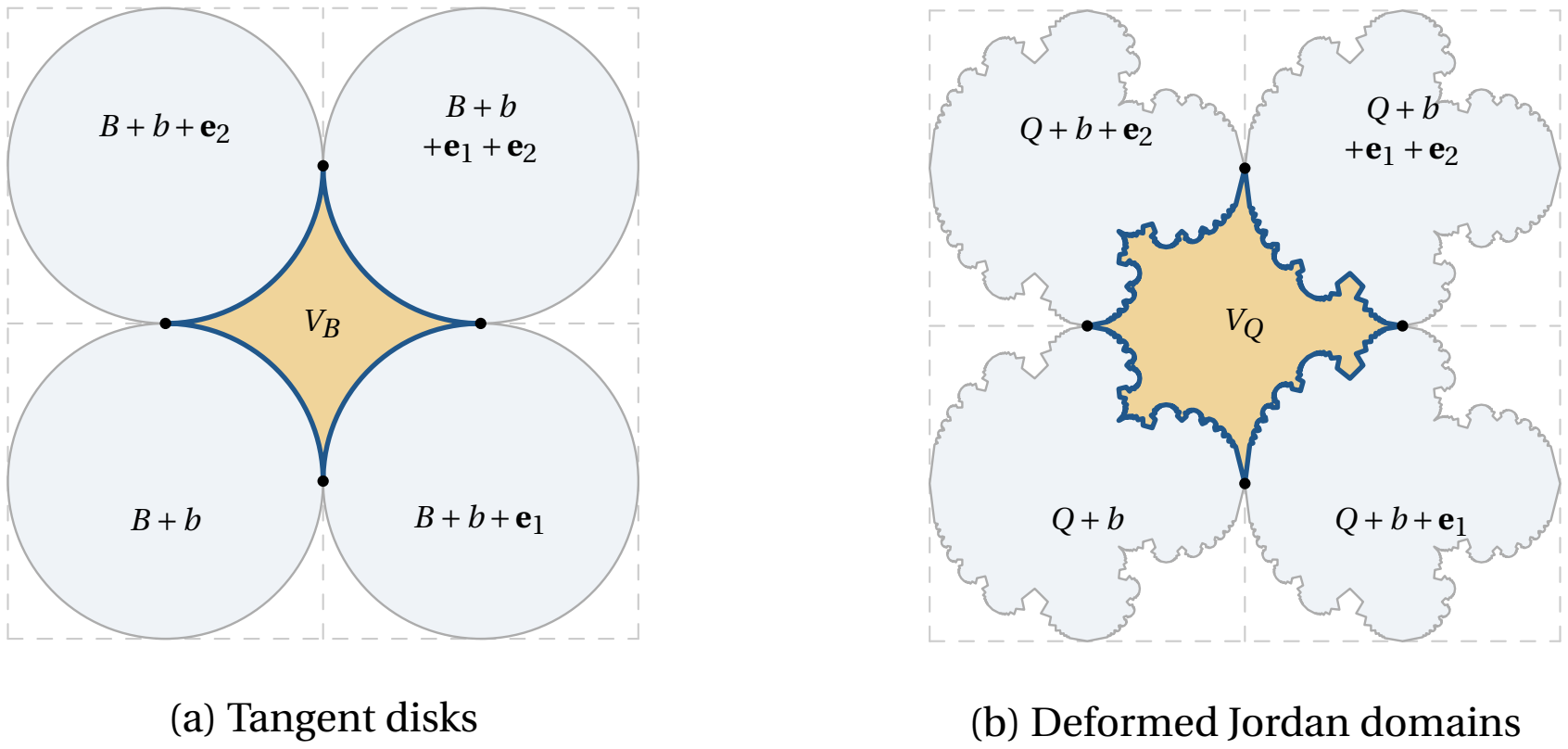

\begin{figure}[htbp]
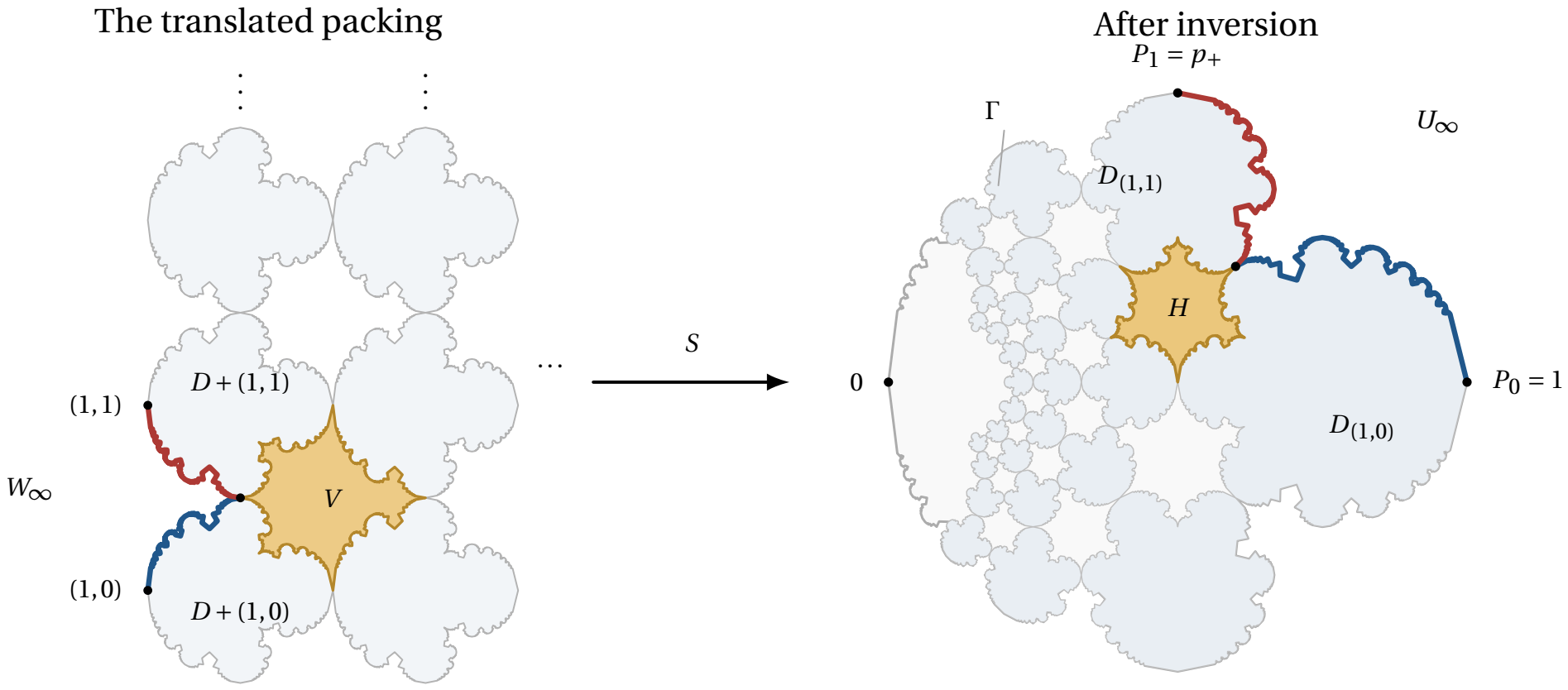

\centering
\resizebox{\linewidth}{!}{%
%
}
\caption{Inversion changes $D+b$ into $D_b=\phi_b(D)$.
The two colored arcs on the left form $L_0$ and map to the two
colored arcs of $\Gamma$ joining $1$ to $p_+$; see
\eqref{eq:inverted-Ln}. The bounded gap $V$ maps to the base
interstice $H=S(V)$, whereas the unbounded component $W_\infty$
maps to $U_\infty\cup\{\infty\}$. Only finitely many domains
are displayed. The outlines of $D$ and its images are polygonal
approximations based on \eqref{eq:outer-arc-recursion}; the marked
contact points are exact.}
\label{fig:packing-inversion}
\end{figure}

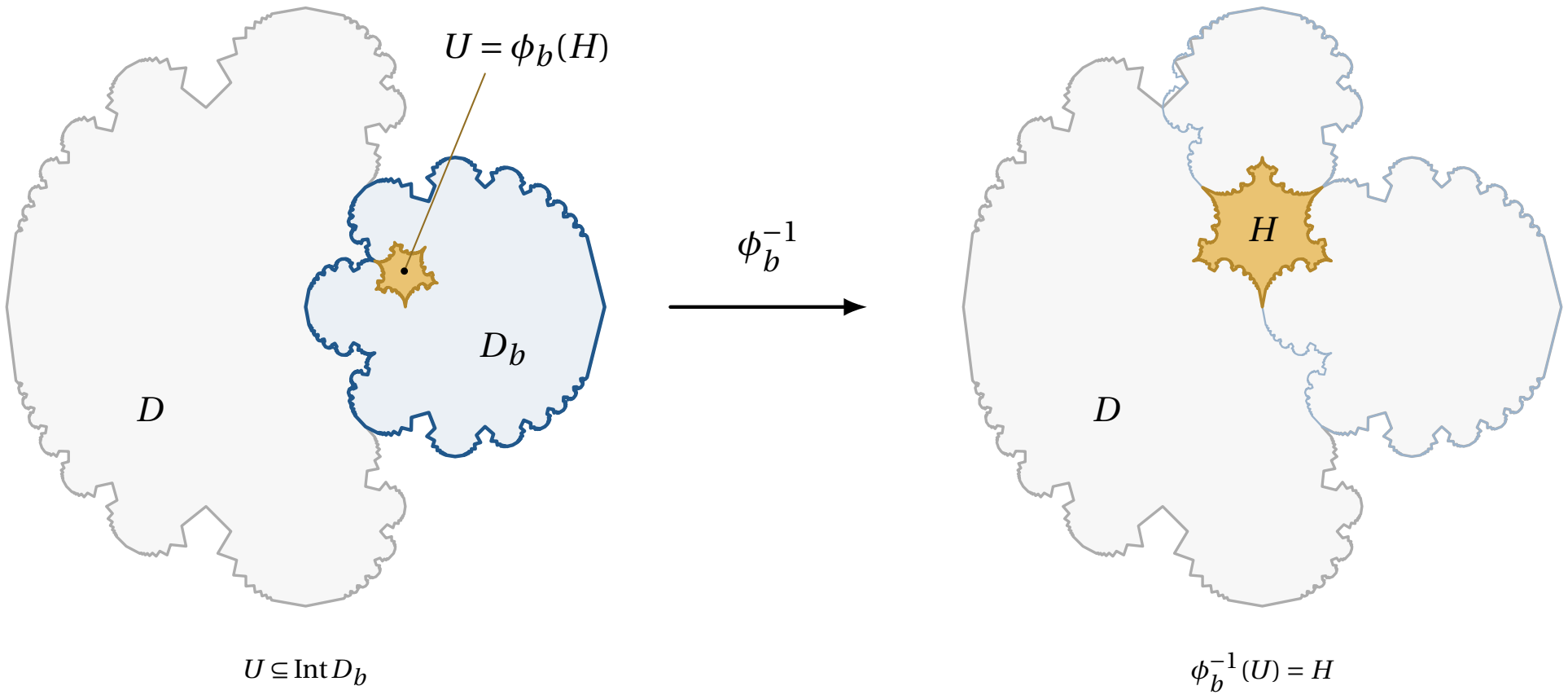
\begin{figure}[htbp]
\centering
\resizebox{\linewidth}{!}{%
\begin{tikzpicture}[font=\small,line join=round,line cap=round,
  >={Latex[length=2mm]}]
\begin{scope}[x=5cm,y=5cm]
\filldraw[fill=gray!6,draw=gray!65,line width=.65pt] \TSdomainpath;
\filldraw[fill=TSblue!9,draw=TSblue,line width=.85pt]
\TSimageonezeropath;
\filldraw[fill=TSgold!70,draw=TSgold!80!black,line width=.7pt]
\TSimagegappath;
\node at (.24,-.17) {$D$};
\node at (.83,-.07) {$D_b$};
\node at (.87,.43) {$U=\phi_b(H)$};
\draw[TSgold!65!black,thin] (.80,.39) -- (.665,.06);
\fill (.665,.06) circle[radius=.006];
\node[font=\scriptsize] at (.5,-.61) {$U\subseteq\Int D_b$};
\end{scope}
\draw[->,line width=.85pt] (5.55,0) -- (7.2,0)
  node[midway,above=5pt] {$\phi_b^{-1}$};
\begin{scope}[shift={(8cm,0)},x=5cm,y=5cm]
\filldraw[fill=gray!6,draw=gray!65,line width=.65pt] \TSdomainpath;
\draw[draw=TSblue!45,line width=.45pt] \TSimageonezeropath;
\draw[draw=TSblue!45,line width=.45pt] \TSimageoneonepath;
\filldraw[fill=TSgold!70,draw=TSgold!80!black,line width=.7pt]
\TSbasegappath;
\node at (.24,-.17) {$D$};
\node at (.5,.13) {$H$};
\node[font=\scriptsize] at (.5,-.61) {$\phi_b^{-1}(U)=H$};
\end{scope}
\end{tikzpicture}%
}
\caption{A one-step example of the reduction in
Theorem~\ref{l:boundary-packing-components}, with $b=(1,0)$.
Taking the preimage of the highlighted component $U$ produces
a base interstice $H$. In general, one repeats this step until a
base interstice is reached, obtaining $U=\phi_\omega(H)$ for a
finite word $\omega$. The outer outlines show the filled domain
$D$ in both panels; the arrow describes the map on the highlighted
component. Polygonal approximations are used as in
Figure~\ref{fig:packing-inversion}.}
\label{fig:component-pullback}
\end{figure}

The argument has four steps.
\begin{enumerate}
\item We first compare translates $Q+b$, where $Q$ is the closure of
a Jordan domain, with the packing of tangent disks $B+b$.
The gaps have the same arrangement; see
Figure~\ref{fig:packing-comparison} and Lemma~\ref{l:grid-packing}.
\item We show that $D$ is the closure of a Jordan domain and apply
this packing description with $Q=D$. The identity
$S(\phi_b(x))=x+b$ turns the family $\{D_b\}$ into the translated
packing $\{D+b\}$; see Figure~\ref{fig:packing-inversion}.
\item The boundary of the unbounded region in the translated packing
determines $\Gamma$ after inversion. Its two successive arcs between
$(1,n)$ and $(1,n+1)$ give the recursion for $F_+$ in
Lemma~\ref{l:outer-boundary-arcs}.
\item The bounded packing gaps become the components of
$D\setminus\mathcal P$, which we call base interstices.
Every other bounded complementary component lies inside one $D_b$.
Taking its preimage and repeating this argument eventually reaches
a base interstice, because the iterated domains shrink uniformly.
Thus every bounded component is $\phi_\omega(H)$ for a finite word
$\omega$ and a base interstice $H$; see
Figure~\ref{fig:component-pullback} and
Theorem~\ref{l:boundary-packing-components}.
\end{enumerate}

We begin with the packing statement used in the first step.

\begin{lemma}\label{l:grid-packing}
Let $B=X_2$, $p_\pm=(1/2,\pm1/2)$, $E=\N\times\mathbb Z$. Suppose that $Q\subseteq B$ is the closure of a Jordan domain
and that $0,p_+,1,p_-$ lie on $\partial Q$ in this cyclic order.
Let $L_+,R_+,R_-,L_-$ be the successive boundary arcs with
endpoints $(0,p_+)$, $(p_+,1)$, $(1,p_-)$, $(p_-,0)$, respectively. Put
\[
\mathcal Q=\bigcup_{b\in E}(Q+b),\qquad
v=(0,1).
\]

The bounded components of $\mathbb R^2\setminus\mathcal Q$
are Jordan domains, one for each $b\in E$, with boundaries
\begin{equation}\label{eq:grid-face-arcs}
(R_++b)\cup(L_++b+\e_1)
\cup(L_-+b+\e_1+v)\cup(R_-+b+v).
\end{equation}
There is exactly one unbounded component, whose boundary is
\begin{equation}\label{eq:grid-outer-arcs}
\bigcup_{n\in\mathbb Z}
\bigl((L_++(1,n))\cup(L_-+(1,n))\bigr).
\end{equation}
\end{lemma}

\begin{proof}
\emph{Changing the shape in one tile.}
Put $T=[0,1]\times[-1/2,1/2]$. Both $B$ and $Q$ meet $\partial T$ exactly at
$0,p_+,1,p_-$. We first construct a homeomorphism
$H:T\to T$ fixing $\partial T$ pointwise and mapping $B$ onto $Q$.

Choose a homeomorphism $f:\partial B\longrightarrow\partial Q$ fixing the four distinguished points and matching the successive
boundary arcs. By the Jordan--Schoenflies theorem
\cite[\S2(A), p.~860]{Cairns}, $f$ extends to a homeomorphism
from $B$ onto $Q$.

The four components of $T\setminus B$ are the corner regions
between $\partial B$ and $\partial T$. There are corresponding
corner regions for $Q$: each is bounded by an arc of $\partial Q$
and the portion of $\partial T$ joining its endpoints through
the corresponding corner of $T$. These boundaries are Jordan
curves, since $\partial Q$ meets $\partial T$ only at the four
distinguished points. Each successive arc of $\partial Q$ joins two points of
$\partial T$ and otherwise lies in $\Int T$.
By the Jordan curve theorem, it cuts off the region adjacent
to the corresponding corner of $T$. Applying this to the
four arcs gives four regions with disjoint interiors, with
$\Int Q$ as the remaining region. Consequently,
$T$ is the union of $Q$ and the closures of these four
corner regions.

Let $C_1,\ldots,C_4$ be the closures of the corner regions for
$B$, and let $D_1,\ldots,D_4$ be the corresponding closures
for $Q$. For each $j$, define $g_j:\partial C_j\longrightarrow\partial D_j$ setting $g_j=f$ on $\partial C_j\cap\partial B$ and
$g_j=\operatorname{id}$ on $\partial C_j\cap\partial T$.
These definitions agree at the two common endpoints, since
$f$ fixes the four distinguished points. Thus, $g_j$ is a
homeomorphism between Jordan curves.

By the Schoenflies theorem \cite[\S2(A), p.~860]{Cairns},
$g_j$ extends to a homeomorphism $H_j:C_j\to D_j$.
Let $H_0:B\to Q$ be the extension of $f$ constructed above.
The maps $H_0,H_1,\ldots,H_4$ agree wherever their domains
intersect, so they define a continuous bijection $H:T\to T$.
Since $T$ is compact, $H$ is a homeomorphism. By construction,
it fixes $\partial T$ pointwise and maps $B$ onto $Q$.

\medskip
\noindent
\emph{Extending the comparison to the packing.}
The translates $T+b$, $b\in E$, tile the half-plane
$\{x_1\geq1\}$. Define
\[
\widetilde H(x)=
\begin{cases}
b+H(x-b),&x\in T+b,\quad b\in E,\\
x,&x_1\leq1.
\end{cases}
\]
Since $H$ fixes $\partial T$, the definitions agree on tile
boundaries. This gives a homeomorphism of the plane, with
inverse obtained by using $H^{-1}$ in each tile. Moreover, $\widetilde H(B+b)=Q+b \quad(b\in E)$.

For the round packing $\bigcup_{b\in E}(B+b)$, the bounded
complementary components are exactly the gaps between the
four disks indexed by $b$, $b+\e_1$, $b+\e_1+v$, $b+v$, and there is one unbounded complementary component.
The homeomorphism $\widetilde H$ maps these components
bijectively onto the components of
$\mathbb R^2\setminus\mathcal Q$.

The bounded gap between $B+b$, $B+b+\e_1$, $B+b+\e_1+v$, and $B+b+v$
has four circular boundary arcs. By the choice of $f$, their
images under $\widetilde H$ are, respectively, $R_++b$, $L_++b+\e_1$, $L_-+b+\e_1+v$, $R_-+b+v$. Hence the image of this gap has the boundary given in
\eqref{eq:grid-face-arcs}.
Likewise, the boundary of the unbounded component maps onto
the union in \eqref{eq:grid-outer-arcs}.
\end{proof}

\begin{lemma}\label{l:outer-boundary-arcs}
\begin{enumerate}
\item[(1)]
The set $\Gamma$ is a Jordan curve, and $D\subseteq B$ consists
of $\Gamma$ and the bounded component of $\R^2\setminus\Gamma$.
The points $0,p_+,1,p_-$ occur in this cyclic order on $\Gamma$,
up to reversal.
\item[(2)]
Let $F_+$ be the subarc of $\Gamma$ from $0$ to $p_+$
containing neither $1$ nor $p_-$. Its reflection $F_-$ in
the first coordinate axis is the subarc from $p_-$ to $0$, and
\begin{equation}\label{eq:outer-arc-recursion}
F_+=\{0\}\cup\bigcup_{n=1}^{\infty}
\left(
\phi_{(1,n)}(F_+)\cup\phi_{(1,n+1)}(F_-)
\right).
\end{equation}
Furthermore,
\begin{equation}\label{eq:Fplus-location}
F_+\subseteq B\cap\{(x,y):y\geq0\},
\end{equation}
and the subarc of $\Gamma$ joining $1$ to $p_+$ and containing
neither $0$ nor $p_-$ is
\begin{equation}\label{eq:right-upper-arc}
\phi_{(1,0)}(F_+)\cup\phi_{(1,1)}(F_-).
\end{equation}

\end{enumerate}
\end{lemma}

\begin{proof}
(1) \emph{The filled domain and its marked points.}
By Theorem~\ref{t:moore-whyburn} and Lemma~\ref{l:nocut-J2},
$\Gamma$ is a Jordan curve. Let $V$ and $W$ be the bounded and unbounded connected components
of $\R^2\setminus\Gamma$, respectively. Since $U_\infty$ is
connected, unbounded, and disjoint from $\Gamma$, we have
$U_\infty\subseteq W$. The set $U_\infty$ is open relative to $W$.
It is also closed relative to $W$, since
\[
\overline{U_\infty}^{\,W}
=W\cap\overline{U_\infty}
=W\cap\bigl(U_\infty\cup\partial U_\infty\bigr)
=W\cap(U_\infty\cup\Gamma)
=U_\infty.
\]
As $W$ is connected and $U_\infty$ is nonempty, it follows that
$U_\infty=W$. Hence
\[
D=\R^2\setminus U_\infty
=\R^2\setminus W
=V\cup\Gamma
=\overline V.
\]
Finally, $\R^2\setminus B$ is connected, unbounded, and disjoint
from $K$, so $\R^2\setminus B\subseteq U_\infty$.
Taking complements gives $D\subseteq B$.

We next verify the boundary-point and cyclic-order conditions
needed to apply Lemma~\ref{l:grid-packing} with $Q=D$.
For $n\in\Z$, put $P_n=\phi_{(1,n)}(0)=\frac{(1,n)}{1+n^2}$. By \eqref{eq:*tls12a}, $0\in K$ and $\phi_{(1,n)}(K)\subseteq K$,
so $P_n\in K$. Moreover, $|P_n|^2=\frac1{1+n^2}=(P_n)_1$, so $P_n\in\partial B$. Every point $x\in K\cap\partial B$
belongs to $\Gamma$: every neighborhood of $x$ meets
$\R^2\setminus B\subseteq U_\infty$, whereas $x\notin U_\infty$.
Consequently, $0,P_n\in\Gamma$ for all $n\in\Z$. In particular, $P_0=1$, $P_1=p_+$, $P_{-1}=p_-$.

We claim that $0,p_+,1,p_-$ occur in this cyclic order on
$\Gamma$, up to reversal. Since $\Gamma$ is a Jordan curve
and $D$ consists of $\Gamma$ together with its bounded
interior, the Schoenflies theorem
\cite[\S2(A), p.~860]{Cairns} gives a homeomorphism
\[
h:\overline{\mathbb D}\longrightarrow D,
\qquad
h(\partial\mathbb D)=\Gamma,\qquad
h(\mathbb D)=\Int D.
\]
Indeed, choose a homeomorphism from $\partial\mathbb D$
onto $\Gamma$ and extend it to the plane by that theorem.
The extension maps the bounded component of
$\R^2\setminus\partial\mathbb D$ onto the bounded component
of $\R^2\setminus\Gamma$. Restricting it to
$\overline{\mathbb D}$ gives $h$.

Put $a=h^{-1}(0)$, $b=h^{-1}(1)$, $c=h^{-1}(p_+)$, $d=h^{-1}(p_-)$. These are four distinct points of $\partial\mathbb D$.
If the asserted cyclic order on $\Gamma$ were false, the
pairs $\{0,1\}$ and $\{p_+,p_-\}$ would not alternate on
$\Gamma$. Consequently, the pairs $\{a,b\}$ and $\{c,d\}$
would not alternate on $\partial\mathbb D$.

Thus $c$ and $d$ lie on the same component of
$\partial\mathbb D\setminus\{a,b\}$, and hence in the same
open half-plane bounded by the line through $a$ and $b$.
The straight segments $[a,b]$ and $[c,d]$ are therefore
disjoint. Their images $\alpha=h([a,b])$, $\beta=h([c,d])$ are disjoint simple arcs joining $0$ to $1$ and $p_+$ to
$p_-$, respectively. Their interiors lie in
$\Int D\subseteq\Int B$.

The arc $\alpha$ separates $\Int B$ into two
components: one bounded by $\alpha$ and the upper semicircle,
and the other bounded by $\alpha$ and the lower semicircle.
Since $p_+$ lies on the upper semicircle and $p_-$ on the lower
one, any arc joining them with its interior in
$\Int B$ must intersect $\alpha$.
In particular, $\beta$ intersects $\alpha$, a contradiction.

Therefore, $0,p_+,1,p_-$ have the asserted cyclic order on
$\Gamma$.

\medskip
\noindent
(2) \emph{The packing and inversion.}
We use the sets $D_b$ and $\mathcal P$ defined above.
For $b\in E$, the map $\phi_b$ is a homeomorphism on a neighborhood
of $D$, since its pole $-b$ lies outside $B$. Thus $D_b=\phi_b(D)$
is the closure of a Jordan domain and
\begin{equation}\label{eq:Db-boundary-in-K}
\partial D_b=\phi_b(\Gamma)\subseteq\phi_b(K)\subseteq K.
\end{equation}
Also $D_b\subseteq D$. Indeed, since by \eqref{eq:ksubsetd} $K \subset D$, \eqref{eq:Db-boundary-in-K} implies that the connected unbounded set
$U_\infty=\R^2\setminus D$ is disjoint from $\partial D_b$, so it lies
entirely on the unbounded side of that Jordan curve. Thus $U_\infty\cap D_b=\emptyset$, and consequently $D_b\subseteq\R^2\setminus U_\infty=D$.

Using that $D\subseteq B$ and \eqref{eq:fbzbound}, we obtain, for $|b|>1$,
\[
\sup_{x\in D_b}|x|
=\sup_{z\in D}|\phi_b(z)|
\leq\sup_{z\in B}|\phi_b(z)|
\leq\frac1{|b|-1}.
\]
Thus any sequence of points chosen from sets $D_b$ with
$|b|\to\infty$ converges to $0$. Since each $D_b$ is compact
and $0\in\mathcal P$, the set $\mathcal P$ is compact.
Since $K\subseteq D$, we have
$\phi_b(K)\subseteq\phi_b(D)=D_b$ for every $b\in E$.
Equation~\eqref{eq:*tls12a} therefore gives
\[
K=\{0\}\cup\bigcup_{b\in E}\phi_b(K)
\subseteq\{0\}\cup\bigcup_{b\in E}D_b
=\mathcal P.
\]
On the other hand, $0\in K\subseteq D$ and we have already
proved that $D_b\subseteq D$ for every $b\in E$.
Hence $\mathcal P\subseteq D$, and consequently $K\subseteq\mathcal P\subseteq D$.

Let $V_\infty$ be the unbounded component of
$\R^2\setminus\mathcal P$. Note that
\begin{equation}\label{eq:fill-P-is-D}
V_\infty=U_\infty=\R^2\setminus D.
\end{equation} 
To see this, first observe that since $K\subseteq\mathcal P$,
we have $V_\infty\subseteq\R^2\setminus K$. The set $V_\infty$ is connected and unbounded, so it lies
in the unbounded component $U_\infty$ of $\R^2\setminus K$.
Thus $V_\infty\subseteq U_\infty$. Conversely, $\mathcal P\subseteq D$ implies $U_\infty=\R^2\setminus D \subseteq\R^2\setminus\mathcal P$. Since $U_\infty$ is connected and unbounded, it lies in
$V_\infty$. 

Since $S\circ\phi_b(x)=x+b$, we have
\begin{equation}\label{eq:inverted-packing}
S(\mathcal P)=\{\infty\}\cup\bigcup_{b\in E}(D+b).
\end{equation}
By (1), $D\subseteq B$ is the closure of a Jordan domain,
and $0,p_+,1,p_-$ occur in this cyclic order on $\partial D$.
We may therefore apply Lemma~\ref{l:grid-packing} with $Q=D$.
Let $W_\infty$ be the unbounded connected component of $\R^2\setminus\bigcup_{b\in E}(D+b)$. Put $A=\bigcup_{b\in E}(D+b)$, and let $W_\infty$ be the unbounded component of
$\R^2\setminus A$. Since $A\subseteq\{x_1\geq1\}$,
the connected unbounded half-plane $\{x_1<1\}$ is contained
in $W_\infty$. In particular, $0\in W_\infty$.

Write $\widehat{\R^2}=\R^2\cup\{\infty\}$.
Equation~\eqref{eq:inverted-packing} gives $S(\mathcal P)=A\cup\{\infty\}$. Since $S$ is a bijection of $\widehat{\R^2}$ and
$S(\mathcal P)=A\cup\{\infty\}$, we have
\[
S\bigl(\widehat{\R^2}\setminus\mathcal P\bigr)
=\widehat{\R^2}\setminus S(\mathcal P)
=\widehat{\R^2}\setminus(A\cup\{\infty\})
=\R^2\setminus A.
\]
Since $S\circ S=\operatorname{id}$
we thus get $S(\R^2\setminus A) =\widehat{\R^2}\setminus\mathcal P$. Moreover, since $S$ is a homeomorphism of $\widehat{\R^2}$, it maps
connected components of $\widehat{\R^2}\setminus(A\cup\{\infty\}) =\R^2\setminus A$ onto connected components of
$\widehat{\R^2}\setminus\mathcal P$.
The component $W_\infty$ contains $0$, so its image is the
component containing $S(0)=\infty$.
By \eqref{eq:fill-P-is-D}, the unbounded component of
$\R^2\setminus\mathcal P$ is $U_\infty$. Hence $S(W_\infty)=U_\infty\cup\{\infty\}$. 
Since $W_\infty$ is unbounded and does not contain $\infty$, $\partial_{\widehat{\R^2}}W_\infty =\partial_{\R^2}W_\infty\cup\{\infty\}$. On the other hand, $D=\R^2\setminus U_\infty$ is compact,
so $\infty$ is an interior point of
$U_\infty\cup\{\infty\}$ on the sphere. Therefore
\[
\partial_{\widehat{\R^2}}
\bigl(U_\infty\cup\{\infty\}\bigr)
=\partial_{\R^2}U_\infty
=\Gamma.
\]
Consequently,
\[
\begin{aligned}
\Gamma
&=\partial_{\widehat{\R^2}}S(W_\infty)=S\bigl(\partial_{\widehat{\R^2}}W_\infty\bigr)=S\bigl(\partial_{\R^2}W_\infty\cup\{\infty\}\bigr).
\end{aligned}
\]
Since $S(\infty)=0$, we obtain
\begin{equation}\label{eq:Gamma-inverted-outer-boundary}
\Gamma=S\bigl(\partial_{\R^2}W_\infty\bigr)\cup\{0\}.
\end{equation}

\medskip
\noindent
\emph{The two outer arcs and their recursion.}
Let $\rho(x_1,x_2)=(x_1,-x_2)$ be reflection in the first
coordinate axis. For every $(m,n)\in E$ and $x\in B$,
\[
\rho\bigl(\phi_{(m,n)}(x)\bigr)
=\frac{\rho(x)+(m,-n)}{|\rho(x)+(m,-n)|^2}
=\phi_{(m,-n)}\bigl(\rho(x)\bigr).
\]
Thus reflection replaces each symbol $(m,n)$ in a word
by $(m,-n)$. Since this replacement maps $E$ onto itself
and $\rho(B)=B$, it follows that $\rho(J_2)=J_2$.
Taking closures gives $\rho(K)=K$.

Consequently, $\rho$ maps $\R^2\setminus K$ onto itself.
Being a homeomorphism, it maps connected components onto
connected components. Since it preserves unboundedness,
it maps the unique unbounded component $U_\infty$ onto
itself. Therefore,
\[
\rho(U_\infty)=U_\infty,
\qquad
\rho(D)
=\rho(\R^2\setminus U_\infty)
=\R^2\setminus U_\infty
=D.
\]
Finally, homeomorphisms preserve boundaries, so $\rho(\Gamma) =\rho(\partial U_\infty) =\partial\rho(U_\infty) =\partial U_\infty =\Gamma$.

Recall that $F_+$ is the subarc of $\Gamma$ joining $0$ to
$p_+$ that contains neither $1$ nor $p_-$. Set $F_-:=\rho(F_+)$. Since $\rho$ is a homeomorphism and $\rho(\Gamma)=\Gamma$,
the set $F_-$ is a subarc of $\Gamma$ with endpoints
$\rho(0)=0$ and $\rho(p_+)=p_-$.
Moreover, $1\notin F_-$, since otherwise
$\rho(1)=1$ would belong to $F_+$. Similarly,
$p_+\notin F_-$, since otherwise $\rho(p_+)=p_-$
would belong to $F_+$. Thus $F_-$ is the subarc of
$\Gamma$ joining $0$ to $p_-$ that contains neither
$1$ nor $p_+$.

For every $n\in\Z$, Lemma~\ref{l:grid-packing} shows that the subarc of
$\partial_{\R^2}W_\infty$ joining $(1,n)$ to $(1,n+1)$ is
\[
L_n:=\bigl(F_++(1,n)\bigr)\cup
\bigl(F_-+(1,n+1)\bigr).
\]
The two arcs forming $L_n$ meet at their common endpoint
\[
p_++(1,n)=p_-+(1,n+1)
=\left(\tfrac32,n+\tfrac12\right).
\]
By \eqref{eq:Gamma-inverted-outer-boundary}, inversion maps
$L_n$ onto a subarc of $\Gamma$. Since $\phi_b(x)=S(x+b)$,
\[
S(F_++(1,n))
=\{S(x+(1,n)):x\in F_+\}
=\phi_{(1,n)}(F_+),
\]
and similarly, $S(F_-+(1,n+1))=\phi_{(1,n+1)}(F_-)$. Consequently, for every $n\in\Z$,
\begin{equation}\label{eq:inverted-Ln}
S(L_n)
=\phi_{(1,n)}(F_+)\cup\phi_{(1,n+1)}(F_-).
\end{equation}
Note also that the arcs $F_++(1,n)$ and $F_-+(1,n+1)$ have endpoints
$(1,n),p_++(1,n)$ and $(1,n+1),p_-+(1,n+1)$, respectively.
They meet only at their common endpoint $p_++(1,n)=p_-+(1,n+1)$, since the disks $B+(1,n)$ and $B+(1,n+1)$ intersect
only at this point. Their union $L_n$ is therefore an
arc with endpoints $(1,n)$ and $(1,n+1)$.
Since $S$ is a homeomorphism, the endpoints of $S(L_n)$
are the images of the endpoints $(1,n)$ and $(1,n+1)$
of $L_n$. Explicitly, $S(1,n)=\frac{(1,n)}{1+n^2} =\phi_{(1,n)}(0)=P_n$, and $S(1,n+1)=\frac{(1,n+1)}{1+(n+1)^2} =\phi_{(1,n+1)}(0)=P_{n+1}$.

For $n\geq1$, the arcs $L_n$ meet successively at
$(1,n+1)$, and nonconsecutive arcs are disjoint.
Moreover,
\[
L_n\subseteq\{(x_1,x_2):n-\tfrac12\leq x_2\leq n+\tfrac32\},
\]
because $F_\pm\subseteq B$.
Thus, $L:=\{\infty\}\cup\bigcup_{n=1}^{\infty}L_n$ is a simple arc  on $\widehat{\R^2}$ with
endpoints $\infty$ and $(1,1)$. Since $S$ is a homeomorphism
of $\widehat{\R^2}$, its image
\[
S(L)=\{0\}\cup\bigcup_{n=1}^{\infty}S(L_n)
\]
is also an arc. Moreover,
\eqref{eq:Gamma-inverted-outer-boundary} implies that
$S(L)\subseteq\Gamma$, so $S(L)$ is a subarc of $\Gamma$.
Its endpoints are the images of the endpoints of $L$, namely $S(\infty)=0, \quad S(1,1)=\frac{(1,1)}{2}=P_1=p_+$.

The arc $S(L)$ contains neither $1$ nor $p_-$. Indeed,
since $S^{-1}=S$, membership of either point in $S(L)$
would imply that its image under $S$ belongs to $L$.
But $S(1)=(1,0)$, $S(p_-)=(1,-1)$, whereas every finite point of $L$ has second coordinate
at least $1/2$. Thus neither of these points belongs to $L$.
Hence $S(L)=F_+$, since the only other subarc of $\Gamma$
with endpoints $0$ and $p_+$ contains both $1$ and $p_-$.
Therefore,
\[
F_+
=\{0\}\cup\bigcup_{n=1}^{\infty}
\left(
\phi_{(1,n)}(F_+)\cup
\phi_{(1,n+1)}(F_-)
\right).
\]
This proves \eqref{eq:outer-arc-recursion}.

If $(x,y)\in B$, then $y\geq-1/2$. Hence, for $n\geq1$,
we have $n+y\geq1/2>0$, and therefore
\[
\bigl(\phi_{(1,n)}(x,y)\bigr)_2
=\frac{n+y}{(1+x)^2+(n+y)^2}>0.
\]
Since $F_\pm\subseteq B$, every image appearing on the
right-hand side of \eqref{eq:outer-arc-recursion} lies
strictly above the horizontal axis. The only remaining
point is $0$. Together with $F_+\subseteq B$, this proves
\eqref{eq:Fplus-location}.

Taking $n=0$ in \eqref{eq:inverted-Ln} gives the subarc
\[
S(L_0)=\phi_{(1,0)}(F_+)\cup\phi_{(1,1)}(F_-)
\]
of $\Gamma$, with endpoints $P_0=1$ and $P_1=p_+$.
The first image lies in the closed upper half-plane,
because $F_+$ does and $\phi_{(1,0)}$ preserves the sign
of the second coordinate. The second image lies strictly
above the horizontal axis by the preceding calculation.
Thus $S(L_0)$ does not contain $p_-$. It also does not
contain $0$, since inversion maps no finite nonzero point
to $0$. Consequently, it is the subarc of $\Gamma$
joining $1$ to $p_+$ that contains neither $0$ nor $p_-$.
This proves \eqref{eq:right-upper-arc}.

\end{proof}

We call the connected components of $D\setminus\mathcal P$
\emph{base interstices}.

\begin{theorem}\label{l:boundary-packing-components}
\begin{enumerate}
\item[(1)]
Each base interstice $H$ is a Jordan domain with
$\partial H\subseteq K$. Its boundary is the union of four
bi-Lipschitz images, one of each of the successive subarcs of
$\Gamma$ determined by $0,p_+,1,p_-$.
\item[(2)]
Every bounded component $U$ of $\R^2\setminus K$ has the form
\begin{equation}\label{eq:component-classification}
U=\phi_\omega(H),
\end{equation}
where $\omega\in E^*$ and $H$ is a base interstice. Moreover,
\begin{equation}\label{eq:component-boundary-image}
\partial U=\phi_\omega(\partial H).
\end{equation}
\end{enumerate}
\end{theorem}

\begin{proof}
(1) \emph{The base interstices.}
Put $A=\bigcup_{b\in E}(D+b)$, and recall that the base
interstices are the connected components of
$D\setminus\mathcal P$. By \eqref{eq:inverted-packing}
and $S\circ S=\operatorname{id}$, $S(A\cup\{\infty\})=\mathcal P$. Thus the homeomorphism $S$ maps
$\R^2\setminus A$ onto
$\widehat{\R^2}\setminus\mathcal P$, and maps connected
components onto connected components. In the preceding
proof we showed that $S(W_\infty)=U_\infty\cup\{\infty\}$, where $W_\infty$ is the unique unbounded component of
$\R^2\setminus A$. The remaining components therefore
map onto the components of $(\R^2\setminus\mathcal P)\setminus U_\infty =D\setminus\mathcal P$. Consequently, the base interstices are precisely the sets
$H=S(V)$, where $V$ ranges over the bounded connected
components of $\R^2\setminus A$.

By Lemma~\ref{l:grid-packing} (applied with $Q=D$)
we see that each such $V$ is a Jordan domain whose
boundary consists of four translated arcs, one from each
of the four successive subarcs of $\Gamma$ between
$0,p_+,1,p_-$. Since $V$ is bounded, $\overline V$ is
compact. Also, $0\notin\overline V$, because $0$ belongs
to the open set $W_\infty$, which is disjoint from $V$.
The homeomorphism $S$ preserves closures and boundaries,
so $S(\overline V)=\overline H, \quad S(\partial V)=\partial H$. The set $S(\overline V)$ is compact and does not contain
$\infty$, so $H$ is bounded. Moreover, $\partial H$ is
a Jordan curve, being the image of $\partial V$ under
a homeomorphism. Thus $H$ is a bounded Jordan domain.

Inversion is bi-Lipschitz on $\overline V$: this follows
from compactness, $0\notin\overline V$, and the identity
\[
|S(x)-S(y)|
=\frac{|x-y|}{|x|\,|y|}.
\]
Each translated boundary arc $C+b$ of $V$ is mapped onto $S(C+b)=\phi_b(C)$. Hence $\partial H$ consists of four bi-Lipschitz images,
one of each of the four successive subarcs of $\Gamma$.
Finally, since $C\subseteq\Gamma=\partial D$ and
$D_b=\phi_b(D)$, $\phi_b(C)\subseteq\phi_b(\Gamma) =\partial D_b\subseteq K$, where the last inclusion follows from
\eqref{eq:Db-boundary-in-K}. Therefore $\partial H\subseteq K$.

\medskip
\noindent
(2) \emph{Reduction to a first-level domain.}
Let $U$ be a bounded connected component of $\R^2\setminus K$.
Since $U$ and $U_\infty$ are distinct connected components of
$\R^2\setminus K$, they are disjoint. Hence
$U\subseteq\R^2\setminus U_\infty=D$.
Moreover, $U$ is disjoint from $\partial D=\Gamma\subseteq K$,
so $U\subseteq\Int D$.

We will now show that if $U \cap H \neq \emptyset$ for some interstice $H$, then $U=H$. Suppose that $U$ meets a base interstice $H$.
Since $H$ is connected and disjoint from $K$, it lies in
a single connected component of $\R^2\setminus K$.
As it meets $U$, we have $H\subseteq U$.
The set $H$ is open, being a Jordan domain, and it is
also closed relative to $U$, because $\overline H\cap U =(H\cup\partial H)\cap U =H$, where we used $\partial H\subseteq K$ and $U\cap K=\varnothing$.
Thus $H$ is a nonempty subset of $U$ that is both open
and closed relative to $U$. Since $U$ is connected,
we conclude that $U=H$.

If $U$ meets no base interstice, then
$U\cap(D\setminus\mathcal P)=\varnothing$, because
$D\setminus\mathcal P$ is the union of the base interstices.
Since $U\subseteq D$, it follows that $U\subseteq\mathcal P$. Since $D\subseteq B$, we have $D_b\subseteq\phi_b(B)$
for every $b\in E$. For distinct $b,c\in E$, the sets
$\phi_b(B)$ and $\phi_c(B)$ are disjoint or meet at a
single point on both boundaries. Any such point belonging
to $D_b$ cannot be an interior point of $D_b$, since
$D_b\subseteq\phi_b(B)$; the same holds for $D_c$.
Consequently, $D_b\cap D_c\subseteq\partial D_b\cap\partial D_c$, and the interiors of the sets $D_b$ are pairwise disjoint.

Recall that $\mathcal P=\{0\}\cup\bigcup_{b\in E}D_b$. Every point of $\mathcal P$ outside
$\bigcup_{b\in E}\Int D_b$ is therefore
either $0$ or a point of $\partial D_b$ for some $b$.
Since $0\in K$ and $\partial D_b\subseteq K$, we obtain
\[
\mathcal P\setminus
\bigcup_{b\in E}\Int D_b\subseteq K.
\]
As $U\subseteq\mathcal P$ and $U\cap K=\varnothing$,
it follows that $U\subseteq\bigcup_{b\in E}\Int D_b$. These interiors are pairwise disjoint open sets.
If $U$ met more than one of them, its intersection with
one and its intersection with the union of the others
would separate $U$ into two nonempty relatively open sets.
Connectedness of $U$ therefore gives a unique $b_1\in E$
such that $U\subseteq\Int D_{b_1}$.

Finally, recall from \eqref{eq:*tls12a} that $K=\{0\}\cup\bigcup_{b\in E}\phi_b(K)$. The point $0$ does not belong to $D_{b_1}$, since
$\phi_{b_1}$ takes no point of $D$ to $0$.
Moreover, for $b\ne b_1$, since $K \subset D$,
\[
\phi_b(K)\subseteq D_b,
\qquad
D_b\cap\Int D_{b_1}=\varnothing.
\]
Let $x\in K\cap\Int D_{b_1}$.
Since $x \neq 0$  \eqref{eq:*tls12a} implies that there exists $b\in E$ such that
$x\in\phi_b(K)\subseteq D_b$.
If $b\ne b_1$, this contradicts
$D_b\cap\Int D_{b_1}=\varnothing$.
Thus $b=b_1$, proving
\[
K\cap\Int D_{b_1}
\subseteq\phi_{b_1}(K)\cap\Int D_{b_1}.
\]
The reverse inclusion follows from $\phi_{b_1}(K)\subseteq K$.
Consequently,
\begin{equation}\label{eq:K-inside-Db}
K\cap\Int D_{b_1}
=\phi_{b_1}(K)\cap\Int D_{b_1}.
\end{equation}

Note that $\phi_{b_1}^{-1}(U)$ is connected and disjoint
from $K$. Indeed, it is disjoint from $K$ because if $x\in \phi_{b_1}^{-1}(U)\cap K$, then
$\phi_{b_1}(x)\in U\cap\phi_{b_1}(K)\subseteq U\cap K$,
contradicting $U\cap K=\varnothing$. Let $V$ be the connected component of $\R^2\setminus K$
containing $\phi_{b_1}^{-1}(U)$.
Since $D_{b_1}=\phi_{b_1}(D)$ and $\phi_{b_1}$ is a
homeomorphism on a neighborhood of $D$, it maps
$\Int D$ onto $\Int D_{b_1}$.
Thus $U\subseteq\Int D_{b_1}$ implies
\[
\phi_{b_1}^{-1}(U)
\subseteq\phi_{b_1}^{-1}(\Int D_{b_1})
=\Int D.
\]
Moreover, $V$ is disjoint from $\partial D\subseteq K$.
Thus
\[
V=(V\cap\Int D)\cup(V\cap(\R^2\setminus D))
\]
is a union of two disjoint relatively open sets.
The first is nonempty because it contains $\phi_{b_1}^{-1}(U)$.
Connectedness of $V$ therefore implies
$V\subseteq\Int D$.

The set $\phi_{b_1}(V)$ is connected, contains $U$, and
lies in $\Int D_{b_1}$. It is also disjoint
from $K$. Indeed, if $\phi_{b_1}(x)\in K$ for some $x\in V$,
then \eqref{eq:K-inside-Db} gives
$\phi_{b_1}(x)\in\phi_{b_1}(K)$.
Injectivity of $\phi_{b_1}$ would imply $x\in K$,
contrary to $V\cap K=\varnothing$.
Since $U$ is a connected component of $\R^2\setminus K$,
we conclude that $\phi_{b_1}(V)=U$.
Applying $\phi_{b_1}^{-1}$ yields $V=\phi_{b_1}^{-1}(U)$.
Thus $\phi_{b_1}^{-1}(U)$ is itself a bounded connected component
of $\R^2\setminus K$.

\medskip
\noindent
\emph{Iterating the reduction.}
Set $U_0:=U$. At each step, $U_j$ is a bounded connected
component of $\R^2\setminus K$. If $U_j$ meets a base
interstice $H$, the preceding argument gives $U_j=H$,
and we stop. Otherwise, there is a unique $b_{j+1}\in E$
such that $U_j\subseteq\Int D_{b_{j+1}}$. We then set $U_{j+1}:=\phi_{b_{j+1}}^{-1}(U_j)$. By the preceding argument, $U_{j+1}$ is again a bounded
connected component of $\R^2\setminus K$, contained in
$\Int D$, so the procedure can be repeated.

If the procedure stops at step $N$, then $U_N=H$ for
some base interstice $H$. Since
$U_j=\phi_{b_{j+1}}(U_{j+1})$ at every preceding step,
\[
U=\phi_{b_1}\circ\cdots\circ\phi_{b_N}(H).
\]
Here $N=0$ means that $U$ itself is a base interstice,
and the empty composition is the identity.

If the procedure never stops, it defines an infinite
word $b_1b_2\cdots$ and for every $n\geq1$,
\[
U=\phi_{b_1}(U_1)
=\phi_{b_1}\circ\phi_{b_2}(U_2)
=\cdots
=\phi_{b_1\cdots b_n}(U_n)
\subseteq\phi_{b_1\cdots b_n}(D)
\subseteq\phi_{b_1\cdots b_n}(B),
\]
because $U_n\subseteq D\subseteq B$.
However, by Lemma~\ref{l:uniform-shrinking},
\begin{equation*}
\sup_{\omega\in E^n}\operatorname{diam}\phi_\omega(B)
\longrightarrow0
\qquad(n\to\infty).
\end{equation*}
And we have reached a contradiction since the nonempty
open set $U$ has positive diameter.
Thus $U=\phi_\omega(H)$ for some finite word $\omega$
and some base interstice $H$.

Finally, $\phi_\omega$ is a homeomorphism on a neighborhood
of $D$, so $\partial U =\partial\phi_\omega(H) =\phi_\omega(\partial H)$. This proves (2).
\end{proof}

\subsection{Hausdorff dimension of the boundaries}\label{subsec:boundary-dimension}

\begin{theorem}\label{t:dimension-complement-boundaries}
There exists a number $\delta>1$ such that $\dimh(\partial U)=\delta$ for every connected component $U$ of
$\R^2\setminus\overline J_2$.  In particular, every
complementary-domain boundary of $\overline J_2$ has Hausdorff dimension
strictly greater than one.
\end{theorem}

\begin{proof}
Retain the notation of
Lemma~\ref{l:outer-boundary-arcs}. Let
\[
\rho(x,y)=(x,-y),\qquad
B^+=B\cap\{(x,y):y\geq0\},
\qquad
O=\Int(B)\cap\{(x,y):y>0\}.
\]
For $n\geq1$, define maps on $B^+$ by
\[
g_{n,0}=\phi_{(1,n)},
\qquad
g_{n,1}=\phi_{(1,n+1)}\circ\rho.
\]
Since $F_-=\rho(F_+)$, the recursion
\eqref{eq:outer-arc-recursion} gives
\begin{equation}\label{eq:branches-preserve-Fplus}
g_{n,j}(F_+)\subseteq F_+
\qquad(n\geq1,\ j\in\{0,1\}).
\end{equation}

These maps preserve $B^+$ and are strict contractions there.  Indeed,
for $(x,y)\in B^+$,
\begin{align}
\lVert Dg_{n,0}(x,y)\rVert
&=\frac1{(1+x)^2+(n+y)^2}
\leq\frac1{1+n^2}\leq\frac12,
\label{eq:dimension-upper-contraction-0}\\
\lVert Dg_{n,1}(x,y)\rVert
&=\frac1{(1+x)^2+(n+1-y)^2}
\leq\frac1{1+(n+1/2)^2}<\frac12.
\label{eq:dimension-upper-contraction-1}
\end{align}
They are metric-conformal, possibly orientation-reversing, and extend
to smooth metric-conformal diffeomorphisms on a neighborhood of $B^+$.

For every $N\geq1$, the finite system $\mathcal G_N=\{g_{n,j}:1\leq n\leq N,\ j\in\{0,1\}\}$ satisfies the open set condition with the open set $O$.  To verify
this, first note that $g_{n,j}(O)\subseteq O$.  Images whose underlying
first-level indices are different lie in first-level open disks with
disjoint interiors.  The only two maps having the same first-level
index are, for $2\leq n\leq N$, $g_{n,0}=\phi_{(1,n)} $ and $g_{n-1,1}=\phi_{(1,n)}\circ\rho$. Their images of $O$ are disjoint because $O\cap\rho(O)=\emptyset$ and
$\phi_{(1,n)}$ is injective. This proves the open set condition.

For each fixed $N$, the maps also extend to a common invariant
open neighborhood of $B^+$. Indeed, finiteness of $\mathcal G_N$,
compactness of $B^+$, and the derivative bounds above allow us to
choose $\eta>0$ and $\kappa<1$ such that every map extends to a
smooth metric-conformal diffeomorphism on
\[
V_\eta:=\{z\in\R^2:\operatorname{dist}(z,B^+)<\eta\},
\]
with $\sup_{z\in V_\eta}\|Dg(z)\|\leq\kappa$ for every
$g\in\mathcal G_N$. We choose $\eta$ small enough that the closure
of $V_\eta$ avoids all poles. Since $B^+$ is convex, so is
$V_\eta$. For $z\in V_\eta$, choose $y\in B^+$ with
$|z-y|=\operatorname{dist}(z,B^+)$. Using $g(y)\in B^+$
and the mean-value estimate, we obtain
\[
\operatorname{dist}(g(z),B^+)
\leq|g(z)-g(y)|
\leq\kappa\operatorname{dist}(z,B^+)<\eta.
\]
Thus $g(V_\eta)\subseteq V_\eta$ for every $g\in\mathcal G_N$.
Smoothness and finiteness also give the required H\"older bounds
on the derivative norms.

For $(x,y)\in B^+$, we also have the lower derivative estimates
\begin{align}
\lVert Dg_{n,0}(x,y)\rVert
&\geq r_{n,0}:=\frac1{4+(n+1/2)^2},
\label{eq:dimension-lower-contraction-0}\\
\lVert Dg_{n,1}(x,y)\rVert
&\geq r_{n,1}:=\frac1{4+(n+1)^2}.
\label{eq:dimension-lower-contraction-1}
\end{align}
Let $c_N=\sum_{n=1}^N(r_{n,0}+r_{n,1})$. Put $c=\sum_{n=1}^\infty(r_{n,0}+r_{n,1})$.
We verify explicitly that $c>1$.  With $f(t)=(4+t^2)^{-1}$, direct
summation gives
\[
\sum_{n=1}^{10}\bigl(f(n+1/2)+f(n+1)\bigr)>\frac56.
\]
Since $f(t)\geq t^{-2}-4t^{-4}$ for $t>0$, the two tails are at least
\begin{align*}
\int_{23/2}^\infty f(t)\,dt+
\int_{12}^\infty f(t)\,dt
&\geq
\frac2{23}-\frac{32}{3\cdot23^3}
+\frac1{12}-\frac1{1296}.
\end{align*}
Consequently,
\begin{equation}\label{eq:dimension-expansion-constant}
c>
\frac56+\frac2{23}-\frac{32}{3\cdot23^3}
+\frac1{12}-\frac1{1296}
=\frac{15799573}{15768432}>1+\frac1{600}.
\end{equation}

For $t>1/2$ we have
\[
\frac1{t^2}
<\frac1{t-1/2}-\frac1{t+1/2}.
\]
Using this telescoping estimate for the two tails gives
\begin{align*}
c-c_{2000}
&<
\sum_{n=2001}^{\infty}
\left(\frac1{(n+1/2)^2}+\frac1{(n+1)^2}\right)\\
&<\frac1{2001}+\frac2{4003}
<\frac2{2001}<\frac1{900}.
\end{align*}
Consequently,
\begin{equation}\label{eq:finite-derivative-sum}
c_{2000}>1+\frac1{600}-\frac1{900}
=1+\frac1{1800}>1.
\end{equation}

Let $\mathcal A_{2000} =\{(n,j):1\leq n\leq2000,\ j\in\{0,1\}\}$ be the alphabet of $\mathcal G_{2000}$.  For a word
$\omega=i_1\cdots i_k\in\mathcal A_{2000}^k$, write
$g_\omega=g_{i_1}\circ\cdots\circ g_{i_k}$ and set
$r_{(n,j)}=r_{n,j}$.  Invariance of $B^+$,
metric conformality, and the chain rule give
\[
\inf_{z\in B^+}\lVert Dg_\omega(z)\rVert
\geq\prod_{\ell=1}^k r_{i_\ell}.
\]
Define the level-$k$ partition sum at $s=1$ by
\[
Z_k(1)=\sum_{\omega\in\mathcal A_{2000}^k}
\sup_{z\in B^+}\lVert Dg_\omega(z)\rVert.
\]

Recall that $\mathcal A_{2000} =\{(n,j):1\leq n\leq2000,\ j\in\{0,1\}\}$. Thus summing over this alphabet includes exactly the two
terms $r_{n,0}$ and $r_{n,1}$ for each $n$, so
\[
\sum_{i\in\mathcal A_{2000}}r_i
=\sum_{n=1}^{2000}\sum_{j=0}^{1}r_{n,j}
=\sum_{n=1}^{2000}(r_{n,0}+r_{n,1})
=c_{2000}.
\]
Each word $\omega=i_1\cdots i_k\in\mathcal A_{2000}^k$
corresponds to an independent choice of one letter $i_\ell$
at each position $\ell$. Expanding the product of $k$
copies of the preceding sum therefore gives
\[
\begin{aligned}
\sum_{\omega\in\mathcal A_{2000}^k}
\prod_{\ell=1}^k r_{i_\ell}
&=\sum_{i_1\in\mathcal A_{2000}}\cdots
  \sum_{i_k\in\mathcal A_{2000}}
  r_{i_1}\cdots r_{i_k}\\
&=\prod_{\ell=1}^k
  \left(\sum_{i_\ell\in\mathcal A_{2000}}r_{i_\ell}\right)\\
&=c_{2000}^k.
\end{aligned}
\]

It follows that
\begin{align*}
Z_k(1)
&\geq\sum_{\omega\in\mathcal A_{2000}^k}
\inf_{z\in B^+}\lVert Dg_\omega(z)\rVert\geq
\sum_{\omega\in\mathcal A_{2000}^k}
\prod_{\ell=1}^k r_{i_\ell}
=c_{2000}^k.
\end{align*}
Thus the pressure $P_{2000}$ satisfies
\[
P_{2000}(1)
=\lim_{k\to\infty}\frac1k\log Z_k(1)
\geq\log c_{2000}>0.
\]
The compact set $B^+$ is the closure of $O$ and satisfies the cone
condition. Together with the conformal extensions to the common
invariant neighborhood and the open set condition verified above,
this places $\mathcal G_{2000}$ within the
standard finite conformal-IFS setting.  The Bowen formula therefore
states that the Hausdorff dimension of its limit set is the unique zero
of its pressure; see \cite[Theorem~4.2.13]{MU}.  The pressure is strictly
decreasing by
\eqref{eq:dimension-upper-contraction-0} and
\eqref{eq:dimension-upper-contraction-1}.  Hence the limit set
$X_{2000}$ of $\mathcal G_{2000}$ satisfies $\dimh(X_{2000})>1$. To justify that this limit set lies in $F_+$, let
\[
\mathcal T(A)=
\bigcup_{(n,j)\in\mathcal A_{2000}}g_{n,j}(A).
\]
Equation
\eqref{eq:branches-preserve-Fplus} gives
$\mathcal T(F_+)\subseteq F_+$ and hence
$\mathcal T^k(F_+)\subseteq F_+$ for every $k\geq1$. By Hutchinson's contraction theorem
\cite[Theorem~3.2(1)]{Hutchinson},
the operator $\mathcal T$ is a contraction on the space
of nonempty compact subsets of $B^+$, equipped with
the Hausdorff metric $d_H$.
Since every $g_{n,j}$ has Lipschitz constant at most $1/2$
and $\mathcal T(X_{2000})=X_{2000}$,
\[
d_H\bigl(\mathcal T^k(F_+),X_{2000}\bigr)
\leq 2^{-k}d_H(F_+,X_{2000})
\longrightarrow0.
\] 
To see that $X_{2000}\subseteq F_+$, fix $x\in X_{2000}$.
Since $\mathcal T^k(F_+)\subseteq F_+$ for every $k$,
\[
0\leq\operatorname{dist}(x,F_+)
\leq\operatorname{dist}\bigl(x,\mathcal T^k(F_+)\bigr)
\leq d_H\bigl(X_{2000},\mathcal T^k(F_+)\bigr)
\longrightarrow0.
\]
Thus $x\in\overline{F_+}=F_+$, because the arc $F_+$
is closed. Therefore $X_{2000}\subseteq F_+$,
and consequently
\begin{equation}\label{eq:Fplus-dimension}
\delta:=\dimh(F_+)\geq\dimh(X_{2000})>1.
\end{equation}

It remains to propagate this conclusion to all complementary-domain
boundaries.  Reflection gives $\dimh(F_-)=\delta$.  By \eqref{eq:right-upper-arc}, the subarc of $\Gamma$
joining $1$ to $p_+$ and containing neither $0$ nor $p_-$ is $\phi_{(1,0)}(F_+)\cup\phi_{(1,1)}(F_-)$. Its reflection under $\rho$ is the subarc of $\Gamma$
joining $1$ to $p_-$ and containing neither $0$ nor $p_+$.  The maps
appearing here are bi-Lipschitz on $B$, so all four
contact-to-contact subarcs of $\Gamma$ have Hausdorff dimension
$\delta$.  Since they form $\Gamma$, $\dimh(\Gamma)=\delta$.

By Theorem~\ref{l:boundary-packing-components}(1), the boundary of every base
interstice $H$ is a finite union of bi-Lipschitz images of these four
arcs.  It therefore has Hausdorff dimension $\delta$.  Part (2) of the same theorem
shows that every bounded complementary component has the form
$U=\phi_\omega(H)$ for a finite word $\omega$ and a base interstice $H$,
and that $\partial U=\phi_\omega(\partial H)$.  Since $\phi_\omega$ is
bi-Lipschitz on $B$, we obtain $\dimh(\partial U)=\delta$. The unbounded complementary component has boundary $\Gamma$, whose
dimension is also $\delta$.  This completes the proof.
\end{proof}
As an immediate corollary of Theorem~\ref{t:dimension-complement-boundaries} we obtain:
\begin{corollary}\label{c:nonrectifiable-complement-boundaries}
For every connected component $U$ of
$\R^2\setminus\overline J_2$, one has $\mathcal H^1(\partial U)=\infty$. Consequently, no complementary-domain boundary of $\overline J_2$ is a
rectifiable Jordan curve.
\end{corollary}

\begin{remark}\label{r:piecewise-curves-and-boundaries}
Each curve from Theorem~\ref{t:piecewise-analytic-jordan-curves}
has finite $\mathcal H^1$ measure, since it is a finite union of
compact regular real-analytic arcs. In the planar case,
Corollary~\ref{c:nonrectifiable-complement-boundaries} therefore
implies that none of these curves is the boundary of a connected
component of $\R^2\setminus\overline J_2$.
\end{remark}

\section{Singular homology}\label{sec:singular-homology}

In this section we compute the singular homology of $\overline J_d$. The argument uses
its $\operatorname{TD}$ and the small essential loops constructed below.

\subsection{The planar case}

In this subsection all homology groups are singular homology groups with
integer coefficients.  Let $K:=\overline J_2$.

\begin{lemma}\label{l2tls24}
The group $H_1(K;\Z)$ contains a
subgroup isomorphic to $\bigoplus_{m=1}^{\infty}\Z$. In particular, $H_1(K;\Z)$ is not finitely generated.
\end{lemma}

\begin{proof}
Let $\Gamma\subseteq K$ be the Jordan curve constructed in
Theorem~\ref{t2tls20}. For $m\geq1$, put
\[
a_m=(m,0)\in E_2,
\qquad
\Gamma_m:=\phi_{a_m}(\Gamma),
\qquad
Q_m:=\phi_{a_m}(X_2).
\]
Each $\Gamma_m$ is a Jordan curve contained in $K\cap Q_m$. A direct
calculation shows that $Q_m$ is the closed disk whose diameter on the first
coordinate axis has endpoints $\left(\frac1{m+1},0\right) \quad\hbox{and}\quad \left(\frac1m,0\right)$. Hence the interiors of the disks $Q_m$ are pairwise disjoint.

Let $\Omega_m$ be the bounded component of $\R^2\setminus\Gamma_m$. Since
$Q_m$ is convex and contains $\Gamma_m$, we have $\Omega_m\subseteq Q_m$.
The set $\Omega_m$ is a nonempty open subset of the plane.
Since $\operatorname{TD}(K)=1$ by
Theorem~\ref{t1tls23}(1), $K$ has empty interior in $\R^2$.
We can therefore choose $q_m\in\Omega_m\setminus K$, whence also $q_m\in\Int Q_m$. The inclusion $K\hookrightarrow\R^2\setminus\{q_m\}$ induces the winding-number homomorphism
\[
I_m:H_1(K;\Z)\longrightarrow
H_1(\R^2\setminus\{q_m\};\Z)\cong\Z.
\]
After orienting $\Gamma_m$ suitably,
\[
I_m([\Gamma_j])=
\begin{cases}
1,&j=m,\\
0,&j\ne m.
\end{cases}
\]
Indeed, $q_m$ lies in the bounded complementary component of $\Gamma_m$,
whereas for $j\ne m$ it lies outside $Q_j\supseteq\Gamma_j$ and hence in the
unbounded complementary component of $\Gamma_j$.

If a finite sum $\sum_j n_j[\Gamma_j]$ is zero, applying $I_m$ gives
$n_m=0$ for every $m$. Thus the classes $[\Gamma_m]$ are linearly independent
and generate a subgroup isomorphic to $\bigoplus_{m=1}^{\infty}\Z$.
\end{proof}

We use the following theorem of Eda \cite[Theorem~1.1]{Ed}: if $X$ is a
one-dimensional Peano continuum, then $H_1(X;\Z)$ is either a free abelian
group of finite rank or is isomorphic to the first singular homology group of
the Hawaiian earring.

Let
\[
\mathbb H=
\bigcup_{m=1}^{\infty}
\left\{(x,y)\in\R^2:
\left(x-\frac1m\right)^2+y^2=\frac1{m^2}\right\}
\]
denote the Hawaiian earring.

\begin{theorem}\label{t1tls24}
The first singular homology group of
the planar limit-set closure is
\[
H_1(\overline J_2;\Z)\cong H_1(\mathbb H;\Z).
\] 
More generally,
\[
H_k(\overline J_2;\Z)\cong
\begin{cases}
\Z,&k=0,\\
H_1(\mathbb H;\Z),&k=1,\\
0,&k\geq2.
\end{cases}
\]
\end{theorem}

\begin{proof}
By Theorem~\ref{t1tls23}(1)--(2), $K$ is a one-dimensional Peano
continuum. Eda's theorem
therefore applies. Lemma~\ref{l2tls24} rules out the possibility that
$H_1(K;\Z)$ is free abelian of finite rank. Hence $H_1(K;\Z)\cong H_1(\mathbb H;\Z)$. Since $K$ is path connected, $H_0(K;\Z)\cong\Z$. Finally, the singular homology
groups in dimensions at least two of every one-dimensional separable metric
space vanish \cite{CF}.
\end{proof}

The isomorphism in Theorem~\ref{t1tls24} is an isomorphism of
abelian groups; it does not assert that $K$ is homeomorphic or homotopy
equivalent to the Hawaiian earring.

An explicit algebraic description is
\begin{equation}\label{eq:earring-explicit-homology}
H_1(\mathbb H;\Z)\cong
\left(\prod_{m=1}^{\infty}\Z\right)
\oplus
\frac{\displaystyle\prod_{m=1}^{\infty}\Z}
     {\displaystyle\bigoplus_{m=1}^{\infty}\Z}.
\end{equation}
This is a formulation of the Eda--Kawamura computation
\cite[Theorem~3.1]{EK}; the displayed form follows from the split
exact sequence in \cite[Proposition~2.4, p.~867]{KR}.
Here the product consists of all integer sequences, while the direct
sum is its subgroup of finitely supported sequences. Thus two
sequences represent the same element of the quotient precisely when
they differ in only finitely many coordinates.

To explain the two summands, let $C_m$ be the $m$th circle of
$\mathbb H$, choose an orientation on each $C_m$, and let
$p_m:\mathbb H\to C_m$ be the retraction collapsing all other
circles to $0$. The induced homomorphisms define
\[
\operatorname{wind}:H_1(\mathbb H;\Z)\longrightarrow
\prod_{m=1}^{\infty}\Z,
\qquad
\operatorname{wind}(\xi):=((p_m)_*(\xi))_{m\geq1},
\]
where $H_1(C_m;\Z)$ is identified with $\Z$ using its orientation.
This map records the winding number around each circle.
It is surjective and admits a homomorphic section, and its kernel
is isomorphic to the quotient in
\eqref{eq:earring-explicit-homology}; see \cite[Proposition~2.4]{KR}.
Thus nonzero singular homology classes can have zero winding number
around every individual circle. The splitting, and hence the
isomorphism in \eqref{eq:earring-explicit-homology}, is not canonical.
In particular, $H_1(\overline J_2;\Z)$ is uncountable.

\subsection{The higher-dimensional systems}

For the remainder of this section, let $d\geq2$.

\begin{lemma}\label{l4tls24}
For every $d\geq2$, the continuum $\CJ$ is not semilocally simply
connected at $\zero$.
\end{lemma}

\begin{proof}
Let $\Gamma\subseteq \CJ$ be the Jordan curve constructed in
Theorem~\ref{t2tls20}. For $m\geq2$, set
\[
a_m=(m,0,\ldots,0)\in E_d,
\qquad
P_m:=\phi_{a_m}(\CJ),
\qquad
\Gamma_m:=\phi_{a_m}(\Gamma).
\]
Each $\Gamma_m$ is a Jordan curve contained in $P_m$.

We first verify that $\Gamma_m$ is essential in $\CJ$. Choose a
homeomorphism $h_m:\Gamma_m\to S^1$. Since $\Gamma_m$ is closed in the
compact metric space $\CJ$ and $\operatorname{TD}(\CJ)=1$ by
Theorem~\ref{t1tls23}(1), the extension
characterization of $\operatorname{TD}$ gives a continuous map
\[
H_m:\CJ\longrightarrow S^1
\qquad\text{such that}\qquad
H_m|_{\Gamma_m}=h_m;
\]
see \cite{HW} and \cite[Theorems~1.7.7 and~1.9.3]{Engelking1995}. Consequently, $r_m:=h_m^{-1}\circ H_m:\CJ\longrightarrow\Gamma_m$ is a retraction. The inclusion $\Gamma_m\hookrightarrow \CJ$ therefore
induces an injection on fundamental groups. In particular, a loop going
once around $\Gamma_m$ is not null-homotopic in $\CJ$.

We next construct a path from $\zero$ to $\Gamma_m$ which remains close to
$\zero$. Since $\CJ\subseteq X_d$, every $x\in \CJ$ satisfies $|x|\leq1$.
Thus, for $n\geq2$, $|\phi_{a_n}(x)| =\frac1{|x+a_n|} \leq\frac1{n-1}$, and hence
\ee{1tls24a}{
P_n\subseteq\overline B\left(\zero,\frac1{n-1}\right).}
By Lemma~\ref{l1tls14}, consecutive axial copies meet in the single point
\[
q_n:=\phi_{a_n}(\e_1)=\phi_{a_{n+1}}(\zero)
\in P_n\cap P_{n+1}.
\]
Each $P_n$ is arcwise connected, since it is homeomorphic to the Peano
continuum $\CJ$. Fix $x_m\in\Gamma_m\setminus\{q_m\}$. Choose an arc in $P_m$ from $q_m$
to $x_m$, and, for every $k\geq1$, choose an arc in $P_{m+k}$ from
$q_{m+k}$ to $q_{m+k-1}$. Parametrize the first arc on $[1/2,1]$ and the
$k$th subsequent arc on $[2^{-(k+1)},2^{-k}]$. The parametrizations agree at their common endpoints. Defining the value
at $0$ to be $\zero$ gives a continuous path
\[
\alpha_m:[0,1]\longrightarrow
\{\zero\}\cup\bigcup_{n=m}^\infty P_n
\]
from $\zero$ to $x_m$: continuity at $0$ follows from
\eqref{eq:1tls24a}.

Let $U$ be any neighborhood of $\zero$ in $\CJ$. Choose $\varepsilon>0$
such that $\CJ\cap B(\zero,\varepsilon)\subseteq U$, and then choose $m$ so large that $(m-1)^{-1}<\varepsilon$. By
\eqref{eq:1tls24a}, the path $\alpha_m$ and the curve $\Gamma_m$ are
contained in $U$. If $\beta_m$ is a loop based at $x_m$ which goes once
around $\Gamma_m$, then $\alpha_m*\beta_m*\alpha_m^{-1}$ is a loop based at $\zero$ and contained in $U$. Its class in
$\pi_1(\CJ,\zero)$ is nontrivial, because basepoint change along $\alpha_m$
is an isomorphism and $[\beta_m]\ne1$. Thus no neighborhood of $\zero$
induces the trivial homomorphism on fundamental groups, proving that
$\CJ$ is not semilocally simply connected at $\zero$.
\end{proof}

\begin{theorem}\label{t2tls24}
For every $d\geq2$,
\[
H_k(\overline J_d;\Z)\cong
\begin{cases}
\Z,&k=0,\\
H_1(\mathbb H;\Z),&k=1,\\
0,&k\geq2.
\end{cases}
\]
\end{theorem}

\begin{proof}
By Theorem~\ref{t1tls23}(1)--(2), $\CJ$ is a
one-dimensional Peano continuum. Lemma~\ref{l4tls24} shows that it is not
semilocally simply connected at $\zero$. Eda's
Corollary~1.2 \cite{Ed} therefore gives $H_1(\CJ;\Z)\cong H_1(\mathbb H;\Z)$. Since $\CJ$ is path connected, $H_0(\CJ;\Z)\cong\Z$. Finally,
$H_k(\CJ;\Z)=0$ for every $k\geq2$ by the Curtis--Fort theorem \cite{CF},
because $\CJ$ is a one-dimensional separable metric space.
\end{proof}

Combining Theorem~\ref{t2tls24} with
\eqref{eq:earring-explicit-homology}, we obtain, for every $d\geq2$,
\begin{equation}\label{eq:limit-set-explicit-homology}
H_1(\overline J_d;\Z)\cong
\left(\prod_{m=1}^{\infty}\Z\right)
\oplus
\frac{\displaystyle\prod_{m=1}^{\infty}\Z}
     {\displaystyle\bigoplus_{m=1}^{\infty}\Z}.
\end{equation}

\section{\v Cech cohomology and homology of spherical complements}\label{sec:cech-complements}
All groups in this section have integer coefficients. We distinguish
singular homology $H_k$, singular cohomology $H^q_{\mathrm{sing}}$, and
\v Cech cohomology $\CH^q$. Put
\[
\Omega_d:=\widehat{\R^d}\setminus \CJ=S^d\setminus \CJ.
\]
Here $\widehat{\R^d}=\R^d\cup\{\infty\}$ is the one-point
compactification of the ambient Euclidean space. Thus $\infty$ belongs to
$\Omega_d$.

We use the following geometric facts established in the preceding
analysis of the continued-fraction system. For $d\ge2$, the compactum
$\CJ$ is a Peano continuum with $\operatorname{TD}(\CJ)=1$ by
Theorem~\ref{t1tls23}(1)--(2). The generators are $\phi_b(x)=\frac{x+b}{|x+b|^2}, \quad b\in E_d:=\N\times\Z^{d-1}$, and $\CJ\subseteq X_d$.
There is a Jordan curve $\Gamma\subset \CJ$ by
Theorem~\ref{t2tls20}. Moreover, for
$a_m=m\e_1$ and $P_m=\phi_{a_m}(\CJ)$,
\begin{equation}\label{eq:axial-contacts}
\phi_{a_m}(\e_1)=\phi_{a_{m+1}}(0)\in P_m\cap P_{m+1}.
\end{equation}
Lemma~\ref{l1tls14} also implies that $P_m$ and $P_n$ are
disjoint whenever $|m-n|\ge2$. These geometric facts will be used to compute the cohomology of $\CJ$
and the homology of its spherical complement.

\begin{theorem}\label{lem:extension}
Let $Y$ be a compact metrizable space with $\operatorname{TD}(Y)\le1$. Every continuous
map $F\to S^1$ from a closed subset $F\subset Y$ extends to a continuous
map $Y\to S^1$. Also, $\CH^q(Y;\Z)=0$ for $q\ge2$.
\end{theorem}
\begin{proof}
Every compact metrizable space is separable. The first assertion
therefore follows from the coincidence and sphere-extension theorems,
applied with $S^1$; see \cite{HW} and
\cite[Theorems~1.7.7 and~1.9.3]{Engelking1995}.
For the second assertion, every finite open cover of $Y$ has a finite
open refinement in which no point belongs to more than two members;
see \cite[Definition~1.6.7]{Engelking1995}.
The nerves of these refinements are simplicial complexes of dimension
at most one, and hence have zero cohomology in degrees at least two.
Such refinements form a cofinal family among the finite open covers
of $Y$. Taking the direct limit over this family proves the assertion,
by the nerve definition of \v Cech cohomology; see
\cite[pp.~256--257]{Hatcher}.
\end{proof}

\begin{lemma}\label{lem:small-circles}
For every $d\ge2$, $\CJ$ is not semilocally simply connected at $0$.
Consequently,
\begin{equation}\label{eq:singular-input}
H_1(\CJ;\Z)\cong H_1(\HH;\Z),
\qquad
H^1_{\mathrm{sing}}(\CJ;\Z)\cong\ZH,
\end{equation}
where $\HH$ denotes the Hawaiian earring.
\end{lemma}
\begin{proof}
Set $\Gamma_m=\phi_{a_m}(\Gamma)\subset P_m$. Each $\Gamma_m$ is a
Jordan curve. If $h_m:\Gamma_m\to S^1$ is a homeomorphism,
Theorem~\ref{lem:extension} extends $h_m$ to a map $\CJ\to S^1$.
Composing this extension with $h_m^{-1}$ gives a retraction
$\CJ\to\Gamma_m$. Thus the inclusion of $\Gamma_m$ induces an injection
on fundamental groups; a loop traversing $\Gamma_m$ once is essential
in $\CJ$.

For $m\ge2$, the bound $|x|\le1$ for $x\in \CJ$ gives
\begin{equation}\label{eq:small-copies}
|\phi_{a_m}(x)|=\frac1{|x+a_m|}\le\frac1{m-1},
\qquad
P_m\subset\overline B\left(0,\frac1{m-1}\right).
\end{equation}
Put $q_m=\phi_{a_m}(\e_1)=\phi_{a_{m+1}}(0)$. Since each $P_m$ is arcwise
connected, choose $x_m\in\Gamma_m\setminus\{q_m\}$ and an arc in $P_m$ from $q_m$
to $x_m$, and an arc in $P_{m+k}$ from $q_{m+k}$ to $q_{m+k-1}$ for
each $k\ge1$. Parametrize the first on $[1/2,1]$ and the latter on
$[2^{-(k+1)},2^{-k}]$. Assigning the value $0$ at the parameter value $0$ produces a
continuous path from $0$ to $x_m$, contained in $\{0\}\cup\bigcup_{n=m}^{\infty}P_n$. Continuity at the parameter value $0$ follows from \eqref{eq:small-copies}.
Every neighborhood of $0$ therefore contains, for sufficiently large
$m$, this path and $\Gamma_m$. Traversing the path, then $\Gamma_m$,
then the reversed path gives an essential loop based at $0$ in that
neighborhood. Hence $\CJ$ is not semilocally simply connected at $0$.

Eda's Corollary~1.2 \cite{Ed} now gives the first isomorphism in
\eqref{eq:singular-input}, since $\CJ$ is a one-dimensional Peano
continuum. Since $H_0(\CJ;\Z)\cong\Z$ is free, the universal
coefficient theorem \cite[Theorem~3.2]{Hatcher} gives
\[
H^1_{\mathrm{sing}}(\CJ;\Z)
\cong\operatorname{Hom}(H_1(\CJ;\Z),\Z)
\cong\operatorname{Hom}(H_1(\HH;\Z),\Z)
\cong\ZH.
\]
Here the last isomorphism is the Hawaiian-earring first-cohomology
calculation; see \cite[Theorems~1.3 and~1.4]{Frankland}, and the
homology computation \cite[Theorem~3.1]{EK}, with the proof gap
noted and repaired in \cite[Remark~1.3 and Lemma~3.6]{Ed}.
\end{proof}

\begin{theorem}\label{lem:comparison}
If $Y$ is a path connected, locally path connected compact metrizable space,
then there is an injective homomorphism $\CH^1(Y;\Z)\longrightarrow H^1_{\mathrm{sing}}(Y;\Z)$. \end{theorem}
\begin{proof}
Use the standard identification $\CH^1(Y;\Z)\cong[Y,S^1]$,
where the right side denotes homotopy classes of continuous maps
\cite{Spanier}. Orient $S^1$ and choose the generator
$u\in H^1_{\mathrm{sing}}(S^1;\Z)$ with $\langle u,[S^1]\rangle=1$.
The homomorphism is $[f]\mapsto f^*(u)$. It respects addition because
multiplication in $S^1$ adds the degree-one classes.

Suppose $f^*(u)=0$, and let $a\in H_1(Y;\Z)$. Since $[S^1]$ generates
$H_1(S^1;\Z)$, there is a unique integer $n$ such that $f_*a=n[S^1]$.
By naturality of the evaluation pairing,
\[
 n=\langle u,n[S^1]\rangle
  =\langle u,f_*a\rangle
  =\langle f^*(u),a\rangle=0.
\]
Thus $f_*a=0$ for every $a\in H_1(Y;\Z)$, so the induced homomorphism
$f_*:H_1(Y;\Z)\to H_1(S^1;\Z)$ is zero.

Fix $y_0\in Y$. For each loop $\gamma:S^1\to Y$ based at $y_0$, take
$a=\gamma_*[S^1]$. Then $n$ is the winding number of $f\circ\gamma$,
since $(f\circ\gamma)_*[S^1]=f_*a=n[S^1]$. Hence every such winding
number is zero. As winding number identifies $\pi_1(S^1,f(y_0))$ with
$\Z$, the induced homomorphism on fundamental groups is zero as well.
Since $Y$ is path connected and locally path connected, the covering-space
lifting criterion \cite[Proposition~1.33]{Hatcher} yields a lift
$\widetilde f:Y\to\R$ through $t\mapsto e^{2\pi i t}$.
The homotopy $(y,s)\mapsto e^{2\pi i(1-s)\widetilde f(y)}$ contracts
$f$ to the constant map $1$. Thus $[f]=0$, proving injectivity.
\end{proof}

\subsection{The \v Cech cohomology of the limit-set closures}

\begin{theorem}\label{thm:cech}
For every $d\ge2$,
\begin{equation}\label{eq:cech-groups}
\CH^q(\CJ;\Z)\cong
\begin{cases}
\Z,&q=0,\\[1mm]
\displaystyle\bigoplus_{n=1}^{\infty}\Z,&q=1,\\[2mm]
0,&q\ge2.
\end{cases}
\end{equation}
\end{theorem}
\begin{proof}
Connectedness gives $\CH^0(\CJ;\Z)\cong\Z$, and
Theorem~\ref{lem:extension} gives the vanishing in degrees at least two.
A Peano continuum is path connected and locally path connected.
Lemma~\ref{lem:small-circles} and Theorem~\ref{lem:comparison} therefore embed
$\CH^1(\CJ;\Z)$ into $\ZH$. Every subgroup of a free abelian group
is free abelian. Thus $\CH^1(\CJ;\Z)$ is free of at most countable rank.

Fix $N\ge1$, and choose $N$ curves $\Gamma_j:=\phi_{a_{3j}}(\Gamma)$, $1\le j\le N$. They are pairwise disjoint by the intersection lemma. Their
finite union $F_N$ is closed in $\CJ$ and is a disjoint union of $N$
circles. Given any integers $n_1,\ldots,n_N$, define a continuous map
$F_N\to S^1$ having degree $n_j$ on $\Gamma_j$. By
Theorem~\ref{lem:extension}, this map extends to $\CJ$.
Consequently, restriction induces a surjection
\[
\CH^1(\CJ;\Z)\longrightarrow\CH^1(F_N;\Z)\cong\Z^N.
\]
Here the $j$th coordinate is the degree on $\Gamma_j$, so the
extensions just constructed realize every tuple in $\Z^N$.
The rank of $\CH^1(\CJ;\Z)$ is therefore at least $N$. Since $N$ is
arbitrary, that rank is countably infinite. This proves
\eqref{eq:cech-groups}.
\end{proof}

\begin{remark}
The group in degree one is a direct sum: its elements, after choosing
a basis, have only finitely many nonzero integer coordinates. This
calculation does not identify $\CJ$ up to homeomorphism or homotopy
equivalence, and does not assert that singular and \v Cech cohomology
agree in all degrees.
\end{remark}

\subsection{Singular homology of the spherical complements}
For the following version of Alexander duality for arbitrary compact
subsets, using \v Cech cohomology on the compact set, see
\cite[\S3.3, Corollary~3.45 and the discussion on pp.~256--257]{Hatcher}.
The vanishing in degrees $k\ge d$ follows from
\cite[Proposition~3.29]{Hatcher}, since each component of the open
complement is a noncompact $d$-manifold.
\begin{theorem}[Alexander duality]\label{thm:duality}
Let $d\ge1$, and let $A$ be a nonempty proper compact subset of $S^d$. For
$0\le k\le d-1$,
\[
\widetilde H_k(S^d\setminus A;\Z)
\cong\widetilde{\CH}^{\,d-k-1}(A;\Z).
\]
The groups $H_k(S^d\setminus A;\Z)$ vanish for $k\ge d$.
\end{theorem}

\begin{theorem}\label{thm:complement}
For every $d\ge3$, the space
$\Omega_d=\widehat{\R^d}\setminus\overline{J_d}$ is path connected, and
\begin{equation}\label{eq:complement-groups}
H_k(\Omega_d;\Z)\cong
\begin{cases}
\Z,&k=0,\\[1mm]
\displaystyle\bigoplus_{n=1}^{\infty}\Z,&k=d-2,\\[2mm]
0,&\text{otherwise}.
\end{cases}
\end{equation}
\end{theorem}
\begin{proof}
Apply Theorem~\ref{thm:duality} to $A=\CJ$. By
Theorem~\ref{thm:cech}, its only nonzero reduced \v Cech cohomology
group is $\widetilde{\CH}^{\,1}(\CJ;\Z)\cong\ZH$. Consequently, the only nonzero reduced singular homology group of
$\Omega_d$ is in degree $k$ satisfying $d-k-1=1$, namely $k=d-2$.
Since $d\ge3$, degree zero is not this exceptional degree. Thus
$\widetilde H_0(\Omega_d;\Z)=0$, which says that $\Omega_d$ has one path
component, and $H_0(\Omega_d;\Z)\cong\Z$. Vanishing in degrees at least
$d$ follows from Theorem~\ref{thm:duality}. This proves
\eqref{eq:complement-groups}.
\end{proof}

\begin{remark}
For $d=3$ the nonzero positive-degree group is $H_1(\Omega_3;\Z)$;
for $d=4$ it is $H_2(\Omega_4;\Z)$; in general it is $H_{d-2}(\Omega_d;\Z)$.
These homology calculations alone do not determine the fundamental
group or the homotopy type of the complement.
The space considered here retains the point $\infty$ and removes
only $\CJ$. It is not the one-point compactification of
$\R^d\setminus \CJ$, which is instead homeomorphic to
$S^d/(\CJ\cup\{\infty\})$.
\end{remark}

\end{document}